\documentclass{amsart}

\IfFileExists{lmodern.sty}{\usepackage[T1]{fontenc}\usepackage{lmodern}}{\usepackage[OT1]{fontenc}}
\usepackage[utf8]{inputenc}
\usepackage[american]{babel}
\usepackage{amsmath,amssymb,amsthm,amsfonts,mathrsfs}
\usepackage[a4paper, margin=2.5cm]{geometry}
\usepackage{array,booktabs,longtable}
\usepackage{enumitem}
\usepackage{microtype}
\usepackage{xcolor}
\usepackage{tikz}\usetikzlibrary{positioning,arrows.meta,shapes.geometric}\usepackage{float,listings}
\floatstyle{ruled}
\newfloat{algorithm}{htbp}{loa}
\floatname{algorithm}{Algorithm}
\newcounter{algdepth}
\newenvironment{algorithmic}[1][]{\small\setcounter{algdepth}{0}\begin{enumerate}[leftmargin=2em,label=\arabic*:,itemsep=0pt,parsep=0pt,topsep=2pt]}{\end{enumerate}}
\newcommand{\Require}{\item[]\textbf{Input:}\ }
\newcommand{\Ensure}{\item[]\textbf{Output:}\ }
\newcommand{\State}{\item\hspace*{\dimexpr 1em*\value{algdepth}\relax}}
\newcommand{\Call}[2]{\text{\textsc{#1}}(#2)}
\newcommand{\Comment}[1]{\hfill\textit{#1}}
\newcommand{\If}[1]{\State\textbf{if} #1 \textbf{then}\stepcounter{algdepth}}
\newcommand{\EndIf}{\addtocounter{algdepth}{-1}\State\textbf{end if}}
\newcommand{\For}[1]{\State\textbf{for} #1 \textbf{do}\stepcounter{algdepth}}
\newcommand{\EndFor}{\addtocounter{algdepth}{-1}\State\textbf{end for}}
\newcommand{\While}[1]{\State\textbf{while} #1 \textbf{do}\stepcounter{algdepth}}
\newcommand{\EndWhile}{\addtocounter{algdepth}{-1}\State\textbf{end while}}
\newcommand{\Return}{\textbf{return}\ }
\usepackage[sort,nocompress]{cite}
\usepackage[hidelinks,hypertexnames=false]{hyperref}
\usepackage{orcidlink}

\newtheorem{theorem}{Theorem}[section]
\newtheorem{maintheorem}{Theorem}

\newtheorem{proposition}[theorem]{Proposition}
\newtheorem{lemma}[theorem]{Lemma}
\newtheorem{corollary}[theorem]{Corollary}
\theoremstyle{definition}
\newtheorem{definition}[theorem]{Definition}
\newtheorem{example}[theorem]{Example}
\theoremstyle{remark}
\newtheorem{remark}[theorem]{Remark}

\numberwithin{equation}{section}

\newcommand{\g}{\mathfrak{g}}
\newcommand{\h}{\mathfrak{h}}
\newcommand{\liu}{\mathfrak{u}}
\newcommand{\livv}{\mathfrak{v}}

\newcommand{\lic}{\mathfrak{c}}
\newcommand{\lid}{\mathfrak{d}}
\newcommand{\lin}{\mathfrak{n}}
\newcommand{\lir}{\mathfrak{r}}
\newcommand{\lis}{\mathfrak{s}}
\newcommand{\lib}{\mathfrak{b}}

\newcommand{\Aut}{\operatorname{Aut}}
\newcommand{\Inn}{\operatorname{Inn}}
\newcommand{\Der}{\operatorname{Der}}
\newcommand{\ad}{\operatorname{ad}}
\newcommand{\Ad}{\operatorname{Ad}}
\newcommand{\Z}{\operatorname{Z}}
\newcommand{\rad}{\operatorname{rad}}
\newcommand{\nil}{\operatorname{nil}}

\newcommand{\Frat}{\operatorname{Frat}}
\newcommand{\K}{\mathbb{K}}
\newcommand{\GL}{\operatorname{GL}}
\newcommand{\F}{\mathbb{F}}
\newcommand{\M}{\mathcal{M}}
\newcommand{\rk}{\operatorname{rank}}

\makeatletter
\g@addto@macro\normalsize{%
  \setlength{\abovedisplayskip}{3pt plus 2pt minus 1pt}%
  \setlength{\belowdisplayskip}{3pt plus 2pt minus 1pt}%
  \setlength{\abovedisplayshortskip}{0pt plus 1pt}%
  \setlength{\belowdisplayshortskip}{2pt plus 1pt minus 1pt}%
  \setlength{\jot}{2pt}%
}
\makeatother
\begin{document}
\raggedbottom
\renewcommand{\theenumi}{\roman{enumi}}
\renewcommand{\labelenumi}{(\theenumi)}

\title[Automorphic coverings of Lie algebras]
{Structural and computational aspects of automorphic coverings of Lie algebras}

\author[F. Johari]{Farangis Johari\textsuperscript{*}\,\orcidlink{0000-0002-2173-0323}}
\thanks{\textsuperscript{*}Corresponding author: Farangis Johari (\texttt{farangis.johari@ufabc.edu.br}).}
\address{Center for Mathematics, Computing and Cognition (CMCC), Universidade Federal do ABC (UFABC), Avenida dos Estados 5001, Santo Andr\'e, SP 09280-560, Brazil}
\email{farangis.johari@ufabc.edu.br}
\date{}


\begin{abstract}
We study finite-dimensional Lie algebras that are unions of the automorphic images of a proper subalgebra and introduce the covering dimension as the minimum dimension of such a subalgebra. We establish bounds involving invariant chains and nilpotency classes. Using alternating bilinear maps, we characterize covering subalgebras in class-two nilpotent Lie algebras and determine covering dimensions for Heisenberg and free class-two Lie algebras. In higher classes, the covering dimension depends on the base field, and certain equality cases in class three are related to quadratic field extensions. We also characterize coverings of semisimple Lie algebras under suitable field hypotheses. Moreover, automorphism lifting in Schur covers leads to bounds involving capability and the module structure of the Schur multiplier. Over finite prime fields, we develop exact orbit-enumeration algorithms, establish their correctness, and analyze their complexity. Independent GAP and Python implementations agree on common inputs, revealing inequivalent minimum-dimensional covering subalgebras and illustrating the sharpness of module-theoretic bounds for selected Schur covers.
\end{abstract}

\maketitle

\section{Introduction}

For a group $G$ and a subgroup $U$, $[G:U]$ denotes the index. A finite group cannot be the union of the conjugates of a proper
subgroup: the number of distinct conjugates of $U<G$ is at most
$[G:U]$, and all contain the identity. Replacing conjugation by the action of the full automorphism group changes the problem. In this setting, Brandl \cite{Brandl1981} called a finite group $G$ a \emph{$\ast$-group} if there exists a proper
subgroup $U<G$ such that
\begin{equation}\label{eq:star-group}
G=\bigcup_{\alpha\in\Aut(G)}U^\alpha,
\end{equation}
where $\Aut(G)$ denotes the automorphism group of $G$ and
$U^\alpha=\alpha(U)$. Brandl proved that if $G$ is solvable and $U$ is
nilpotent, then $G$ is nilpotent, and that if $|U|=p^k$ for a prime $p$,
then the nilpotency class of $G$ is at most $k$. He also reduced the conjecture that solvability of $U$ implies solvability of $G$ to the non-abelian simple case, which Saxl \cite{Saxl1988} settled. Praeger \cite{Praeger1988,Praeger1994} extended the study of covering subgroups and investigated their connection with Kronecker classes of fields. Related questions arise in the study of coverings of elements of prime-power order \cite{GMP2026}.

A further motivation comes from the Neumann--Praeger conjecture, discussed in \cite{Praeger1994,FHS2024}. Write $\Inn(G)$ for the group of inner automorphisms of $G$. For a finite group $G$, a subgroup $U<G$, and a group $A$ with $\Inn(G)\leq A\leq\Aut(G)$ such that $G=\bigcup_{\alpha\in A}\alpha(U)$, the conjecture asks whether $[G:U]$ is bounded by a function of $[A:\Inn(G)]$ alone. This motivates corresponding questions about the existence, minimum dimension, and structure of covering Lie subalgebras.

The Lie-theoretic setting exhibits a fundamental difference: the direct codimension analogue of this conjecture fails over $\mathbb C$. Indeed, by the Borel covering property underlying Theorem~\ref{thm:main-semisimple}(i), a Borel subalgebra of $\mathfrak{sl}_n(\mathbb C)$ covers under the inner automorphism group, although its codimension is $\binom{n}{2}$ and hence is unbounded. Moreover, Proposition~\ref{prop:NP-families} and Remark~\ref{rem:NP-evidence} show that the codimension cannot be bounded by the automorphism-chief length alone, even for nilpotent Lie algebras of class two. The exact covering dimensions in Theorem~\ref{thm:main-families} provide further quantitative answers for these families. These examples distinguish the Lie-theoretic covering problem from its finite-group counterpart.

A related notion in representation theory is that of a universal subspace, which meets every orbit of a given representation. Universal
subspaces, including those for adjoint representations, have been
studied by An and \DJ{}okovi\'c \cite{AD2010} and Bhaumik and Mandal
\cite{BM2025}. Bhaumik and Mandal characterized universal Lie subalgebras for the adjoint action of a compact connected Lie group and for the adjoint action of its complexification \cite[Theorems~2.8 and~2.15]{BM2025}. The group-theoretic covering problem suggests a corresponding notion for Lie algebras over arbitrary fields. Rather than fixing an adjoint action, we consider the full group of Lie algebra automorphisms and relate the minimum dimension of a proper covering subalgebra to intrinsic structural and homological invariants.

Over finite fields, the same covering condition leads to a finite orbit-enumeration problem, providing a natural connection between the structural theory and exact computation.

Throughout, $\K$ denotes a field, and all Lie algebras are
finite-dimensional over $\K$ unless otherwise stated. For a Lie algebra
$\g$, write $\Aut(\g)$ for its group of $\K$-linear Lie algebra automorphisms and $\operatorname{id}_{\g}$ for its identity map. The symbols $\Z(\g)$, $\g'=[\g,\g]$, and $\Der(\g)$ denote the center, the derived subalgebra, and the Lie algebra of derivations, respectively. The lower and upper central series are defined by
\[
\gamma_1(\g)=\g,\qquad \gamma_{i+1}(\g)=[\gamma_i(\g),\g],\qquad
\Z_0(\g)=0,\qquad \Z_{i+1}(\g)/\Z_i(\g)=\Z(\g/\Z_i(\g)).
\]
In particular, $\gamma_2(\g)=\g'$. For a nilpotent Lie algebra $\g$, $\operatorname{cl}(\g)$ denotes its nilpotency class, with $\operatorname{cl}(0)=0$. Unless a field is indicated explicitly, dimensions, linear maps, and tensor and exterior powers are taken over $\K$. For a vector space $V$, $\GL(V)$ denotes its general linear group. We write $\mathfrak{sl}_n(\K)$ for the Lie algebra of traceless $n\times n$ matrices and $\mathfrak{su}(n)$ for the real Lie algebra of traceless skew-Hermitian complex matrices. 

For a linear map $f$, let $\ker f$ and $\operatorname{im} f$ denote its kernel and image, and put $\rk  f=\dim\operatorname{im}f$. For a vector space $V$, the dual space is $V^*=\operatorname{Hom}_{\K}(V,\K)$, and $\operatorname{End}_{\K}(V)$ is its endomorphism algebra. We write $\GL_n(\K)=\GL(\K^n)$ and denote its subgroup of matrices of determinant one by $\operatorname{SL}_n(\K)$. For a set $X$ of vectors, $\langle X\rangle$ denotes its linear span; for a subspace $\liu$ of $\g$, put $\operatorname{codim}_{\g}\liu=\dim\g-\dim\liu$. For a linear endomorphism $A$ of $V$, $\Lambda^j A$ denotes the induced map on the $j$th exterior power $\Lambda^j V$.

Let $\overline{\K}$ denote an algebraic closure of $\K$, let $\F_q$ denote a finite field of cardinality $q$, and write $\operatorname{char}\K$ for the characteristic of $\K$. If $\operatorname{char}\K=2$, then $\K^{(2)}=\{a^2:a\in\K\}$ is the subfield of squares, and $\K$ is perfect precisely when $\K^{(2)}=\K$.

\begin{definition}\label{def:covered-pair}
A proper subalgebra $\liu$ of $\g$ is called a \emph{covering subalgebra}
if
\begin{equation}\label{eq:covered}
\g=\bigcup_{\varphi\in\Aut(\g)}\varphi(\liu).
\end{equation}
In this case, we call $(\g,\liu)$ a \emph{covered pair} and say that $\g$ is a \emph{covered Lie algebra}. The intersection $\bigcap_{\varphi\in\Aut(\g)}\varphi(\liu)$ is called the \emph{core} of $\liu$.
\end{definition}

\begin{definition}\label{def:covering-dimension}
The \emph{automorphic covering dimension} of $\g$ is
\[
\mu(\g)=\min\{\dim\liu:\ \liu\subsetneq\g,\ (\g,\liu)\text{ is a covered pair}\},
\]
with $\mu(\g)=\infty$ if no proper covering subalgebra exists. To emphasize the field of definition, we write $\mu_L(\g)$ for a Lie algebra over a field $L$; in particular, $\mu=\mu_{\K}$ unless otherwise specified.
\end{definition}

An isomorphism of Lie algebras carries covering subalgebras to covering
subalgebras of the same dimension, since it identifies their
automorphism groups by conjugation. Thus $\mu$ is an isomorphism
invariant. A proper covering subalgebra cannot be zero: the zero subalgebra covers only the zero Lie algebra, in which it is not proper. Consequently, if $\mu(\g)$ is finite, then $1\leq\mu(\g)\leq\dim\g-1$. The lower bound is attained by the abelian Lie algebras in Example~\ref{ex:central-abelian}(i).

\begin{remark}\label{rem:union}
The union in \eqref{eq:covered} must not be replaced by the Lie
subalgebra generated by the images of $\liu$. Generation by these images
does not imply that every element belongs to one of them; see
Example~\ref{ex:heis-counter}(ii).
\end{remark}

The analogy with finite groups has limits. Over an algebraically closed field of characteristic zero, a Borel subalgebra of $\mathfrak{sl}_2(\K)$ is solvable and covering, although the ambient Lie algebra is simple (Example~\ref{ex:sl2-borel}(iii)). Nilpotence of a covering subalgebra alone is likewise insufficient (Remark~\ref{rem:su2-necessity}). By contrast, if every element $x$ of a covering subalgebra acts nilpotently on $\g$ through the adjoint map $\ad(x)\colon y\mapsto[x,y]$, then $\g$ is nilpotent by Theorem~\ref{thm:nilpotent-transfer}(i). These distinctions motivate the use of invariant ideals and induced automorphism actions rather than the intrinsic structure of the covering subalgebra alone.

Pairs of alternating forms have a classical classification theory \cite{Scharlau1976}, and their relation to small class-two Lie algebras over arbitrary fields, including characteristic two, has been studied through the Klein quadric and its similitudes \cite{Stroppel2008,GuldeStroppel2012}. The alternating-map description and capability of class-two Lie algebras in characteristic other than two are also treated in \cite{J2021ALT}. Related work on finite groups concerns isomorphism testing through alternating bimaps of genus two \cite{BMW2017} and isoclinism classes of semi-extraspecial groups with a derived subgroup of order $p^2$ \cite{LewisMaglione2020}. In class three, the automorphic covering condition and the Jacobi identity impose further restrictions on the dimensions and brackets of the lower central factors.

The covering condition can also be studied through central extensions. A Lie algebra is \emph{capable} if it is isomorphic to the quotient of a Lie algebra by its center. Its epicenter $\Z^*(\g)$ is the smallest central ideal with capable quotient, and its Schur multiplier is $\M(\g)=H_2(\g,\K)$, where $H_2$ denotes second Lie algebra homology with trivial coefficients. The role of non-abelian tensor and exterior products in Lie algebra homology originates in the work of Ellis \cite{Ellis1987,Ellis1991}. Structural and homological aspects of capability and multipliers of nilpotent Lie algebras are studied in \cite{NJP2016,NJ2019,JN2020functors}. In the present setting, these invariants enter through the action of automorphisms on central extensions rather than solely through their dimensions. The cohomological obstruction to lifting automorphisms in abelian extensions \cite[Theorems~1.1 and~1.2]{BardakovSingh2017} provides the framework for the lifting results and covering dimension bounds for Schur covers.

For a Lie algebra over a finite field, a proper Lie subalgebra is covering precisely when it meets every element orbit under the full automorphism group. This criterion leads to exact algorithms for determining covering dimensions and classifying the covering subalgebras of a specified Lie algebra up to automorphism. Unlike isomorphism testing for the ambient Lie algebras, the problem concerns the action of the automorphism group on their subalgebra lattices. It is therefore closely connected with the structural invariants that govern the covering condition.

The computational methods also incorporate characteristic ideal chains in the structural examples, alternating-form ranks, and the induced actions on Schur multipliers. The complete orbit classifications distinguish minimum-dimensional covering subalgebras that are not related by an automorphism, while the module calculations investigate the sharpness of bounds for Schur covers. Independent implementations in GAP and Python yield identical orbit classifications for the common inputs. These methods complement the structural proofs rather than replace them.

The main aim of this paper is to determine how small a proper subalgebra can be while its automorphic images cover the ambient Lie algebra, and to understand the structural restrictions imposed by this condition. Motivated by analogous problems in finite group theory, we approach this question from both structural and computational perspectives. Over finite fields, the covering problem naturally leads to the enumeration of automorphism orbits, thereby connecting the theoretical bounds with exact computational methods.

\medskip\noindent\textbf{Main Results.}
We begin with bounds arising from invariant ideals and chief series. Equality in these bounds imposes restrictions on the lower central factors and provides a starting point for the study of covering subalgebras in nilpotent Lie algebras.

An ideal is called
\emph{characteristic} if it is invariant under every automorphism. For
$A\leq\Aut(\g)$, an \emph{$A$-chief factor} is a quotient $J/I$ of
consecutive $A$-invariant ideals, with no $A$-invariant ideal strictly
between $I$ and $J$. An \emph{$A$-chief series} is a maximal chain of
$A$-invariant ideals from $0$ to $\g$; write $\ell_A(\g)$ for its
length. The independence of this length from the choice of series follows from the Jordan--H\"older argument in Section~\ref{sec:prelim}. A covered
pair is \emph{reduced} if its covering subalgebra contains no non-zero
characteristic ideal.

\begin{maintheorem}\label{thm:main-structural}\label{thm:equality-structural}\label{cor:class2-equality}
Let $\g$ be a finite-dimensional Lie algebra over $\K$. In parts (i)--(iv), assume that $(\g,\liu)$ is a covered pair.
\begin{enumerate}
\item For every strictly increasing chain of characteristic ideals
$0=I_0\subsetneq I_1\subsetneq\cdots\subsetneq I_t=\g$, one has
\[
\dim\frac{\liu\cap I_j}{\liu\cap I_{j-1}}\geq1\quad(1\leq j\leq t).
\]
In particular, $\ell_{\Aut(\g)}(\g)\leq\mu(\g)$.
\item If $\g$ is nilpotent of class $c$, then
$c\leq\ell_{\Aut(\g)}(\g)\leq\mu(\g)$.
\item If $\K$ is algebraically closed of characteristic zero, then
$\lid=\bigcap_{\alpha\in\Aut(\g)}\alpha(\liu)$ is a characteristic ideal,
$(\g/\lid,\liu/\lid)$ is a reduced covered pair, and
$\dim(\g/\lid)-\dim(\liu/\lid)=\dim\g-\dim\liu$.
\item Suppose $\dim\liu=\ell_{\Aut(\g)}(\g)=t$. Then for every
$\Aut(\g)$-chief series $0=I_0\subsetneq I_1\subsetneq\cdots\subsetneq I_t=\g$,
one has $\dim\frac{\liu\cap I_j}{\liu\cap I_{j-1}}=1$ for all
$1\leq j\leq t$, and the induced action of $\Aut(\g)$ on each chief
factor $I_j/I_{j-1}$ is transitive on one-dimensional subspaces.
\item Suppose $\g$ is nilpotent of class $c\geq1$ and $\mu(\g)=c$. Then
the lower central series is an $\Aut(\g)$-chief series, the upper and
lower central series coincide:
\[
\Z_k(\g)=\gamma_{c+1-k}(\g)\qquad(0\leq k\leq c),
\]
and $\Aut(\g)$ acts transitively on the one-dimensional subspaces of
each factor $\gamma_i(\g)/\gamma_{i+1}(\g)$ ($1\leq i\leq c$).
\item If $\g$ is nilpotent of class $2$, then $\mu(\g)=2$ if and only if
$\Z(\g)=\g'$ and the induced action of $\Aut(\g)$ is transitive on the
one-dimensional subspaces of both $\g/\Z(\g)$ and $\Z(\g)$. In this
case, every covering subalgebra of dimension $2$ is abelian.
\end{enumerate}
\end{maintheorem}

The structural bounds in Theorem~\ref{thm:main-structural} do not in
general determine the minimum covering dimension. In class two, however,
the bracket provides additional information: the covering condition can
be reduced to the induced actions on the central quotient and the
center. Write $W=\Z(\g)$ for the center, $V=\g/W$, and
$\beta\colon\Lambda^2V\to W$ for the alternating map induced by the bracket. Its image is the derived subalgebra $\g'$, which need not equal $W$. Put
\[
P_\beta=\{(A,B)\in\GL(V)\times\GL(W): B\beta=\beta\circ\Lambda^2 A\}.
\]

\begin{maintheorem}\label{thm:main-class2}\label{thm:class2-orbits}
Let $\g$ have nilpotency class two, and let $\liu$ be a proper
subalgebra. Put $U=(\liu+W)/W$ and $T=\liu\cap W$. Then $\liu$ is a
covering subalgebra if and only if
\[
V=\bigcup_{(A,B)\in P_\beta} A(U),\qquad
W=\bigcup_{(A,B)\in P_\beta} B(T).
\]
Moreover, $\mu(\g)$ is the minimum of $\dim U+\dim T$ over pairs of
subspaces $U\leq V$, $T\leq W$ satisfying these two equalities,
$\beta(\Lambda^2 U)\subseteq T$, and $\dim U+\dim T<\dim\g$, with
minimum $\infty$ if no such pair exists.
\end{maintheorem}

The two orbit conditions are separate: the automorphisms used for a
central element and for a non-central element need not coincide. The
alternating-map description is standard (see \cite{J2021ALT}).
This criterion and the structure of free Lie algebras yield the covering dimensions of several families. Write $H(n)=\mathfrak h_{2n+1}$
for the Heisenberg Lie algebra with basis $x_1,\ldots,x_n,y_1,\ldots,y_n,z$ whose only non-zero brackets between basis elements, apart from those determined by alternation, are $[x_i,y_i]=z$ for $1\leq i\leq n$. Write $A(r)$ for the abelian Lie algebra
of dimension $r$, and $\mathfrak f_{d,c}$ for the free nilpotent Lie
algebra of class $c$ on $d$ generators. When the field is to be emphasized, write $H(n;L)$ for the Heisenberg Lie algebra over $L$ and $\mathfrak f_{d,c}(L)$ for the free nilpotent Lie algebra over $L$.

\begin{maintheorem}\label{thm:main-families}\label{thm:heis-classification}\label{cor:heis-abelian-class2}\label{prop:free-general-cover}\label{thm:free-class2-small}
\begin{enumerate}
\item Over any field, a proper subalgebra $\liu$ of
$H(n)$, $n\geq1$, is covering if and only if
$\Z(H(n))\subsetneq\liu\subsetneq H(n)$. In particular, $\mu(H(n))=2$
and all covering subalgebras of minimum dimension lie in a single
automorphism orbit.
\item Over any field, $\mu(H(n)\oplus A(r))=3$ for
$n,r\geq1$.
\item Over any field, if $\g=\mathfrak f_{d,c}$ with $d\geq2$, $c\geq1$,
and free generators $x_1,\ldots,x_d$, then $\K x_1+\g'$ is a proper
covering subalgebra with core $\g'$. In particular,
\[
c\leq\mu(\mathfrak f_{d,c})\leq\dim\mathfrak f_{d,c}-d+1.
\]
\item Put $m=\lfloor d/2\rfloor$ and $k=\lceil\log_2(m+1)\rceil$. Over
every field $\K$ and for every $d\geq2$,
\[
\mu(\mathfrak f_{d,2})=1+k.
\]
In particular, $\mu(\mathfrak f_{d,2})=2$ for $d=2,3$ and
$\mu(\mathfrak f_{d,2})=3$ for $4\leq d\leq7$.
\end{enumerate}
\end{maintheorem}

The lower central quotients of free nilpotent Lie algebras also give a sharper lower bound in higher class. The covering dimension in class four depends on the base field.

\begin{maintheorem}\label{thm:main-free-higher}\label{prop:free-higher-class}
Let $\K$ be a field.
\begin{enumerate}
\item For all $d\geq2$ and $c\geq3$,
\[
\mu(\mathfrak f_{d,c})\geq(c-1)+\lceil\log_2(\lfloor d/2\rfloor+1)\rceil.
\]
\item For the $2$-generator class-$3$ Lie algebra, $\mu(\mathfrak f_{2,3})=3$.
\item For the $2$-generator class-$4$ Lie algebra,
\[
\mu(\mathfrak f_{2,4})=\begin{cases}
5,&\operatorname{char}\K\ne2\text{ or }\K\text{ is perfect},\\
6,&\operatorname{char}\K=2\text{ and }\K\text{ is imperfect}.
\end{cases}
\]
\end{enumerate}
\end{maintheorem}

Equality in the nilpotency class bound imposes strong restrictions on the alternating bracket maps of the lower central factors. For a field extension $E/\K$ and an $E$-Lie algebra $L$, write $\operatorname{Res}_{E/\K}L$ for the Lie algebra obtained by restricting scalars to $\K$. Unlike extension of scalars, this construction retains the underlying additive space and bracket.

\begin{maintheorem}\label{thm:main-class3-equality}\label{prop:class3-equality-w1}\label{thm:class3-equality-w2}
Let $\g$ be a finite-dimensional nilpotent Lie algebra of class three over an arbitrary field $\K$. Put $V=\g/\gamma_2(\g)$, $W=\gamma_2(\g)/\gamma_3(\g)$ and $T=\gamma_3(\g)$. Write $\operatorname{gr}_{\gamma}(\g)=V\oplus W\oplus T$ for its associated graded Lie algebra with the bracket induced by the lower central series.
\begin{enumerate}
\item If $\dim W=1$, then $\mu(\g)=3$ if and only if $\g\cong\mathfrak f_{2,3}(\K)$.
In this case every three-dimensional covering subalgebra is isomorphic to $H(1)$.
\item If $\dim W=2$ and $\mu(\g)=3$, the lower central factors have dimensions
\[
\dim V=4,\qquad \dim W=2,\qquad \dim T=4.
\]
In particular, $\dim\g=10$.
\item If $\dim W=2$ and $\mu(\g)=3$, there exists a quadratic field extension $E/\K$ such that
\[
\operatorname{gr}_{\gamma}(\g)
\cong\operatorname{Res}_{E/\K}\mathfrak f_{2,3}(E).
\]

\item If $\dim W=2$ and $\mu(\g)=3$, every three-dimensional covering subalgebra of $\g$ is isomorphic to $H(1)$.
\item For every quadratic field extension $E/\K$, the Lie algebra $\h=\operatorname{Res}_{E/\K}\mathfrak f_{2,3}(E)$ has class three, $\dim_{\K}(\gamma_2(\h)/\gamma_3(\h))=2$ and $\mu_{\K}(\h)=3$.
\end{enumerate}
Consequently, a class-three Lie algebra with covering dimension three and two-dimensional second lower central factor exists over $\K$ if and only if $\K$ admits a quadratic field extension.
\end{maintheorem}
The construction in part (v) extends to field extensions of any finite degree (Corollary~\ref{cor:class3-finite-extension}).

For semisimple Lie algebras, classical Borel and maximal torus conjugacy provide covering subalgebras \cite{AD2010,BM2025,Knapp1996}. For the adjoint action of a compact connected Lie group, universality of a Lie subalgebra is equivalent to maximal rank \cite[Theorem~2.8]{BM2025}. For complex Lie subalgebras of its complexified Lie algebra, universality under either the compact or the complexified group is equivalent to containing a Borel subalgebra \cite[Proposition~2.14 and Theorem~2.15]{BM2025}. These results give the corresponding minimum dimensions for the adjoint actions. Theorem~\ref{thm:main-semisimple}(i)--(ii) shows that allowing all Lie algebra automorphisms does not enlarge the class of covering subalgebras and, in (i), establishes the characterization over any algebraically closed field of characteristic zero. Here $\operatorname{rk}\g$ denotes the dimension of a Cartan subalgebra in the algebraically closed case and the dimension of a maximal toral subalgebra in the compact real case.

\begin{maintheorem}\label{thm:main-semisimple}\label{thm:rank-cover}\label{thm:compact-cover}
\begin{enumerate}
\item Let $\g$ be a non-zero semisimple Lie algebra over an algebraically
closed field of characteristic zero. A proper subalgebra $\liu\subsetneq\g$
is covering if and only if $\liu$ is a proper parabolic subalgebra of $\g$.
In particular,
\[
\mu(\g)=\tfrac12(\dim\g+\operatorname{rk}\g),
\]
and the covering subalgebras of minimum dimension are precisely the
Borel subalgebras of $\g$ (forming a single $\Aut(\g)$-orbit).
\item If $\g$ is a non-zero compact semisimple real Lie algebra, then
a proper subalgebra is covering if and only if it contains a maximal toral subalgebra of $\g$, equivalently, if and only if it has maximal rank. In this case covering under $\Aut(\g)$ and under the inner automorphism group are equivalent. Moreover, $\mu(\g)=\operatorname{rk}\g$, and the covering subalgebras of minimum dimension are precisely the maximal toral subalgebras.
\item The split real Lie algebra $\mathfrak{sl}_2(\mathbb R)$ has no proper
covering subalgebra, so $\mu(\mathfrak{sl}_2(\mathbb R))=\infty$.
\end{enumerate}
\end{maintheorem}

Automorphism lifting in central extensions yields further results on covering subalgebras. A \emph{Schur
cover} is an exact sequence $0\to \M\to E\xrightarrow{\pi}\g\to0$ with
$\M\subseteq\Z(E)\cap E'$ and $\M\cong\M(\g)$; see
\cite{BS1996,SAM2008,CE1948}. For finite-dimensional perfect Lie algebras, automorphism lifting to Schur covers was established by Salemkar, Edalatzadeh, and Mohammadzadeh \cite[Theorem~2.5]{SEM2011}. Part (i) of the following theorem removes the perfection hypothesis and follows from the general cohomological lifting criterion of Bardakov and Singh \cite[Theorems~1.1 and~1.2]{BardakovSingh2017} once the kernel is identified with second Lie algebra homology. Part (ii) applies lifting to automorphic coverings, and part (iii) combines the class bound for a central extension with the covering dimension bound in Theorem~\ref{thm:main-structural}.

\begin{maintheorem}\label{thm:main-schur}\label{cor:stem-lift-all}\label{cor:schur}\label{thm:mult-class}
Let $0\to \M\to E\xrightarrow{\pi}\g\to0$ be a finite-dimensional Schur
cover over any field, with kernel $\M\cong\M(\g)$.
\begin{enumerate}
\item Every automorphism of $\g$ lifts to an automorphism of $E$.
\item If $(\g,\liu)$ is a covered pair, then $\pi^{-1}(\liu)$ is a
proper covering subalgebra of $E$ and has the same codimension as $\liu$
in $\g$. Consequently, $\mu(E)\leq\mu(\g)+\dim\M(\g)$ whenever
$\g$ is covered.
\item If $\g$ is nilpotent of class $c$ and $\g$ is covered, then $E$ is
nilpotent and
\[
c\leq\operatorname{cl}(E)\leq c+1\leq\mu(\g)+1,
\]
with $\operatorname{cl}(E)=c$ when $\M(\g)=0$.
\end{enumerate}
\end{maintheorem}

Capability and covering dimensions are related through the epicenter.
The epicenter $\Z^*(\g)$ equals the exterior center $\Z^\wedge(\g)$, defined by $\Z^\wedge(\g)=\{x\in\g:x\wedge y=0\text{ for every }y\in\g\}$, where $x\wedge y$ here denotes the non-abelian exterior product; see \cite{SAM2008,Ellis1987,NJP2016,JPN2017}. In particular,
$\g$ is capable precisely when $\Z^*(\g)=0$. For a group $A$ acting linearly on a finite-dimensional vector space $V$, write $\ell_A(V)$ for its composition length as an $A$-module, using composition series of $A$-invariant subspaces rather than the chains of $A$-invariant ideals used to define chief length. Define
\[
\tau_A(V)=\min\{\dim T:T\leq V,\ V=\bigcup_{a\in A}a(T)\}.
\]
Here $T=V$ is allowed, and $\tau_A(0)=0$. These epicenter identities yield bounds for the covering dimensions of Schur covers.

\begin{maintheorem}\label{thm:main-capability}\label{prop:cap-intersection}\label{prop:cap-quotient-bound}\label{thm:cap-schur-equivalence}\label{cor:cap-schur-dimension}
Let $\g$ be a finite-dimensional Lie algebra.
\begin{enumerate}
\item If $(\g,\liu)$ is a covered pair, then $\g$ is capable if and only
if $\liu\cap \Z^*(\g)=0$ (equivalently, $\liu\cap \Z^\wedge(\g)=0$).
\item If $(\g,\liu)$ is a covered pair with $\liu+\Z^*(\g)\ne\g$, then
\[
\dim\liu\geq\mu(\g/\Z^*(\g))+\dim(\liu\cap \Z^*(\g)).
\]
In particular, if $\g$ is covered but not capable and
$\Z^*(\g)\subseteq\g'$, then $\mu(\g)\geq\mu(\g/\Z^*(\g))+1$.
\item If $\g$ is capable and $E$ is a Schur cover of $\g$, then $E$ is
covered if and only if $\g$ is covered.
\item Under the hypotheses of (iii), if $\g$ is covered, then, writing
$A=\Aut(\g)$,
\[
\mu(\g)+\ell_A(\M(\g))\leq\mu(\g)+\tau_A(\M(\g))
\leq\mu(E)\leq\mu(\g)+\dim\M(\g),
\]
where the $A$-module structure on $\M(\g)$ is the natural one induced through its identification with $H_2(\g,\K)$. In particular,
$\mu(E)=\mu(\g)+\dim\M(\g)$ whenever
$\ell_A(\M(\g))=\dim\M(\g)$ (for instance, when
$\dim\M(\g)=1$), and if $\mu(E)=\mu(\g)+1$ then the induced
action of $A$ on $\M(\g)$ is transitive on one-dimensional subspaces.
\end{enumerate}
\end{maintheorem}

The finite-field computations in Section~\ref{sec:computations} complement these results by distinguishing covering subalgebras beyond their minimum dimension. For example, each of $H(1)\oplus H(1)$ and $\mathfrak f_{3,2}$ over $\F_2$ has two distinct automorphism orbits of minimum-dimensional covering subalgebras. The computations for the Schur covers of $H(1;\F_2)$ and $A(3)$ over $\F_2$ attain both module-theoretic lower bounds in Theorem~\ref{thm:main-capability}(iv), while the upper bound is strict. Thus exact enumeration gives information that is not contained in the covering dimension alone.

\medskip\noindent\textbf{Organization of the paper.}
The preliminary results in Section~\ref{sec:prelim} provide the foundation for the structural theory of automorphic coverings developed in Section~\ref{sec:examples}, with particular attention to nilpotent and semisimple Lie algebras. Building on this theory, Section~\ref{sec:schur} investigates equality cases, central extensions, Schur covers, and capability, and examines field dependence and the comparison with finite groups before presenting open problems. These structural results motivate the exact computational methods in Section~\ref{sec:computations}, including orbit enumeration, proofs of correctness, complexity analysis, and the computations of multiplier modules. The complete Python implementation is provided in Appendix~\ref{app:python}.

\section{Preliminaries}\label{sec:prelim}\label{sec:basic}\label{sec:reduction}\label{sec:transfer}

\subsection{Characteristic ideals, invariant chains and reduction}

The independence of the $A$-chief length from the choice of an $A$-chief series follows from the Jordan--H\"older theorem. Let $\mathcal B_A$ be
the unital associative subalgebra of $\operatorname{End}_{\K}(\g)$
generated by $A$ and the adjoint operators $\ad(x)$, $x\in\g$. A subspace of $\g$ is a $\mathcal B_A$-submodule precisely when it is an $A$-invariant ideal. Thus an $A$-chief series is a composition series of the finite-dimensional $\mathcal B_A$-module $\g$. All such series have the same length.

The notion of a characteristic ideal extends to subalgebras: a subalgebra $\lic$ of $\g$ is \emph{characteristic} if $\varphi(\lic)=\lic$ for every $\varphi\in\Aut(\g)$. The derived series is defined by $\g^{(0)}=\g$ and $\g^{(i+1)}=[\g^{(i)},\g^{(i)}]$. We write $\rad(\g)$ and $\nil(\g)$ for
the solvable radical and nilradical, respectively, and $\Frat(\g)$ for the intersection of all maximal
subalgebras of $\g$.

\begin{remark}\label{rem:char-list}
Each of $\Z(\g)$, $\Z_i(\g)$, $\gamma_i(\g)$, $\g^{(i)}$, $\rad(\g)$, and $\nil(\g)$ is a characteristic
ideal, whereas $\Frat(\g)$ is a characteristic subalgebra (not necessarily an ideal in general), since each is determined by the Lie bracket or the lattice of subalgebras, both of which are preserved by automorphisms. In particular, $\rad(\g)$ and
$\nil(\g)$ are characteristic because any automorphism carries a solvable (respectively nilpotent) ideal to
one of the same kind, and these are the unique largest such ideals.
\end{remark}

Restriction to characteristic subalgebras and passage to characteristic quotients preserve the covering equality, in analogy with the constructions in \cite[Lemma~1]{Brandl1981}. Invariant chains also yield lower bounds on $\mu(\g)$. A related use of invariant chains occurs in the work of Bhaumik and Mandal \cite[Proposition~5.1]{BM2025}, where an invariant complete flag rules out proper universal linear subspaces for complex representations of connected solvable Lie groups. The following lemma establishes the corresponding restriction, quotient, and chain properties for arbitrary groups of Lie algebra automorphisms over any field.

\begin{lemma}[Restriction, quotients and invariant chains]\label{lem:restriction}\label{lem:quotient}\label{lem:characteristic-series}\label{lem:nilp-dimbound}
Let $\g$ be a Lie algebra over an arbitrary field $\K$, let $A\leq\Aut(\g)$, and let $\liu$ be a proper subalgebra such that $\g=\bigcup_{\alpha\in A}\alpha(\liu)$. When $A=\Aut(\g)$, the $A$-invariant subalgebras and ideals below are precisely the characteristic ones.
\begin{enumerate}
\item If $\lic\le\g$ is an $A$-invariant subalgebra, then
\[
\lic=\bigcup_{\varphi\in A}\varphi(\liu\cap\lic).
\]
In particular, if $\liu\cap\lic\subsetneq\lic$ then
$(\lic,\liu\cap\lic)$ is a covered pair.
\item If $\lic\trianglelefteq\g$ is an $A$-invariant ideal, then
\[
\g/\lic=\bigcup_{\varphi\in A} \overline{\varphi}\big((\liu+\lic)/\lic\big),
\]
where $\overline{\varphi}$ is the automorphism of $\g/\lic$ induced by
$\varphi$. In particular, if $\liu+\lic\subsetneq\g$ then
$\big(\g/\lic,(\liu+\lic)/\lic\big)$ is a covered pair.
\item For every strictly increasing chain of $A$-invariant linear
subspaces $0=V_0\subsetneq V_1\subsetneq\cdots\subsetneq V_t=\g$, one has
\[
0=\liu\cap V_0\subsetneq\liu\cap V_1\subsetneq\cdots \subsetneq\liu\cap V_t=\liu.
\]
In particular, $t\leq\dim\liu$.
\item If $\g$ is nilpotent of class $r$, then for each
$1\leq i\leq r$ one has
\[
\dim\frac{\liu\cap\gamma_i(\g)}{\liu\cap\gamma_{i+1}(\g)}\geq1,
\]
and consequently $r\leq\dim\liu$.
\end{enumerate}
\end{lemma}

\begin{proof}
\noindent\textit{(i).} Intersecting the covering equality with $\lic$ and
using $\varphi^{-1}(\lic)=\lic$ gives
\[
\lic=\bigcup_{\varphi\in A}\big(\lic\cap\varphi(\liu)\big)
=\bigcup_{\varphi\in A}\varphi\big(\varphi^{-1}(\lic)\cap\liu\big)
=\bigcup_{\varphi\in A}\varphi(\lic\cap\liu).
\]
Since the restriction $\varphi|_{\lic}$ of each $\varphi\in A$ belongs to $\Aut(\lic)$, the pair $(\lic,\liu\cap\lic)$ is covered whenever $\liu\cap\lic\subsetneq\lic$.

\noindent\textit{(ii).} Let $x+\lic\in\g/\lic$. Choose $u\in\liu$ and
$\varphi\in A$ with $x=\varphi(u)$. Since $\lic$ is
$A$-invariant, $\varphi$ induces $\overline{\varphi}\in\Aut(\g/\lic)$
via $\overline{\varphi}(y+\lic)=\varphi(y)+\lic$, and
\[
x+\lic=\varphi(u)+\lic=\overline{\varphi}(u+\lic) \in\overline{\varphi}\big((\liu+\lic)/\lic\big).
\]
If $\liu+\lic\subsetneq\g$, the image subalgebra is proper and the quotient pair is covered.

\noindent\textit{(iii).} For each $i\in\{1,\ldots,t\}$ choose
$x\in V_i\setminus V_{i-1}$ and write $x=\varphi(y)$ with
$\varphi\in A$ and $y\in\liu$. Since $V_i$ and $V_{i-1}$ are
$\varphi^{-1}$-invariant,
$y\in(\liu\cap V_i)\setminus(\liu\cap V_{i-1})$. Thus every inclusion is strict. Each successive quotient has dimension at least one, and the sum of their dimensions is $\dim\liu$. Hence $t\leq\dim\liu$.

\noindent\textit{(iv).} The lower central series gives the strictly increasing chain $0=\gamma_{r+1}(\g)\subsetneq\gamma_r(\g)\subsetneq\cdots\subsetneq\gamma_1(\g)=\g$. Each term is characteristic and hence $A$-invariant. Part (iii) therefore gives the asserted inequalities, and summing the dimensions of the successive intersection quotients yields $r\leq\dim\liu$.
\end{proof}

\begin{remark}\label{rem:induced-aut}
An automorphism of $\g/\lic$ need not lift to an automorphism of $\g$. In Lemma~\ref{lem:quotient}(ii), the
subgroup of $\Aut(\g/\lic)$ induced by $A$ suffices for the covering property; in particular, when
$A=\Aut(\g)$, no lifting of additional automorphisms of the quotient is required.
\end{remark}

\begin{remark}\label{rem:class-equality}
In Lemma~\ref{lem:nilp-dimbound}(iv), if $\dim\liu=r$, each quotient $(\liu\cap\gamma_i(\g))/(\liu\cap\gamma_{i+1}(\g))$, for $1\leq i\leq r$, has dimension one.
This gives a necessary condition for equality.
\end{remark}

\begin{remark}\label{def:reduced}
For a reduced covered pair, as defined in the introduction, every non-zero characteristic ideal $\lic\trianglelefteq\g$ satisfies $\lic\nsubseteq\liu$.
\end{remark}

Over an algebraically closed field of characteristic zero, the relationship between characteristic subalgebras and characteristic ideals follows from the tangent space and stabilizer theory of algebraic groups; see \cite{HumphreysAG1975}.

\begin{proposition}[Canonical reduction and core]\label{prop:reduce}\label{lem:core}\label{prop:core-charzero}\label{cor:reduced-core}\label{lem:reduced-avoids}
Let $(\g,\liu)$ be a covered pair over an arbitrary field $\K$, and denote the core of $\liu$ by $\lid$.
\begin{enumerate}
\item There exists a unique largest
characteristic ideal $\lic$ of $\g$ contained in $\liu$. Moreover,
$(\g/\lic,\liu/\lic)$ is a reduced covered pair. The quotient pair is called the \emph{canonical reduced pair} associated with $(\g,\liu)$. An isomorphism of covered pairs induces an isomorphism of their canonical reduced pairs.
\item Over an arbitrary field $\K$, $\lid$ is the largest
$\Aut(\g)$-invariant subalgebra of $\g$ contained in $\liu$; in
particular, $\dim\lid\le\dim\liu$.
\item If $\K$ is algebraically closed of characteristic zero, then every
characteristic subalgebra of $\g$ is an ideal of $\g$. In particular,
$\lid$ is the largest characteristic ideal of $\g$ contained in $\liu$, so $\lid=\lic$.
\item Under the hypotheses of (iii), $(\g,\liu)$ is reduced if and only
if $\lid=0$, and its canonical reduced pair is $(\g/\lid,\liu/\lid)$.
\item If $(\g,\liu)$ is reduced, then for every non-zero
characteristic ideal $I\trianglelefteq\g$ (in particular, for each of
$\Z(\g)$, $\rad(\g)$, and $\nil(\g)$ whenever non-zero), we have
$I\cap\liu\subsetneq I$, the intersection $I\cap\liu$ contains
no non-zero characteristic ideal of $\g$, and $(I,I\cap\liu)$ is a covered pair.
\end{enumerate}
\end{proposition}

\begin{proof}
\noindent\textit{(i).} Let $\lic$ be the sum of all characteristic ideals of $\g$ contained in
$\liu$. Then $\lic$ is the unique largest characteristic ideal of $\g$
contained in $\liu$. By Lemma~\ref{lem:quotient}(ii), $(\g/\lic,\liu/\lic)$ is a covered pair with $\liu/\lic$
proper. Let $J/\lic$ be a characteristic ideal of $\g/\lic$ contained in $\liu/\lic$, and let $J$ be its preimage under the quotient map. Every automorphism of $\g$ induces an automorphism of $\g/\lic$ preserving $J/\lic$. Consequently, $J$ is a characteristic ideal of $\g$ contained in $\liu$,
forcing $J=\lic$. Hence $(\g/\lic,\liu/\lic)$ is reduced. An isomorphism of covered pairs maps the largest
characteristic ideal of the first pair onto that of the second and therefore induces an isomorphism of their
canonical reduced pairs.

\noindent\textit{(ii).} As an intersection over $\Aut(\g)$, $\lid$ is an
$\Aut(\g)$-invariant subalgebra contained in $\liu$ (take
$\varphi=\operatorname{id}_{\g}$). If $S\subseteq\liu$ is $\Aut(\g)$-invariant
then $S=\varphi(S)\subseteq\varphi(\liu)$ for all $\varphi$, hence
$S\subseteq\lid$.

\noindent\textit{(iii).} Let $S$ be a characteristic subalgebra and put
$G=\Aut(\g)$ and $G_S=\{a\in G:a(S)=S\}$. Both are closed linear algebraic groups. Since $S$ is characteristic, $G_S$ and $G$ have the same $\K$-points. In characteristic zero these groups are smooth and therefore reduced. As $\K$ is algebraically closed, equality of their $\K$-points implies equality of their defining radical ideals. Thus they coincide as algebraic groups and have the same tangent space at the identity.

Writing $\operatorname{Lie}(G)$ for the Lie algebra of an algebraic group $G$, differentiation of the defining equations at the identity gives
\[
\operatorname{Lie}(G)=\Der(\g),\qquad \operatorname{Lie}(G_S)=\{D\in\Der(\g):D(S)\subseteq S\}.
\]
Hence every derivation preserves $S$. In particular,
$\ad(x)(S)\subseteq S$ for every $x\in\g$, so $S$ is an ideal. Applying
this to $\lid$, parts (i) and (ii) give $\lid=\lic$, the largest characteristic ideal contained in $\liu$.

\noindent\textit{(iv).} This follows directly from (i), (iii), and Remark~\ref{def:reduced}.

\noindent\textit{(v).} By Remark~\ref{def:reduced}, $I\nsubseteq\liu$, so
$I\cap\liu\subsetneq I$ and $I\cap\liu$ contains no non-zero
characteristic ideal of $\g$. Lemma~\ref{lem:restriction}(i) then shows that $(I,I\cap\liu)$ is a covered
pair.
\end{proof}

\begin{remark}\label{rem:core-not-ideal}\label{rem:dim-honest}
Over an arbitrary field, Proposition~\ref{lem:core}(ii) shows that the core $\lid$ is a characteristic subalgebra. Canonical reduction therefore uses the largest characteristic ideal $\lic$ contained in the covering subalgebra, as in part (i). Part (iii) shows that $\lid=\lic$ over an algebraically closed field of characteristic zero. Note also that not every characteristic ideal of $\g$ lies
in $\liu$: over an algebraically closed field of characteristic zero, for
$\g=\mathfrak{sl}_2(\K)\oplus\mathfrak{sl}_3(\K)$ and
$\liu=\lib_2\oplus\lib_3$ (with $\lib_i$ Borel), the non-isomorphic
simple summand $\mathfrak{sl}_2(\K)\oplus0$ is characteristic but not contained in $\liu$.
\end{remark}

\subsection{Basic constructions and adjoint-nilpotent transfer}

For abelian Lie algebras, every non-zero proper subalgebra is covering. Direct sums provide further basic
constructions.

\begin{proposition}[Basic constructions]\label{prop:abelian}\label{prop:directsum}\label{prop:adjoin}
Over an arbitrary field $\K$, the following statements hold.
\begin{enumerate}
\item Let $\g$ be a finite-dimensional abelian Lie algebra with $\dim\g\ge2$, and let $0\neq\liu\subsetneq\g$ be a subalgebra. Then $(\g,\liu)$ is a
covered pair. Conversely, in the abelian case the conditions $\dim\g\geq2$ and $0\neq\liu\subsetneq\g$ are
necessary.
\item Let $r\geq1$. If $(\g_i,\liu_i)$, $1\le i\le r$, are covered pairs, then
$\big(\bigoplus_{i=1}^r\g_i,\ \bigoplus_{i=1}^r\liu_i\big)$ is a covered
pair.
\item If $(\lis,\livv)$ is a covered pair and $\mathfrak t$ is any
finite-dimensional Lie algebra, then
$(\lis\oplus\mathfrak t,\ \livv\oplus\mathfrak t)$ is a covered pair.
\end{enumerate}
\end{proposition}

\begin{proof}
\noindent\textit{(i).} Since $\g$ is abelian, $\Aut(\g)=\GL(\g)$. Fix $0\neq x\in\g$ and set
$d=\dim\liu$. Since $1\le d<\dim\g$, there is a $d$-dimensional subspace $W$ containing $x$. As $\GL(\g)$ acts transitively on the
$d$-dimensional subspaces of $\g$, there is $\varphi\in\GL(\g)$ with
$\varphi(\liu)=W$, whence $x\in\varphi(\liu)$. The zero vector lies in
every $\varphi(\liu)$, so $\g=\bigcup_{\varphi}\varphi(\liu)$. A Lie algebra of dimension at most one has no proper covering subalgebra. Moreover, the zero subalgebra cannot cover a non-zero Lie algebra. The stated conditions are therefore necessary and sufficient in the abelian case.

\noindent\textit{(ii).} Given $x=(x_1,\dots,x_r)$, choose
$\varphi_i\in\Aut(\g_i)$ and $u_i\in\liu_i$ with $x_i=\varphi_i(u_i)$.
Then $\varphi=\varphi_1\oplus\cdots\oplus\varphi_r\in\Aut(\bigoplus_i\g_i)$ satisfies
$x=\varphi(u_1,\dots,u_r)$, and $\bigoplus_{i=1}^r\liu_i$ is proper in $\bigoplus_{i=1}^r\g_i$ since each $\liu_i\subsetneq\g_i$.

\noindent\textit{(iii).} Given $(x,y)\in\lis\oplus\mathfrak t$, choose
$\varphi\in\Aut(\lis)$ and $v\in\livv$ with $x=\varphi(v)$. Then
$\Phi=\varphi\oplus\operatorname{id}_{\mathfrak t}\in\Aut(\lis\oplus\mathfrak t)$
satisfies $(x,y)=\Phi(v,y)$, and $\livv\oplus\mathfrak t$ is proper.
\end{proof}

\begin{remark}\label{rem:reduced-not-vanishing}
Reducedness does not force $\Z(\g)$ or $\nil(\g)$ to vanish even when
$\g$ is solvable: if $\g=\K^n$ is an abelian Lie algebra with $n\geq2$ and $\liu$ is a proper non-zero subspace, then $(\g,\liu)$ is a covered pair by Proposition~\ref{prop:abelian}(i). It is reduced because $\Aut(\g)=\GL(\g)$ acts transitively on non-zero vectors, so the only characteristic ideals are $0$ and $\g$. Nevertheless, $\Z(\g)=\nil(\g)=\g\neq0$.
\end{remark}

\begin{remark}\label{rem:group-template}
The group-theoretic results in the introduction distinguish two transfer properties. (i) For a finite solvable group, nilpotence of a covering subgroup implies nilpotence of the group \cite[\S2]{Brandl1981}; if a $\ast$-group has a covering subgroup of order $p^k$ for a prime $p$, its nilpotency class is at most $k$ \cite[Theorem~2]{Brandl1981}. (ii) A finite group with a solvable covering subgroup is solvable, by Brandl's reduction to the non-abelian simple case and Saxl's exclusion of proper $\Aut$-covering subgroups in non-abelian finite simple groups \cite[Proposition~2]{Saxl1988}.
\end{remark}

\begin{remark}\label{rem:why-fail}
In contrast to Remark~\ref{rem:group-template}(ii), a Borel subalgebra of a simple Lie algebra over an
algebraically closed field of characteristic zero has codimension equal to the number of positive roots. For
$\mathfrak{sl}_2$, this codimension is $1$: its Borel subalgebras are parameterized by $\mathbb P^1(\K)$, the projective line of one-dimensional subspaces of $\K^2$; every
element stabilizes a line, so the union of the Borel subalgebras is the entire Lie algebra (Example~\ref{ex:central-simple}(iii)).
\end{remark}

By Engel's theorem, if every element of a finite-dimensional Lie algebra $\g$ acts nilpotently under the adjoint map $\ad$, then $\g$ is nilpotent. This holds over an arbitrary field $\K$; see \cite[Theorem~3.2]{Humphreys}.

\begin{definition}\label{def:strong-nilpotent}
A subalgebra $\liu\le\g$ is \emph{$\ad$-nilpotent} if $\ad(x)$ is a nilpotent endomorphism of $\g$ for every
$x\in\liu$.
\end{definition}

In the Lie algebra setting, the dimension of the covering subalgebra plays the role of $k$ in Remark~\ref{rem:group-template}(i). The relevant hypothesis is nilpotence of the adjoint action on the ambient Lie algebra, not merely nilpotence of the covering subalgebra.

\begin{theorem}[Nilpotency transfer and class bounds]\label{thm:nilpotent-transfer}\label{thm:intro-nilpotent}\label{thm:class}\label{cor:1dim-class}
Let $(\g,\liu)$ be a covered pair over an arbitrary field $\K$ in which
$\liu$ is $\ad$-nilpotent.
\begin{enumerate}
\item $\g$ is nilpotent.
\item If $\dim\liu=k$, then $\g$ is nilpotent of class at most $k$.
\item In particular, if $\dim\liu=1$, then $\g$ is abelian.
\end{enumerate}
\end{theorem}

\begin{proof}
\noindent\textit{(i).} Let $x\in\g$ and choose $\varphi\in\Aut(\g)$ and $y\in\liu$ with
$x=\varphi(y)$. Then $\ad(x)=\varphi\circ\ad(y)\circ\varphi^{-1}$ is
similar to $\ad(y)$, hence nilpotent. Since $x$ was arbitrary, Engel's theorem implies
that $\g$ is nilpotent.

\noindent\textit{(ii).} By (i), $\g$ is
nilpotent. Let $r$ be its class. Lemma~\ref{lem:nilp-dimbound}(iv) gives
$r\le\dim\liu=k$.

\noindent\textit{(iii).} Applying (ii) with $k=1$ shows that $\g$ is
nilpotent of class at most $1$, so $[\g,\g]=0$.
\end{proof}

\begin{remark}\label{ex:cartan}
In contrast to Borel subalgebras, a Cartan subalgebra $\h$ of
$\mathfrak{sl}_2(\K)$ (over an algebraically closed field of
characteristic zero) is not covering: for every non-zero
$x\in\varphi(\h)$, $\ad(x)$ is semisimple, whereas
$\mathfrak{sl}_2(\K)$ contains non-zero $\ad$-nilpotent elements.
\end{remark}

\subsection{Finite-field counting and geometric dimension bounds}

Over finite fields, counting non-zero vectors yields a lower bound on the number of automorphic images of a covering subalgebra. Over algebraically closed fields of characteristic zero, the analogous dimension estimates arise from the geometry of the automorphism group. In this setting,
$\Aut(\g)$ is a smooth linear algebraic group with Lie algebra $\Der(\g)$ \cite{HumphreysAG1975}. An and \DJ{}okovi\'c established a dimension obstruction for universal subspaces \cite[Lemma~4.1]{AD2010}, recalled by Bhaumik and Mandal in \cite[Section~1, before Equation~(1)]{BM2025}. The orbit dimension bound in Theorem~\ref{thm:orbit-dimension}(iv) is its counterpart for algebraic automorphism actions.

\begin{theorem}[Counting and geometric bounds for automorphic coverings]\label{thm:finite-count}\label{cor:finite-count-equality}\label{thm:aut-dimension}\label{thm:orbit-dimension}\label{cor:orbit-der}
\begin{enumerate}
\item Let $\g$ be an $n$-dimensional Lie algebra over $\F_q$, let
$A\leq\Aut(\g)$, and let $\liu$ be a $k$-dimensional proper subalgebra,
where $1\leq k<n$. Suppose that $\g=\bigcup_{a\in A}a(\liu)$ and write
$N_A(\liu)=\{a\in A:a(\liu)=\liu\}$ and $m=[A:N_A(\liu)]$. Then one has
\[
m\geq\left\lceil\frac{q^n-1}{q^k-1}\right\rceil>q^{n-k}.
\]
\item Under the hypotheses of (i), equality in $q^n-1\leq m(q^k-1)$ holds if and only if any two
distinct images of $\liu$ under $A$ intersect trivially. In that case
$k$ divides $n$.
\item Let $(\g,\liu)$ be a covered pair over an algebraically closed field of characteristic zero. Put $G=\Aut(\g)$
and let
$N=\{a\in G:a(\liu)=\liu\}$. Then $\dim\g-\dim\liu\leq\dim\Der(\g)$.
\item Under the hypotheses of (iii), $\dim\g-\dim\liu\leq\dim G-\dim N$; equivalently, the codimension
of $\liu$ is at most the dimension of its orbit in the Grassmannian of
$\dim\liu$-dimensional subspaces of $\g$.
\item Under the hypotheses of (iii), $\dim\g-\dim\liu\leq\dim\Der(\g)-\dim\{D\in\Der(\g):D(\liu)\subseteq\liu\}$.
\end{enumerate}
\end{theorem}

\begin{proof}
\noindent\textit{(i).} By the orbit--stabilizer theorem, the number of
distinct images of $\liu$ under $A$ is $m=[A:N_A(\liu)]$. Each image contains exactly $q^k-1$ non-zero
elements, so $q^n-1\leq m(q^k-1)$. The strict inequality follows from $q^n-1=q^{n-k}(q^k-1)+(q^{n-k}-1)$.

\noindent\textit{(ii).} Equality in the union count holds precisely when
the sets of non-zero vectors in the distinct images are pairwise disjoint. It also implies that $q^k-1$ divides
$q^n-1$. Writing
$n=ak+b$ with $0\leq b<k$, we have
$q^n-1\equiv q^b-1\pmod{q^k-1}$, so $b=0$.

\noindent\textit{(iii).} The morphism $G\times\liu\to\g$,
$(\varphi,x)\mapsto\varphi(x)$, is surjective, so
$\dim\g\leq\dim G+\dim\liu=\dim\Der(\g)+\dim\liu$.

\noindent\textit{(iv).} The stabilizer $N$ is a closed algebraic
subgroup of $G$. For the surjective morphism $f\colon G\times\liu\to\g$,
$f(a,x)=a(x)$, fix $(a,x)\in G\times\liu$. The morphism
\[
N\longrightarrow f^{-1}(a(x)),\qquad n\longmapsto(an,n^{-1}(x))
\]
is an isomorphism onto its image: the inverse is the restriction of the morphism $(b,y)\mapsto a^{-1}b$. The image is the graph of the morphism $aN\to\liu$ given by $b\mapsto (a^{-1}b)^{-1}(x)$, and is closed in $G\times\liu$ because $aN$ is closed. Thus every fiber has dimension at least $\dim N$.

To apply the fiber dimension theorem, let $G^\circ$ and $N^\circ$ denote the identity components of $G$ and $N$, respectively. The irreducible components of $G$ are the finitely many cosets of $G^\circ$. Since $\g$ is irreducible and $f$ is surjective, the restriction $f_i\colon G_i\times\liu\to\g$ is dominant for at least one component $G_i$. For each $(a,x)\in G_i\times\liu$, the preceding graph construction restricted to $N^\circ$ is contained in the fiber of $f_i$ through $(a,x)$, since $N^\circ\subseteq G^\circ$ and $aN^\circ\subseteq G_i$. Its image is closed and has dimension $\dim N^\circ=\dim N$. Thus each non-empty fiber of $f_i$ has dimension at least $\dim N$.

The fiber dimension theorem for the dominant morphism between irreducible varieties gives
$\dim\g\leq\dim G_i+\dim\liu-\dim N=\dim G+\dim\liu-\dim N$.
The orbit of $\liu$ in the Grassmannian has dimension $\dim G-\dim N$, by the orbit dimension formula for an algebraic group action.

\noindent\textit{(v).} In characteristic zero both $G$ and $N$ are
smooth, and
$\operatorname{Lie}(N)=\{D\in\Der(\g):D(\liu)\subseteq\liu\}$, so the
bound follows from (iv).
\end{proof}

The counting bound in (i) is attained for an abelian Lie algebra of dimension $n\geq2$ with
$A=\GL(\g)$ and $\liu$ a line (see Example~\ref{ex:central-abelian}(i)).

Equality in parts (iv) and (v) of Theorem~\ref{thm:orbit-dimension} is attained for a line in an abelian Lie algebra of dimension
$n\geq2$ and for a Borel subalgebra of a simple Lie algebra over an algebraically closed field of characteristic zero; see Examples~\ref{ex:central-abelian}(i) and~\ref{ex:central-simple}(iii).

\subsection{Automorphism lifting in central extensions}

Automorphism lifting in central extensions can be described in terms of Lie algebra cohomology
\cite{BS1996,SAM2008,CE1948,Ellis1987,Ellis1991}. A central extension
$0\to N\to E\xrightarrow{\pi}\g\to0$ ($N\subseteq\Z(E)$)
is called \emph{$\Aut$-liftable} if every $\alpha\in\Aut(\g)$ lifts to an automorphism $\widehat\alpha\in\Aut(E)$, that is, $\pi\circ\widehat\alpha=\alpha\circ\pi$. Every such lift satisfies
$\widehat\alpha(N)\subseteq N$, and since $\widehat\alpha$ is injective and
$N$ is finite-dimensional, $\widehat\alpha(N)=N$.

The cocycle criterion in part (i) below is the central-extension specialization of the lifting criterion of Bardakov and Singh \cite[Theorems~1.1 and~1.2]{BardakovSingh2017}; the compatibility condition on the induced module structure is automatic for a central extension.

\begin{theorem}[Lifting automorphisms and coverings]\label{thm:cocycle-lift}\label{thm:lift}
Let $0\to N\to E\xrightarrow{\pi}\g\to0$ be a central extension of finite-dimensional Lie algebras.
\begin{enumerate}
\item Choose a linear section $s\colon\g\to E$ of $\pi$ and identify $N$ with the kernel of $\pi$. Define the cocycle $\omega(x,y)=[s(x),s(y)]-s([x,y])\in N$. Under the identification of $E$ with $\g\oplus N$ by $(x,m)\mapsto s(x)+m$, the bracket is $[(x,m),(y,n)]=([x,y],\omega(x,y))$. An automorphism $\alpha$ of
$\g$ lifts if and only if there exist $B\in\GL(N)$ and a linear map
$t\colon\g\to N$ such that
\[
\omega(\alpha x,\alpha y)=B\omega(x,y)+t([x,y]) \quad(x,y\in\g).
\]
Equivalently, $\alpha^*[\omega]=B_*[\omega]$ in $H^2(\g,N)$, the second Lie algebra cohomology with coefficients in the trivial module $N$. Here $[\omega]$ is the cocycle class, $\alpha^*$ denotes pullback along $\alpha$, and $B_*$ denotes the map induced by applying $B$ to the coefficients.
\item If the extension is $\Aut$-liftable and $(\g,\liu)$ is a covered pair, then $\big(E,\pi^{-1}(\liu)\big)$ is a covered pair.
\end{enumerate}
\end{theorem}

\begin{proof}
\noindent\textit{(i).} Every lift has the form $(x,m)\mapsto(\alpha x,Bm+t(x))$ since it
preserves $N$. Denote this linear map by $\widehat\alpha$. For $x,y\in\g$ and $m,n\in N$, we have
\begin{align*}
\widehat\alpha([(x,m),(y,n)])&=(\alpha([x,y]),B\omega(x,y)+t([x,y])),\\
[\widehat\alpha(x,m),\widehat\alpha(y,n)]&=([\alpha(x),\alpha(y)],\omega(\alpha x,\alpha y)).
\end{align*}
Since $\alpha$ preserves the bracket, equality of these expressions is equivalent to the displayed identity.

Conversely, given $B$ and $t$ satisfying that identity, the map $\widehat\alpha$ preserves the bracket and is invertible, with inverse $(y,n)\mapsto(\alpha^{-1}y,B^{-1}(n-t(\alpha^{-1}y)))$. It therefore lifts $\alpha$.

For the Chevalley--Eilenberg differential with trivial coefficients, $(dt)(x,y)=-t([x,y])$. Thus the identity is equivalent to $\alpha^*\omega-B_*\omega=-dt$, which proves the cohomological formulation.

\noindent\textit{(ii).} Since $\pi$ is surjective and $\liu\subsetneq\g$, $\pi^{-1}(\liu)$ is a
proper subalgebra containing $N$. Given $\widehat x\in E$, write $\pi(\widehat x)=\alpha(u)$ with
$\alpha\in\Aut(\g)$ and $u\in\liu$. Choose a lift $\widehat\alpha\in\Aut(E)$ and
$\widehat u\in\pi^{-1}(u)$. Then
$\widehat x-\widehat\alpha(\widehat u)\in N=\widehat\alpha(N)$, so
$\widehat x=\widehat\alpha(\widehat u+m)\in\widehat\alpha(\pi^{-1}(\liu))$
for some $m\in N$. Hence every element of $E$ belongs to an automorphic image of $\pi^{-1}(\liu)$, proving that $\big(E,\pi^{-1}(\liu)\big)$ is a covered pair.
\end{proof}


\section{Automorphic Coverings of Lie Algebras}\label{sec:examples}

\subsection{Class and chief length bounds}

The bounds on covering dimension arise from the intersections of covering subalgebras with characteristic ideals. Lemma~\ref{lem:characteristic-series}(iii) expresses this relationship in terms of $A$-chief series. Related covering questions for finite groups appear in \cite{Praeger1988,Praeger1994}; for the cover-avoidance of ordinary chief factors of Lie algebras, see \cite{Towers2015}.

\begin{proof}[Proof of Theorem~\ref{thm:main-structural}]
\noindent\textit{(i).} Apply Lemma~\ref{lem:characteristic-series}(iii) with
$A=\Aut(\g)$ and $V_j=I_j$. A maximal characteristic chain therefore yields $\ell_{\Aut(\g)}(\g)\leq\dim\liu$. Minimizing over all covering subalgebras yields $\ell_{\Aut(\g)}(\g)\leq\mu(\g)$.

\noindent\textit{(ii).} The lower central series
$0=\gamma_{c+1}(\g)\subsetneq\gamma_c(\g)\subsetneq\cdots\subsetneq\gamma_1(\g)=\g$
consists of characteristic ideals. Refining it to an
$\Aut(\g)$-chief series gives $c\leq\ell_{\Aut(\g)}(\g)\leq\mu(\g)$ by
(i).

\noindent\textit{(iii).} By Proposition~\ref{prop:core-charzero}(iii), $\lid$ is the largest characteristic
ideal of $\g$ contained in $\liu$. By Proposition~\ref{prop:reduce}(i),
$(\g/\lid,\liu/\lid)$ is a reduced covered pair, and subtracting $\dim\lid$
preserves the codimension.

\noindent\textit{(iv).} By Theorem~\ref{thm:main-structural}(i),
$\sum_{j=1}^t\dim\frac{\liu\cap I_j}{\liu\cap I_{j-1}}=\dim\liu=t$ with
each summand at least $1$, so every summand equals $1$. Thus
$L_j=((\liu\cap I_j)+I_{j-1})/I_{j-1}$ is a one-dimensional subspace of
$I_j/I_{j-1}$. For $\varphi\in\Aut(\g)$, write $\overline{\varphi}$ for its induced automorphism on $I_j/I_{j-1}$. The restriction equality in Lemma~\ref{lem:restriction}(i) gives $I_j=\bigcup_{\varphi\in\Aut(\g)}\varphi(\liu\cap I_j)$, whether or not $\liu\cap I_j$ is proper in $I_j$. Passing to the quotient by $I_{j-1}$ gives $I_j/I_{j-1}=\bigcup_{\varphi\in\Aut(\g)}\overline{\varphi}(L_j)$, as in Lemma~\ref{lem:restriction}(ii). 

If $I_j/I_{j-1}$ is one-dimensional, it has only one line. Otherwise $L_j$ is proper in that factor, and the quotient covering equality implies that every line is of the form $\overline{\varphi}(L_j)$. In either case, the induced action is transitive on lines.

\noindent\textit{(v).} By Theorem~\ref{thm:main-structural}(ii),
$c\leq\ell_{\Aut(\g)}(\g)\leq\mu(\g)=c$, so the lower central series is
an $\Aut(\g)$-chief series. Choose a covering subalgebra of dimension $c$;
applying (iv) to this subalgebra gives transitivity on lines of each
$\gamma_i(\g)/\gamma_{i+1}(\g)$.

For each $1\leq i\leq c-1$, the
characteristic ideal $J_i=\gamma_{i+1}(\g)+(\Z(\g)\cap\gamma_i(\g))$
lies between $\gamma_{i+1}(\g)$ and $\gamma_i(\g)$. If
$J_i=\gamma_i(\g)$, then taking brackets with $\g$ yields
$\gamma_{i+1}(\g)=[\gamma_i(\g),\g]=[\gamma_{i+1}(\g),\g]=\gamma_{i+2}(\g)$,
contradicting $i\leq c-1$. Hence $J_i=\gamma_{i+1}(\g)$, so
$\Z(\g)\cap\gamma_i(\g)\subseteq\gamma_{i+1}(\g)$ for all
$1\leq i\leq c-1$. Inducting on $i$ yields $\Z(\g)\subseteq\gamma_c(\g)$,
whence $\Z(\g)=\gamma_c(\g)$.

The identity holds for $k=0$ by definition and for $k=1$ by the preceding argument. Suppose inductively that $\Z_k(\g)=\gamma_{c+1-k}(\g)$ for some $1\leq k<c$.
The quotient $L=\g/\Z_k(\g)$ has class $c-k$, and its lower central
series is a chief series for the group induced by $\Aut(\g)$: any
intermediate invariant ideal would lift to an intermediate
characteristic ideal of $\g$. The preceding center argument uses only
this chief-series property and invariance of the center, not the
covering property. Thus $\Z(L)=\gamma_{c-k}(L)=\gamma_{c-k}(\g)/\Z_k(\g)$. Taking preimages gives $\Z_{k+1}(\g)=\gamma_{c-k}(\g)$. This completes the induction.

\noindent\textit{(vi).} Necessity follows from (v). Conversely, assume the two stated conditions. Put $W=\Z(\g)$ and $V=\g/W$, and let $\beta\colon\Lambda^2 V\to W$ be the alternating bracket map. Choose arbitrary one-dimensional subspaces $U\leq V$ and $T\leq W$. Since $\dim U=1$, we have $\Lambda^2 U=0$, so
$\beta(\Lambda^2 U)=0\subseteq T$. Moreover $\dim U+\dim T=2<\dim\g$
(as $\dim(\g/\Z(\g))\geq2$ and $\dim\Z(\g)\geq1$ in class $2$), and both
orbit conditions of Theorem~\ref{thm:main-class2}, proved below, hold by transitivity on the lines. Hence $\mu(\g)\leq2$, and (ii) yields equality. Since $0\subsetneq\Z(\g)\subsetneq\g$ is an $\Aut(\g)$-chief series by (v), any two-dimensional covering subalgebra $\liu$ satisfies, by (iv), $\dim(\liu\cap\Z(\g))=1$ and
$\dim(\liu/(\liu\cap\Z(\g)))=1$. Since $\liu$ is spanned by a central element and one further element, it is abelian.
\end{proof}

The chief length bound also holds for coverings by a subgroup of the full automorphism group.

\begin{corollary}[Chief length bounds for automorphism subgroups]\label{thm:chief-length-bound}
\begin{enumerate}
\item Let $A\leq\Aut(\g)$, and let $\liu$ be a proper subalgebra such that
$\g=\bigcup_{\alpha\in A}\alpha(\liu)$. For every $A$-chief series
$0=I_0\subsetneq I_1\subsetneq\cdots\subsetneq I_t=\g$, one has
\[
\dim\frac{\liu\cap I_i}{\liu\cap I_{i-1}}\geq1
\qquad(1\leq i\leq t).
\]
\item Under the hypotheses of (i), $\ell_A(\g)\leq\dim\liu$. In particular,
$\ell_{\Aut(\g)}(\g)\leq\mu(\g)$.
\end{enumerate}
\end{corollary}

\begin{proof}
\noindent\textit{(i).} Apply Lemma~\ref{lem:characteristic-series}(iii) to the given $A$-chief
series.

\noindent\textit{(ii).} Every successive intersection quotient is non-zero, so
$\ell_A(\g)=t\leq\dim\liu$. For $A=\Aut(\g)$, minimizing over all proper covering subalgebras yields $\ell_A(\g)\leq\mu(\g)$. If no such subalgebra exists, the inequality holds since $\mu(\g)=\infty$.

\end{proof}

\subsection{Class-two and free nilpotent Lie algebras}

In a Lie algebra of nilpotency class two, the bracket induces an alternating map from the exterior square of the quotient by the center to the center. The induced automorphism actions on these spaces govern the covering condition. For related structural and homological results on generalized Heisenberg Lie algebras and capable class-two Lie algebras, see \cite{NJ2018,J2022center,JN2022functors}.

\begin{remark}\label{rem:f32-orbits}
Unlike Heisenberg Lie algebras (Theorem~\ref{thm:main-families}(i)), a
class-$2$ Lie algebra with $\mu(\g)=2$ need not have a unique
$\Aut(\g)$-orbit of covering subalgebras of minimum dimension. For
$\g=\mathfrak f_{3,2}$ with generators $x_1,x_2,x_3$, both
$\liu_1=\langle x_1,[x_1,x_2]\rangle$ and
$\liu_2=\langle x_1,[x_2,x_3]\rangle$ are two-dimensional covering
subalgebras by Theorem~\ref{thm:main-class2} (the induced $\GL_3(\K)$-actions are transitive on lines of $\K^3$ and $\Lambda^2\K^3$), yet they lie in
distinct $\Aut(\g)$-orbits. Set $V=\g/\g'$ and identify $\g'$ with $\Lambda^2 V$ by the bracket. For a two-dimensional covering subalgebra $\liu$, choose non-zero generators $v$ of $(\liu+\g')/\g'$ and $w$ of $\liu\cap\g'$ (viewed in $\Lambda^2 V$). The vanishing of $v\wedge w$ in $\Lambda^3 V$ is independent of these choices and is preserved by the induced automorphism action, since it transforms by the third exterior power. The exterior product vanishes for $\liu_1$ but not for $\liu_2$.
\end{remark}

Transitivity on the lines of the central quotient gives a covering subalgebra containing the center, with a particularly simple core.

\begin{proposition}\label{prop:class2}
Let $\g$ be a finite-dimensional Lie algebra of nilpotency class $2$.
Set $Z=\Z(\g)$, $V=\g/Z$, and let $\pi\colon\g\to V$ be the projection.
Suppose the induced map $\rho\colon\Aut(\g)\to\GL(V)$ has image acting
transitively on the one-dimensional subspaces of $V$. Fix
$0\neq v_0\in V$ and put $\liu=\pi^{-1}(\K v_0)$. Then $\liu\subsetneq\g$
is a subalgebra and $(\g,\liu)$ is a covered pair with core $Z$.
\end{proposition}

\begin{proof}
Since $[\g,\g]\subseteq Z\subseteq\liu$, $\liu$ is a subalgebra.
It is proper because $\dim V\geq2$: otherwise the alternating bracket
on $V$ would vanish, contrary to class two.
For $x\in\g$, if $\pi(x)=0$ then $x\in Z\subseteq\liu$; otherwise choose
$\varphi\in\Aut(\g)$ with $\rho(\varphi)(\K v_0)=\K\pi(x)$, so that
$x\in\pi^{-1}(\K\pi(x))=\varphi(\liu)$. As $Z$ is characteristic and
the intersection of all lines in $V$ is zero, the core is $Z$.
\end{proof}

\begin{proof}[Proof of Theorem~\ref{thm:main-class2}]
Let $\pi\colon\g\to V=\g/W$ be the quotient map ($W=\Z(\g)$), and choose
a linear section $\sigma\colon V\to\g$. Identify $\g$ as a vector space with
$V\oplus W$ via $(v,w)\mapsto \sigma(v)+w$, with bracket
$[(v,w),(v',w')]=(0,\beta(v\wedge v'))$, where
$\beta(v\wedge v')=[\sigma(v),\sigma(v')]$.

Since $W$ is characteristic, every $\varphi\in\Aut(\g)$ has the block
form $\varphi(v,w)=(Av,Cv+Bw)$ with $A\in\GL(V)$, $B\in\GL(W)$, and
$C\in\operatorname{Hom}_{\K}(V,W)$. Conversely, any such map is
invertible and preserves the bracket if and only if
$B\beta=\beta\circ\Lambda^2 A$, that is, $(A,B)\in P_\beta$, with $C$
arbitrary.

Let $U=\pi(\liu)$ and $T=\liu\cap W$. If $\liu$ is covering, applying
$\pi$ and intersecting with $W$ yield the two orbit equalities.
Conversely, assume both equalities hold. For $(0,w)\in W$, choose
$(A,B)\in P_\beta$ and $t\in T$ with $Bt=w$; taking $C=0$ sends
$(0,t)\in\liu$ to $(0,w)$. For $(v,w)$ with $v\ne0$, choose
$(A,B)\in P_\beta$ and $u_0\in U$ with $Au_0=v$, choose $(u_0,t)\in\liu$, and
choose $C\colon V\to W$ with $Cu_0=w-Bt$ (as $Au_0=v\ne0$, extend $u_0$ to a basis of $V$ and prescribe $C$ on that basis); the resulting automorphism sends
$(u_0,t)$ to $(v,w)$. Hence $\liu$ is covering.

Finally, the dimension formula gives $\dim\liu=\dim U+\dim T$. Since $\liu$ is a subalgebra, $\beta(\Lambda^2 U)\subseteq T$. Conversely, any pair $(U,T)$ with
$\beta(\Lambda^2 U)\subseteq T$ yields the subalgebra $S=\sigma(U)+T$ of
dimension $\dim U+\dim T$ with $\pi(S)=U$ and $S\cap W=T$. Minimizing
over all admissible pairs with $\dim U+\dim T<\dim\g$ gives the formula
for $\mu(\g)$.
\end{proof}

\begin{proof}[Proof of Theorem~\ref{thm:main-families}]
\noindent\textit{(i).} Let $H=H(n)$. Since $\Z(H)=\K z$ is
characteristic and one-dimensional, every covering subalgebra $\liu$
must contain $\Z(H)$ properly. Conversely, if $\Z(H)\subsetneq\liu$,
choose $x\in\liu\setminus\Z(H)$. Writing $H=V_0\oplus\K z$ with
$[v,w]=b(v,w)z$ for a non-degenerate alternating form $b$ on $V_0$, let $\operatorname{Sp}(V_0,b)$ denote its symplectic group. Every $A\in\operatorname{Sp}(V_0,b)$ lifts to an automorphism
$v+\lambda z\mapsto A(v)+\lambda z$ of $H$. Over any field $\K$, every
non-zero vector in $V_0$ extends to a symplectic basis, so
$\operatorname{Sp}(V_0,b)$ acts transitively on non-zero vectors and on
lines of $H/\Z(H)$. Hence $\K x+\Z(H)$, and therefore $\liu$, covers $H$. It follows that $\mu(H)=2$. Each two-dimensional covering subalgebra is the preimage of a line in $H/\Z(H)$, so transitivity of the symplectic action on lines implies that these subalgebras form a single $\Aut(H)$-orbit.

\noindent\textit{(ii).} Let $\g=H(n)\oplus A(r)$ with $\g'=\K z$ and
$D=A(r)$. The characteristic chain $0<\g'<\Z(\g)<\g$ gives
$\mu(\g)\geq3$ by Theorem~\ref{thm:main-structural}(i). Choose a non-central element $x\in H(n)$ and a non-zero element $a\in D$, and set
$\liu=\K x+\K z+\K a$. As $\dim\g=2n+1+r\geq4$, this three-dimensional subalgebra is proper. The symplectic automorphisms of $H(n)$ in (i) extend by the identity on $D$, so $\Aut(\g)$ acts transitively on non-zero vectors of $\g/\Z(\g)$. On $W=\Z(\g)=\K z\oplus D$, for any
$A\in\GL(D)$ and $f\in D^*$, the map
$\psi_{A,f}(h+d)=h+A(d)+f(d)z$ is an automorphism of $\g$, acting
transitively on $W\setminus\K z$: for $\lambda z+d$ and $\lambda' z+d'$ with $d,d'\ne0$, choose $A$ with $A(d)=d'$ and $f$ with $f(d)=\lambda'-\lambda$. Since $\K z\subseteq\liu$,
Theorem~\ref{thm:main-class2} shows that $\liu$ covers $\g$, so
$\mu(\g)=3$.

\noindent\textit{(iii).} For $\g=\mathfrak f_{d,c}$, every invertible
linear substitution of the free generators $x_1,\ldots,x_d$ extends to
an automorphism of $\g$, so $\Aut(\g)$ induces $\GL(\g/\g')$. Thus the
images of $\liu=\K x_1+\g'$ are the preimages of all lines in $\g/\g'$,
which cover $\g$ with intersection $\g'$. Since
$\dim\liu=\dim\g-d+1$, Theorem~\ref{thm:main-structural}(ii) gives
$c\leq\mu(\g)\leq\dim\g-d+1$.

\noindent\textit{(iv).} Put $\g=\mathfrak f_{d,2}=V\oplus W$ with
$V=\langle x_1,\ldots,x_d\rangle$ and $W=\g'=\Z(\g)\cong\Lambda^2 V$.
For $w\in\Lambda^2 V$, define $\rk(w)$ as the rank of
the contraction map $c_w\colon V^*\to V$,
$c_{a\wedge b}(\lambda)=\lambda(a)b-\lambda(b)a$. Define also the bilinear form $b_w$ on $V^*$ by $b_w(\lambda,\nu)=\nu(c_w(\lambda))$. For a decomposable bivector $a\wedge b$, we have $b_{a\wedge b}(\lambda,\lambda)=\lambda(a)\lambda(b)-\lambda(b)\lambda(a)=0$, so $b_w$ is alternating by linearity, including in characteristic two. Relative to a basis of $V$ and its dual basis, the elementary bivectors correspond, up to sign, to the elementary alternating forms. Hence $w\mapsto b_w$ is an isomorphism from $\Lambda^2 V$ onto the space of alternating bilinear forms on $V^*$, and the rank of $b_w$ equals the rank of $c_w$. Over any field (including characteristic two), the alternating normal form implies that
the non-zero $\GL(V)$-orbits in $\Lambda^2 V$ are parameterized precisely
by the even ranks $2,4,\ldots,2m$, where $m=\lfloor d/2\rfloor$.

For the upper bound, set $e_i=[x_{2i-1},x_{2i}]$ ($1\leq i\leq m$) and
$k=\lceil\log_2(m+1)\rceil$. Partition $\{1,\ldots,m\}$ into $k$
disjoint blocks of sizes $1,2,4,\ldots,2^{k-2},m-(2^{k-1}-1)$ (or one
block of size $1$ if $k=1$). Let $z_j$ be the sum of $e_i$ over block
$j$, and put $T=\langle z_1,\ldots,z_k\rangle$. For $k\geq2$, the first $k-1$ block sizes have subset sums consisting of every integer from $0$ to $2^{k-1}-1$. The last size $s=m-(2^{k-1}-1)$ satisfies $1\leq s\leq2^{k-1}$; adjoining it gives all integers from $s$ to $m$. The two intervals together cover every integer from $0$ to $m$. For $k=1$ this holds directly. Since the supports are disjoint, the $z_j$ are linearly independent and the rank of a sum of selected $z_j$ is twice the corresponding subset sum. Thus $T$ contains elements of every rank $2r$ ($1\leq r\leq m$), hence meets
every central orbit. By Theorem~\ref{thm:main-class2},
$\liu=\K x_1\oplus T$ is a covering subalgebra of dimension $1+k$. It is proper because its image in $V$ is a line and $d\geq2$, so $\mu(\g)\leq 1+k$.

For the lower bound, let $\lis$ be any covering subalgebra of $\g$ and
put $T=\lis\cap W$, $t=\dim T$. Under the bracket identification $W\cong\Lambda^2 V$, the relation $B\beta=\beta\circ\Lambda^2 A$ defining $P_\beta$ forces $B=\Lambda^2 A$. The contraction maps transform by invertible maps on $V$ and $V^*$, so their ranks are preserved. By Theorem~\ref{thm:main-class2}, $T$ meets every central orbit. Since $\lis$ must meet both $W$ and
$\g\setminus W$, we have $\dim\lis\geq 1+t$, and $T$ must contain an
element of rank $2r$ for every $1\leq r\leq m$. 

Choose a basis $w_1,\ldots,w_t$ of $T$ successively by selecting at each step an element of minimum rank outside the span of the preceding basis elements. In particular, $\rk(w_1)=2$. Given
$w_1,\ldots,w_{j-1}$, set $W_{j-1}=\langle w_1,\ldots,w_{j-1}\rangle$
and $R_{j-1}=\sum_{i=1}^{j-1}\rk(w_i)$, which is even since all alternating ranks are even. Since $w\mapsto c_w$ is linear, rank is subadditive ($\rk(u+v)\leq\rk(u)+\rk(v)$), and $\rk(\lambda u)\leq\rk(u)$ for every $\lambda\in\K$. Thus every element of $W_{j-1}$ has rank at most $R_{j-1}$. If
$R_{j-1}<2m$, then $R_{j-1}+2\in\{2,4,\ldots,2m\}$, so there exists
$u\in T\setminus W_{j-1}$ of rank $R_{j-1}+2$. By minimality, $\rk(w_j)\leq R_{j-1}+2$. If $R_{j-1}\geq2m$, choose
$w_j$ of minimum rank outside $W_{j-1}$ as before; then its rank is at
most $2m\leq R_{j-1}+2$. In either case,
\[
\rk(w_j)\leq R_{j-1}+2=2+\sum_{i=1}^{j-1}\rk(w_i).
\]
By induction, $\rk(w_j)\leq 2^j$ for $1\leq j\leq t$.
Hence every element of $T=\langle w_1,\ldots,w_t\rangle$ has rank at most
$\sum_{j=1}^t 2^j=2(2^t-1)$. Since $T$ contains an element of rank $2m$,
we obtain $2m\leq 2(2^t-1)$, that is, $t\geq\lceil\log_2(m+1)\rceil=k$, and
therefore $\mu(\g)\geq 1+k$.
\end{proof}

For free nilpotent Lie algebras of class $c\geq3$, passage to the class-two quotient $\mathfrak f_{d,2}$ gives a stronger lower bound. The exact covering dimensions for two generators in classes three and four also distinguish equality in the nilpotency class bound from the field-dependent behavior in class four.

\begin{proof}[Proof of Theorem~\ref{thm:main-free-higher}]
\noindent\textit{(i).} Let $\liu\subsetneq\mathfrak f_{d,c}$ be a
covering subalgebra. Recall that if $L$ is a finite-dimensional nilpotent Lie algebra and $S\leq L$ satisfies $S+L'=L$, then $S=L$. Indeed, $\gamma_i(L)$ is spanned by iterated brackets of length $i$ of elements of $L$. Write each entry as a sum of an element of $S$ and an element of $L'=\gamma_2(L)$. Expanding by multilinearity, the terms with all entries in $S$ belong to $S$ because $S$ is a subalgebra. Every remaining term belongs to $\gamma_{i+1}(L)$ by the commutator relation $[\gamma_p(L),\gamma_q(L)]\subseteq\gamma_{p+q}(L)$ for positive integers $p,q$. Hence $\gamma_i(L)\subseteq S+\gamma_{i+1}(L)$ for each $i\geq2$. Iterating and using nilpotence yields $L=S$.

In particular, every maximal subalgebra contains $L'$, and the preimages of hyperplanes in $L/L'$ are maximal. Their intersection is $L'$, so $\Frat(L)=L'$.

Consequently, $\gamma_3(\mathfrak f_{d,c})\subseteq\mathfrak f_{d,c}'=\Frat(\mathfrak f_{d,c})$, and $\liu+\gamma_3(\mathfrak f_{d,c})\subsetneq\mathfrak f_{d,c}$. The ideal $\gamma_3(\mathfrak f_{d,c})$ is characteristic. By
Lemma~\ref{lem:quotient}(ii), $(\liu+\gamma_3)/\gamma_3$ covers
$\mathfrak f_{d,c}/\gamma_3\cong\mathfrak f_{d,2}$, so its dimension is
at least $\mu(\mathfrak f_{d,2})=1+\lceil\log_2(\lfloor d/2\rfloor+1)\rceil$
by Theorem~\ref{thm:main-families}(iv). On the other hand,
Lemma~\ref{lem:nilp-dimbound}(iv) applied to the steps $i=3,\ldots,c$ gives
$\dim(\liu\cap\gamma_3(\mathfrak f_{d,c}))\geq c-2$. Summing yields the
bound.

\noindent\textit{(ii).} By Theorem~\ref{thm:main-structural}(ii),
$\mu(\mathfrak f_{2,3})\geq3$. Let $\mathfrak f_{2,3}$ have basis
$x,y$, $z=[x,y]$, $u=[z,x]$, $v=[z,y]$, and put
$\liu=\langle x,z,u\rangle$ (a three-dimensional subalgebra since
$[x,z]=-u$). Let $w=ax+by+cz+pu+qv\in\mathfrak f_{2,3}$. If
$(a,b)\neq(0,0)$, then the image of $w$ in the abelianization extends to a basis of that quotient. Lifting the other basis vector gives a generating pair by the Frattini property proved in (i). Relative freeness gives an endomorphism taking the original generators to this pair; it is surjective and, since the Lie algebra is finite-dimensional, invertible. Thus there is $\varphi\in\Aut(\mathfrak f_{2,3})$ with $\varphi(x)=w$.
If $a=b=0$ and $c\neq0$, the substitution $x\mapsto x+\alpha z$, $y\mapsto y+\beta z$ extends by relative freeness and is an automorphism by (i), since it induces the identity on the abelianization. It sends $cz\in\liu$ to $cz-c\beta u+c\alpha v$;
choosing $\beta=-p/c$ and $\alpha=q/c$ yields $w$. If $a=b=c=0$ and
$w=pu+qv\neq0$, choose $A\in\operatorname{SL}_2(\K)$ with
$A(x)=px+qy$; the induced automorphism fixes $z$ and sends $u=[z,x]$ to
$w$. The zero element belongs to $\liu$ itself. Thus $\liu$ covers $\mathfrak f_{2,3}$ and $\mu(\mathfrak f_{2,3})=3$.

\noindent\textit{(iii).} Put $\g=\mathfrak f_{2,4}$, with free generators $x,y$, and write $z=[x,y]$, $u=[z,x]$, $v=[z,y]$, and $\gamma_i=\gamma_i(\g)$. Let $\liu$ be any covering subalgebra. The center $\gamma_4$ has basis $e_1=[[z,x],x]$, $e_2=[[z,x],y]=[[z,y],x]$, $e_3=[[z,y],y]$,
where the equality of the two expressions for $e_2$ follows from the Jacobi identity. Indeed, the fourth layer is spanned by the brackets of $u,v$ with $x,y$. Independence of $e_1,e_2,e_3$ can also be seen in the free associative algebra on $x,y$, with the commutator bracket and with words of length at least five set equal to zero: the three brackets have distinct multidegrees, and the coefficients of $yxxx$, $xxyy$, and $xyyy$ in their respective expansions are $-1,-1,1$. Thus independence holds in every characteristic. No non-zero element in a lower homogeneous layer is central. In degree one, a non-zero element has a non-zero bracket with an independent element of the generating space; in degree two, $[z,x]=u\ne0$; and in degree three, $[au+bv,x]=ae_1+be_2\ne0$ whenever $(a,b)\ne(0,0)$. Since brackets of distinct homogeneous degrees cannot cancel, it follows that $\Z(\g)=\gamma_4$.

Relative to the ordered basis $(x+\g',y+\g')$ of the abelianization, write the matrix induced by an automorphism in column convention as $A=\left(\begin{smallmatrix}a&c\\b&d\end{smallmatrix}\right)\in\GL_2(\K)$. The corresponding linear substitution is $x\mapsto ax+by$, $y\mapsto cx+dy$, with $\Delta=ad-bc\ne0$. The linear substitution sends $z$ to $\Delta z$, and direct bracketing gives
\[
\begin{aligned}
e_1&\mapsto\Delta(a^2e_1+2ab e_2+b^2e_3),\\
e_2&\mapsto\Delta(ac e_1+(ad+bc)e_2+bd e_3),\\
e_3&\mapsto\Delta(c^2e_1+2cd e_2+d^2e_3).
\end{aligned}
\]
Terms of degree at least two added to the generator images do not affect these formulas because every resulting extra bracket has length at least five. Thus every automorphism acts on $\gamma_4$ through the representation $\det(A)\operatorname{Sym}^2(A)$, where $\operatorname{Sym}^2(A)$ is the induced action on the second symmetric power and $\det(A)$ acts by scalar multiplication.

Identify $ae_1+be_2+ce_3$ with the binary quadratic polynomial
$aX^2+bXY+cY^2$. The determinant factor acts by a non-zero scalar and therefore does not change the induced action on projective space. For a binary quadratic polynomial $pX^2+qXY+rY^2$, write its discriminant as $D=q^2-4pr$. Under an invertible linear substitution with determinant $\Delta$, the discriminant is multiplied by $\Delta^2$; the additional scalar twist by $\Delta$ multiplies it by another factor of $\Delta^2$. These identities are polynomial identities over the integers and hold in every characteristic. Thus the vanishing of $D$ is invariant under the induced automorphism action and non-zero scalar multiplication, including in characteristic two. It vanishes on $e_1$ but not on $e_2$. Since $\gamma_4=\Z(\g)$ is characteristic, Lemma~\ref{lem:restriction}(i) requires $\liu\cap\gamma_4$ to meet every orbit in $\gamma_4$. A line cannot contain elements with both vanishing and non-vanishing discriminant. Hence $\dim(\liu\cap\gamma_4)\geq2$.

Since $\gamma_4\subseteq\Frat(\g)$,
the image of a proper covering subalgebra in $\g/\gamma_4$ is proper
and covering. Since $\g/\gamma_4\cong\mathfrak f_{2,3}$, part (ii) and the dimension formula $\dim\liu=\dim((\liu+\gamma_4)/\gamma_4)+\dim(\liu\cap\gamma_4)$ give $\dim\liu\geq3+2=5$.

In characteristic two the displayed action on $e_1,e_2,e_3$ shows that the subspace $Q=\langle e_1,e_3\rangle$ is characteristic (and central). Lemma~\ref{lem:restriction}(i) therefore also applies to $Q$, and $\liu\cap Q$ must meet every orbit in $Q$. If $\K$ is imperfect, choose $\lambda\notin\K^{(2)}$. The
polynomials $X^2$ and $X^2+\lambda Y^2$ have distinct projective orbits,
since only the first admits a non-trivial zero over $\K$. Consequently
$\dim(\liu\cap Q)\geq2$, and meeting the orbit of $e_2$ requires a
further dimension in $\liu\cap\gamma_4$. This gives $\dim\liu\geq6$.

For the upper bounds, choose
\[
T=\begin{cases}
\langle e_1,e_3\rangle,&\operatorname{char}\K\ne2,\\
\langle e_1,e_2+e_3\rangle,&\operatorname{char}\K=2,\ \K\text{ perfect},\\
\gamma_4,&\operatorname{char}\K=2,\ \K\text{ imperfect}.
\end{cases}
\]
Each $T$ meets every projective orbit in $\gamma_4$. Indeed, in
characteristic different from two every binary quadratic polynomial
is diagonalizable. In characteristic two over a perfect field, a
non-zero polynomial with zero mixed coefficient is a square of a
linear form. Suppose the mixed coefficient $b$ is non-zero and $c=0$. If $a\ne0$, interchanging $X$ and $Y$ makes the coefficient of $Y^2$ non-zero while preserving the mixed coefficient. If $a=0$, the substitution $X\mapsto X+Y$, $Y\mapsto Y$ transforms $bXY$ into $bXY+bY^2$, with both coefficients non-zero. With $b,c\ne0$,
replacing $Y$ by $(b/c)Y$ transforms the polynomial into $aX^2+(b^2/c)(XY+Y^2)$, where $a,b,c$ denote the coefficients after the initial substitution. Thus the polynomial is projectively equivalent to an element of
$\langle e_1,e_2+e_3\rangle$. Since $T$ is a linear subspace, the determinant twist does not affect whether it meets a projective orbit. In the imperfect characteristic-two case, $T=\gamma_4$ already contains every orbit.

Put $\liu=\langle x,z,u\rangle+T$. This is a proper subalgebra since
$[x,z]=-u$, $[x,u]=-e_1\in T$, and $T$ is central; also $[z,u]=0$ because the bracket has degree five. The vectors $x,z,u$ belong to distinct homogeneous components of degrees one, two, and three, whereas $T$ lies in degree four. Hence $\langle x,z,u\rangle\cap T=0$ and $\dim\liu=3+\dim T$. Elements outside
$\gamma_2$ are covered by images of $x$, by relative freeness and the
Frattini property. For $w\in\gamma_2\setminus\gamma_3$, the class-three
argument in (ii), lifted by the same generator substitutions, reduces
$w$ to $cz+r$ with $c\ne0$ and $r\in\gamma_4$, by applying the inverse of a substitution sending $cz$ to the image of $w$ modulo $\gamma_4$. The automorphism
$x\mapsto x+\alpha u+\beta v$, $y\mapsto y+\gamma u+\delta v$ sends $z$
to $z-\gamma e_1+(\alpha-\delta)e_2+\beta e_3$. The three coefficients can be chosen independently; multiplying by $c\ne0$ shows that every $cz+r$ is an automorphic image of $cz$. Thus all such elements are covered.

For $w\in\gamma_3\setminus\gamma_4$, an $\operatorname{SL}_2(\K)$
substitution reduces it to $u+r$. In all three cases
$T+\langle e_1,e_2\rangle=\gamma_4$. Write $r=t+p e_1+q e_2$ with
$t\in T$. The substitution $x\mapsto x+qz$, $y\mapsto y-pz$ fixes
$\gamma_4$ and sends $u+t$ to $u+t+p e_1+q e_2$, as is seen by first computing $z\mapsto z+p u+q v$ modulo $\gamma_4$ and then bracketing with $x+qz$. Each of the substitutions in this argument induces an invertible map on $\g/\g'$ and hence is an automorphism by relative freeness and the Frattini property. Finally, the central
layer is covered by the projective orbit property of $T$. Hence
$\liu$ is covering, of dimension $3+\dim T$, proving the formula.
\end{proof}

A question suggested by the Neumann--Praeger boundedness problem \cite{Praeger1994,FHS2024} is whether the codimension $\dim\g-\dim\liu$ of a covering subalgebra can be bounded solely in terms of the $\Aut(\g)$-chief length $\ell_{\Aut(\g)}(\g)$. The following families show that no such bound exists.

\begin{proposition}\label{prop:NP-families}
Over an arbitrary field $\K$:
\begin{enumerate}
\item For the Heisenberg covering $(H(n),\liu)$ with $n\geq1$ and $\liu=\K x_1+\K z$, we have
$\dim H(n)-\dim\liu=2n-1$, core $\lid=\Z(H(n))$, and
$\ell_{\Aut(H(n))}(H(n))=2$.
\item For $\g=\mathfrak f_{n,2}$ ($n\ge2$), the covering $(\g,\liu)$ with $\liu=\K x_1+\g'$ has $\dim\mathfrak f_{n,2}-\dim\liu=n-1$, core
$\lid=\g'$, and $\ell_{\Aut(\mathfrak f_{n,2})}(\mathfrak f_{n,2})=2$.
\end{enumerate}
\end{proposition}

\begin{proof}
The dimensions follow from the displayed covering subalgebras, and the core in (ii) is given by Theorem~\ref{thm:main-families}(iii). For $H(n)$, Theorem~\ref{thm:main-families}(i) gives transitivity on the lines of $H(n)/\Z(H(n))$, so the core in (i) is $\Z(H(n))$ by Proposition~\ref{prop:class2}. Moreover, the symplectic similitude group acts irreducibly
on $H(n)/\Z(H(n))\cong\K^{2n}$, giving $\Aut$-chief length $2$. For
$\mathfrak f_{n,2}$, both $\g/\g'\cong\K^n$ and
$\g'\cong\Lambda^2\K^n$ are irreducible $\GL_n(\K)$-modules over every field. To verify the latter assertion, take a non-zero invariant subspace $S$ of $\Lambda^2\K^n$. If $n=2$, the assertion follows from dimension one. Otherwise, choose $w\in S$ having a non-zero coefficient of $v_i\wedge v_j$ in the exterior basis associated with a basis $v_1,\ldots,v_n$. Choose $k$ distinct from $i,j$. The transvection $a$ sending $v_i$ to $v_i+v_k$ and fixing the other basis vectors yields $a(w)-w=v_k\wedge v$ for some $v$ with non-zero $v_j$-coefficient. This is a non-zero decomposable bivector in $S$. Such bivectors form a single $\GL_n(\K)$-orbit and span the exterior square, so $S=\Lambda^2\K^n$. Thus $0\subsetneq\g'\subsetneq\g$ is an $\Aut(\g)$-chief series, and $\ell_{\Aut(\g)}(\g)=2$.
\end{proof}

\begin{remark}\label{rem:NP-evidence}
Proposition~\ref{prop:NP-families} shows that no function of
$\ell_{\Aut(\g)}(\g)$ alone can bound the reduced codimension
$\dim\g-\dim\liu$. Even adjoining the outer derivation dimension
$\dim(\Der(\g)/\ad(\g))$ does not suffice: for $\g=\mathfrak{sl}_n(\K)$
over an algebraically closed field of characteristic zero,
$\ell_{\Aut(\g)}(\g)=1$ and $\Der(\g)/\ad(\g)=0$, yet the reduced Borel
covering has codimension $\binom n2$. By contrast,
Theorem~\ref{thm:aut-dimension}(iii) bounds the codimension by $\dim\Der(\g)$.

The chief length bound is strict over every field for $\g=\mathfrak f_{10,2}$. In the notation of Theorem~\ref{thm:main-families}(iv), the block sizes $1,2,2$ give the central subspace
\[
T=\langle [x_1,x_2],\ [x_3,x_4]+[x_5,x_6],\ [x_7,x_8]+[x_9,x_{10}]\rangle.
\]
Its elements meet every alternating rank $2,4,6,8,10$, so $\K x_1+T$ is a four-dimensional covering subalgebra, and that theorem proves it is minimal. Proposition~\ref{prop:NP-families}(ii) gives $\ell_{\Aut(\g)}(\g)=2<4=\mu(\g)$.
\end{remark}

\subsection{Semisimple Lie algebras and field dependence}

Over fields that are not algebraically closed, a split Borel subalgebra need not be covering: the characteristic polynomial of an adjoint operator may fail to split over the base field.

\begin{proposition}[Covering properties of low-rank and simple Lie algebras]\label{prop:finite-field}\label{prop:chief-fail}\label{prop:simple}
\begin{enumerate}
\item Let $q$ be odd and let $\lib$ be the subalgebra of upper-triangular
traceless matrices in $\g=\mathfrak{sl}_2(\F_q)$. Then $\lib$ is not a covering subalgebra of $\g$. More generally, over an arbitrary field $\K$, write $\K^\times=\K\setminus\{0\}$ and $(\K^\times)^2=\{a^2:a\in\K^\times\}$. Then
\[
\mu(\mathfrak{sl}_2(\K))=
\begin{cases}
2,&\operatorname{char}\K=2,\\
2,&\operatorname{char}\K\ne2,\ (\K^\times)^2=\K^\times,\\
\infty,&\operatorname{char}\K\ne2,\ (\K^\times)^2\ne\K^\times.
\end{cases}
\]
In the second case the upper-triangular traceless subalgebra is covering.
\item Let $\K$ be algebraically closed of characteristic zero. For $\g=\mathfrak{sl}_2(\K)$ and a Borel subalgebra $\lib$, $(\g,\lib)$ is a covered pair in which $\g$ is simple and $\lib$ is solvable. Thus solvability does not transfer from a covering subalgebra to the ambient Lie algebra (compare the group-theoretic setting in \cite{Praeger1988}).
\item Let $\K$ be algebraically closed of characteristic zero. If $\g$ is a non-abelian simple Lie algebra over $\K$ and
$(\g,\liu)$ is a covered pair, then its core
$\lid=\bigcap_{\varphi\in\Aut(\g)}\varphi(\liu)$ is zero, and
$(\g,\liu)$ is reduced.
\end{enumerate}
\end{proposition}

\begin{proof}
\noindent\textit{(i).} For $Y\in\lib$ with diagonal entries $a,-a$, the characteristic
polynomial of $\ad Y$ is $t(t^2-4a^2)$, which splits over $\F_q$.
Choosing a non-square $\delta\in\F_q$ and setting
$X=\left(\begin{smallmatrix}0&\delta\\1&0\end{smallmatrix}\right)$, the
characteristic polynomial of $\ad X$ is $t(t^2-4\delta)$, which does not
split over $\F_q$. Since $\ad\varphi(Y)$ is similar to $\ad Y$
for every $\varphi\in\Aut(\g)$, $X$ lies in no $\varphi(\lib)$.

The same spectral obstruction applies to any field $\K$ of characteristic different from two containing a non-square $\delta$. Write $L=\mathfrak{sl}_2(\K)$. No line can cover $L$: the vanishing of $\operatorname{tr}(x^2)$ is invariant under automorphisms, since $\operatorname{tr}((\ad x)^2)=4\operatorname{tr}(x^2)$, and it vanishes on the elementary matrix $E_{12}$ but not on $\operatorname{diag}(1,-1)$, where $E_{ij}$ denotes the elementary matrix with a single $1$ in position $(i,j)$. For a non-zero $x\in L$, its centralizer in the full matrix Lie algebra is $\K I+\K x$, where $I$ is the identity matrix (a non-scalar $2\times2$ matrix has a cyclic vector). As $\operatorname{tr}(I)=2\ne0$, its centralizer in $L$ is the line $\K x$. Thus any two-dimensional subalgebra $S$ of $L$ is non-abelian and has a basis $h,e$ with $[h,e]=e$. The cyclic property of trace gives $\operatorname{tr}(e^2)=\operatorname{tr}([h,e]e)=0$, so $e^2=0$ by the Cayley--Hamilton theorem. The line $\ker e$ in $\K^2$ is $h$-invariant because $eh=he-e$. Hence $S$ is conjugate by an invertible $2\times2$ matrix to the upper-triangular traceless subalgebra. The spectral obstruction proves that no such $S$ covers $L$; therefore $\mu(L)=\infty$.

If $\operatorname{char}\K\ne2$ and every non-zero element of $\K$ is a square, the characteristic polynomial $t^2+\det(x)$ of every $x\in L$ splits over $\K$. Each $x$ therefore stabilizes a line in $\K^2$, and all line stabilizers are conjugate. The upper-triangular traceless subalgebra covers $L$ and, by the line obstruction above, has minimum dimension. Finally, in characteristic two, the elementary matrices $E_{12},E_{21}$ and the identity matrix form a basis of $L$, with $[E_{12},E_{21}]=I$ and $I$ central. Thus $L\cong H(1)$, and Theorem~\ref{thm:main-families}(i) gives $\mu(L)=2$.

\noindent\textit{(ii).} By Theorem~\ref{thm:main-semisimple}(i),
$(\mathfrak{sl}_2(\K),\lib)$ is a covered pair, while
$\mathfrak{sl}_2(\K)$ is a three-dimensional simple Lie algebra, whereas $\lib$ is a two-dimensional solvable Lie algebra.

\noindent\textit{(iii).} By Proposition~\ref{prop:core-charzero}(iii), $\lid$
is an ideal of $\g$ contained in $\liu\subsetneq\g$. Simplicity forces
$\lid=0$, and Proposition~\ref{cor:reduced-core}(iv) gives reducedness.
\end{proof}

In particular, Proposition~\ref{prop:finite-field}(i) gives $\mu(\mathfrak{sl}_2(\F_2))=2$ and $\mu(\mathfrak{sl}_2(\F_q))=\infty$ for every odd $q$. Over $\mathbb Q$ the value is also infinite, whereas it is two over its algebraic closure. These examples distinguish the effects of characteristic and scalar extension.

Over $\mathbb C$, Bhaumik and Mandal \cite[Corollary~2.10, Proposition~2.14 and Theorem~2.15]{BM2025} established universality of Borel subalgebras and the parabolic characterization for the adjoint action of the complex reductive group arising as the complexification of a compact connected group. Their necessity argument also uses a regular nilpotent element and its simple root components. The compact adjoint action is contained in the complex inner automorphism action, which is contained in the full complex Lie algebra automorphism action. Conversely, Theorem~\ref{thm:main-semisimple}(i) shows that a proper Lie subalgebra covering under the full automorphism group must be parabolic. Its necessity argument uses invariants of the full automorphism group and is valid over every algebraically closed field of characteristic zero. For compact semisimple real Lie algebras, part (ii) similarly extends the maximal rank characterization of \cite[Theorem~2.8]{BM2025} from the adjoint action to the full automorphism group. In particular, the minimum dimensions in (i) over $\mathbb C$ and in (ii) agree with those already implied by the corresponding adjoint-action characterizations.

\begin{proof}[Proof of Theorem~\ref{thm:main-semisimple}]
Let $\Inn(\g)$ denote the inner automorphism group. Over an algebraically closed field of characteristic zero, it is generated by the exponentials of nilpotent inner derivations; in the compact real case, it is generated by $\exp(\ad x)$ for $x\in\g$.

\noindent\textit{(i).} Put $r=\operatorname{rk}\g$ and $m=\dim\g$, and
let $P\colon\g\to\K^m$ send $x$ to the non-leading coefficients of the
characteristic polynomial of $\ad x$. Then $P$ is an $\Aut(\g)$-invariant
polynomial map, so $P(\g)=P(\liu)$ for any covering subalgebra $\liu$.
For a Cartan subalgebra $\h$ with root system $\Phi$, the characteristic
polynomial of $\ad h$ ($h\in\h$) is $t^r\prod_{\alpha\in\Phi}(t-\alpha(h))$.
The multiset of root values $\alpha(h)$ is determined by the characteristic polynomial after removing the factor $t^r$. There are only finitely many assignments of these values to the roots, and each assignment determines at most one $h$ because $\Phi$ spans $\h^*$. Thus $P|_{\h}$ has finite fibers, so
$\dim\overline{P(\h)}=\dim\h=r$ (Zariski closure). Hence
\[
r=\dim\overline{P(\h)}\leq\dim\overline{P(\liu)}\leq\dim\liu.
\]
Every $x\in\g$ lies in a maximal solvable (Borel) subalgebra, and
all Borel subalgebras are $\Inn(\g)$-conjugate, so every Borel
subalgebra (and every proper parabolic subalgebra) is covering. Since a
Borel subalgebra has dimension $(\dim\g+r)/2$, this gives the upper
bound.

Now suppose $\liu\subsetneq\g$ is a proper solvable covering subalgebra.
Then $\liu$ is contained in some Borel subalgebra $\lib=\h\oplus\lin$,
where $\Phi^+$ is the positive root system determined by $\lib$, $\Delta\subseteq\Phi^+$ is its set of simple roots, $\g_\alpha$ denotes the root space for $\alpha$, and $\lin=[\lib,\lib]=\bigoplus_{\alpha\in\Phi^+}\g_\alpha$. Let
$\pi_{\h}\colon\lib\to\h$ be the projection modulo $\lin$. In a
basis of $\g$ consisting of root vectors for all positive and negative roots together with a basis of $\h$, ordered by decreasing root height (with $\h$ assigned height zero), $\ad(x)$ for $x\in\lib$ is upper triangular with the same diagonal entries as $\ad(\pi_{\h}(x))$: bracketing with any positive root vector strictly increases height whenever the bracket is non-zero. Consequently,
$P(\liu)=P(\pi_{\h}(\liu))$. The finite-fiber bound above gives
\[
r=\dim\overline{P(\h)}\leq\dim\overline{P(\pi_{\h}(\liu))}\leq\dim\pi_{\h}(\liu)\leq\dim\h=r,
\]
whence $\pi_{\h}(\liu)=\h$.

Let $\mathfrak t$ be a Cartan subalgebra of the solvable Lie algebra $\liu$ and let $\liu^\infty=\bigcap_{i\geq1}\gamma_i(\liu)$ be the terminal term of its lower central series. Then $\liu=\mathfrak t+\liu^\infty$
with $\liu^\infty\subseteq[\liu,\liu]\subseteq\lin$, so
$\pi_{\h}(\mathfrak t)=\h$. Choose $x\in\mathfrak t$ such that
$h=\pi_{\h}(x)$ is regular ($\alpha(h)\neq0$ for all $\alpha\in\Phi$).
Then $\ad(x)$ has the same characteristic polynomial as $\ad_\g(h)$,
so the zero eigenvalue has multiplicity $r$. Write the Jordan decomposition
$x=x_s+x_n$ in $\g$. The commuting nilpotent part does not change the
characteristic polynomial of $\ad(x_s)$; hence the centralizer of $x_s$
has dimension $r$. Since $x_s$ is semisimple, it belongs to a Cartan subalgebra of $\g$ of dimension $r$, which is toral and contained in its centralizer. Equality of dimensions shows that this Cartan subalgebra is the centralizer of $x_s$. Since $x_n$ belongs to that centralizer and is adjoint-nilpotent, whereas the Cartan subalgebra is toral, $\ad(x_n)=0$. The center of $\g$ is zero, so $x_n=0$. Thus $x$ is regular
semisimple and $\mathfrak h_0=\mathfrak z_\g(x)=\{y\in\g:[y,x]=0\}$ is a Cartan subalgebra of $\g$. Since $\mathfrak t$ is a subalgebra containing $x$, it is invariant under $\ad(x)$. Semisimplicity of $x$ makes the restriction $\ad(x)|_{\mathfrak t}$ diagonalizable, while nilpotence of $\mathfrak t$ makes the restriction nilpotent. Thus $\ad(x)|_{\mathfrak t}=0$, so $\mathfrak t\subseteq\mathfrak h_0$.
Comparing dimensions ($\dim\mathfrak t\geq\dim\h=r=\dim\mathfrak h_0$) yields
$\mathfrak t=\mathfrak h_0\subseteq\liu$. Replacing $\h$ by $\mathfrak h_0$ (conjugate in
$\lib$), we may assume $\h\subseteq\liu\subseteq\lib$. Thus $\liu$ is
$\ad(\h)$-invariant, so $\liu=\h\oplus\bigoplus_{\alpha\in S}\g_\alpha$
for some $S\subseteq\Phi^+$.

A regular nilpotent element of $\g$ has nilpotent adjoint map and centralizer of dimension $r$. Such an element can be constructed over $\K$ as follows. Choose simple root vectors $e_\alpha,f_\alpha$ normalized so that $[e_\alpha,f_\alpha]=h_\alpha$ is the corresponding simple coroot. Take $h_*$ satisfying $\alpha(h_*)=2$ for every $\alpha\in\Delta$, and write $h_*=\sum_{\alpha\in\Delta}c_\alpha h_\alpha$. Then $e=\sum_{\alpha\in\Delta}e_\alpha$, $f=\sum_{\alpha\in\Delta}c_\alpha f_\alpha$, and $h_*$ form an $\mathfrak{sl}_2$-triple: distinct simple roots have no difference that is a root, so $[e,f]=h_*$, $[h_*,e]=2e$ and $[h_*,f]=-2f$. In the adjoint representation of this triple all $h_*$-weights are even and its zero-weight space is $\h$. As $e$ is a sum of positive root vectors, $\ad(e)$ is nilpotent by the height ordering. By complete reducibility and the weight structure of irreducible $\mathfrak{sl}_2$-modules (see \cite{Humphreys}), each summand contributes one dimension to both the zero-weight space and $\ker\ad(e)$. Thus $\dim\ker\ad(e)=r$, and $e$ is regular nilpotent. Since $\liu$ is covering, some automorphic image $e'$ of $e$ belongs to $\liu$. In fact, $e'\in\lin$ because its adjoint characteristic polynomial is a power of $t$ and the roots span $\h^*$.

If the simple root component of $e'$ at some $\alpha\in\Delta$ were zero, the subspace $[\lib,e']$ would have zero component at $\alpha$ as well: brackets with $\h$ preserve each root space and brackets of two positive root spaces cannot have a simple root component. Hence $\dim[\lib,e']\leq\dim\lin-1$. But
\[
\dim[\lib,e']=\dim\lib-\dim\mathfrak z_{\lib}(e')
\geq\dim\lib-r=\dim\lin,
\]
where $\mathfrak z_{\lib}(e')$ is the centralizer of $e'$ in $\lib$. This contradiction shows that every simple root component is non-zero, so $\Delta\subseteq S$. Because the
simple root spaces generate $\lin$, we obtain $\lin\subseteq\liu$, and
hence $\liu=\lib$.

Finally, let $\liu\subsetneq\g$ be an arbitrary proper covering
subalgebra. By Levi's theorem in characteristic zero, write
$\liu=\lis\ltimes\lir$, where $\lir=\rad(\liu)$ is the solvable radical
of $\liu$ and $\lis$ is a semisimple subalgebra (possibly zero). Choose
a Borel subalgebra $\lib_{\lis}$ of $\lis$ (with $\lib_{\lis}=0$ if
$\lis=0$) and set $\lib_{\liu}=\lib_{\lis}\oplus\lir$. Then $\lib_{\liu}$
is a proper solvable subalgebra of $\g$. For any $x=s+r\in\liu$
($s\in\lis$, $r\in\lir$), $s$ lies in some Borel subalgebra of $\lis$,
which is conjugate to $\lib_{\lis}$ by a product of automorphisms
$\exp(\ad_{\lis}(e_i))$ with $e_i\in\lis$ adjoint-nilpotent, by Borel conjugacy under the inner automorphism group of a semisimple Lie algebra (see \cite{Humphreys}). Since $\lis$ is semisimple and the field is algebraically closed of characteristic zero, finite-dimensional representations preserve the abstract Jordan decomposition. In particular, each such $e_i$ acts nilpotently in every finite-dimensional $\lis$-module, including $\g$ under the restricted adjoint action. Hence
$\psi=\prod_i\exp(\ad_{\g}(e_i))\in\Inn(\g)$ is a well-defined
automorphism of $\g$ preserving $\liu$, $\lis$, and $\lir$: each $\ad_{\g}(e_i)$ preserves these subspaces since $e_i\in\lis\subseteq\liu$ and $\lir$ is an ideal of $\liu$. The inverse exponentials preserve them as well. Consequently $\psi$ restricts on $\lis$ to the specified inner automorphism, with
$\psi^{-1}(s)\in\lib_{\lis}$. Thus
$\psi^{-1}(x)=\psi^{-1}(s)+\psi^{-1}(r)\in\lib_{\lis}+\lir=\lib_{\liu}$,
so $\liu=\bigcup_{\psi\in N_{\Inn(\g)}(\liu)}\psi(\lib_{\liu})$, where $N_{\Inn(\g)}(\liu)=\{\psi\in\Inn(\g):\psi(\liu)=\liu\}$. Combining this
with $\g=\bigcup_{\varphi\in\Aut(\g)}\varphi(\liu)$ shows that
$\lib_{\liu}$ is a proper solvable covering subalgebra of $\g$. By the
solvable case just proved, $\lib_{\liu}$ is a Borel subalgebra of $\g$.
Since $\lib_{\liu}\subseteq\liu$, $\liu$ is a proper parabolic
subalgebra of $\g$, and
$\dim\liu\geq\dim\lib_{\liu}=\tfrac12(\dim\g+\operatorname{rk}\g)$,
with equality precisely when $\liu=\lib_{\liu}$ is a Borel subalgebra.

\noindent\textit{(ii).} Let $\mathfrak t$ be a maximal toral subalgebra of $\g$ and put $r=\dim_{\mathbb R}\mathfrak t=\operatorname{rk}\g$. By the maximal torus theorem for compact connected Lie groups
\cite{Knapp1996}, every element of $\g$ is $\Inn(\g)$-conjugate to an
element of $\mathfrak t$. Since $\mathfrak t$ is abelian and $\g$ is non-zero semisimple, $\mathfrak t\subsetneq\g$. Thus $\mathfrak t$ is a proper covering subalgebra and $\mu(\g)\leq r$. 

Conversely, suppose $\liu$ covers $\g$. Extend the polynomial map $P$ from (i) to the complexification $\g_{\mathbb C}=\g\otimes_{\mathbb R}\mathbb C$. All Zariski closures below are taken in the relevant complex affine spaces. The Zariski density of $\g$ in $\g_{\mathbb C}$ gives
\[
\overline{P(\g_{\mathbb C})}=\overline{P(\g)}=\overline{P(\liu)}\subseteq\overline{P(\liu_{\mathbb C})}.
\]
Indeed, polynomials vanishing on $P(\g)$ pull back to polynomials vanishing on the Zariski-dense real form $\g$, hence vanish on $P(\g_{\mathbb C})$. The middle equality follows from the covering property.
Since $\mathfrak t_{\mathbb C}$ is a Cartan subalgebra of
$\g_{\mathbb C}$ of dimension $r$, part (i) gives
$r=\dim\overline{P(\mathfrak t_{\mathbb C})}\leq\dim\overline{P(\liu_{\mathbb C})}\leq\dim_{\mathbb C}\liu_{\mathbb C}=\dim_{\mathbb R}\liu$.
Thus $\mu(\g)=r$.

To characterize all covering subalgebras, let $\liu$ be proper and covering, and let $\mathfrak s$ be a maximal toral subalgebra of $\liu$. The restriction of an invariant positive-definite inner product on $\g$ makes $\liu$ a compact Lie algebra. Every element of $\liu$ is conjugate into $\mathfrak s$ by inner automorphisms of $\liu$ (the compact maximal torus theorem, or its Lie algebra formulation). Each generator $\exp(\ad_{\liu}x)$, $x\in\liu$, extends to $\exp(\ad_{\g}x)$, preserving $\liu$. Consequently $\mathfrak s$ is itself covering in $\g$ under $\Aut(\g)$. The preceding bound gives $\dim\mathfrak s\ge r$, whereas $\mathfrak s$ is abelian in the compact Lie algebra $\g$ and hence $\dim\mathfrak s\le r$. Since $\dim\mathfrak s=r$, it is a maximal toral subalgebra of $\g$. Conversely, any subalgebra containing such a subalgebra covers under $\Inn(\g)$ by maximal torus conjugacy. This proves the equivalences and, by dimension, the characterization of the covering subalgebras of minimum dimension.

\noindent\textit{(iii).} Put $L=\mathfrak{sl}_2(\mathbb R)$. The
quadratic form $q(x)=\operatorname{tr}(x^2)$ is $\Aut(L)$-invariant
(proportional to the Killing form) and takes both positive and negative
values, for example, on
$\left(\begin{smallmatrix}1&0\\0&-1\end{smallmatrix}\right)$ and
$\left(\begin{smallmatrix}0&1\\-1&0\end{smallmatrix}\right)$. Thus no
one-dimensional subalgebra covers $L$. If $S\subsetneq L$ is a
two-dimensional subalgebra, it is non-abelian (centralizers of non-zero
elements in $L$ are one-dimensional), so $S$ has a basis $h,e$ with
$[h,e]=e$. Then $q(e)=\operatorname{tr}([h,e]e)=0$, so $e^2=0$ by
Cayley--Hamilton, and $h$ preserves the real line $\ker e$. In a real
basis starting with a non-zero vector of $\ker e$, $S$ consists of
upper triangular traceless matrices, on which $q(x)=2a^2\geq0$. By
invariance, $\bigcup_{\varphi\in\Aut(L)}\varphi(S)$ misses every element
with $q(x)<0$. Hence $\mu(L)=\infty$, in agreement with Proposition~\ref{prop:finite-field}(i).
\end{proof}

\begin{remark}\label{rem:su2-necessity}
For a non-zero semisimple Lie algebra over an algebraically closed field of characteristic zero, a chief series relative to the full automorphism group has length at most the number of simple direct summands, which is at most $\operatorname{rk}\g$. By Theorem~\ref{thm:main-semisimple}(i), $\ell_{\Aut(\g)}(\g)<\mu(\g)$. Among compact simple real Lie algebras, $\ell_{\Aut(\g)}(\g)=1$ and Theorem~\ref{thm:main-semisimple}(ii) shows that equality with $\mu(\g)$ holds precisely in rank one, namely for $\mathfrak{su}(2)$.

Theorem~\ref{thm:main-semisimple}(ii) for $\mathfrak{su}(2)$ shows that
``$\ad$-nilpotent'' in Theorem~\ref{thm:nilpotent-transfer}(i) cannot be
weakened to ``nilpotent as a Lie algebra'': a one-dimensional subalgebra
$\mathbb R x\subsetneq\mathfrak{su}(2)$ is abelian and covering, yet
$\mathfrak{su}(2)$ is simple (here $\ad(x)$ is skew-symmetric and
non-zero, hence not nilpotent).
\end{remark}

\section{Equality Cases, Central Extensions and Further Results}\label{sec:schur}

\subsection{Equality in nilpotency class three}

The lower central factors constrain the structure of Lie algebras attaining equality in the nilpotency class bound. Let $\g$ have nilpotency class three and put
\[
V=\g/\gamma_2(\g),\qquad W=\gamma_2(\g)/\gamma_3(\g),\qquad T=\gamma_3(\g).
\]
In this subsection we abbreviate $\gamma_i(\g)$ to $\gamma_i$ when the Lie algebra is clear, and bars denote residue classes in $V$ or $W$ as appropriate. The bracket induces surjective linear maps
$\beta\colon\Lambda^2 V\to W$ and $\delta\colon W\otimes_{\K}V\to T$, given by
$\beta(\bar x,\bar y)=[x,y]+\gamma_3(\g)$ and $\delta(\bar w,\bar x)=[w,x]$, where we use the same notation for the corresponding bilinear maps on pairs of vectors. They are well defined since $[\gamma_2,\gamma_2]\subseteq\gamma_4=0$ and $\gamma_3$ is central. The Jacobi identity reads
\begin{equation}\label{eq:class3-jacobi}
\delta(\beta(a,b),c)+\delta(\beta(b,c),a)+\delta(\beta(c,a),b)=0
\qquad(a,b,c\in V).
\end{equation}
If $\mu(\g)=3$, Theorem~\ref{thm:main-structural}(v) gives transitivity on the lines of $V$, $W$, and $T$, as well as $\Z(\g)=\gamma_3(\g)$ and $\Z_2(\g)=\gamma_2(\g)$. Moreover, Theorem~\ref{thm:main-structural}(iv) shows that any three-dimensional covering subalgebra has a basis $x,y,z$ with $x\notin\gamma_2$, $y\in\gamma_2\setminus\gamma_3$ and $0\ne z\in\gamma_3$. The only potentially non-zero bracket is $[x,y]\in\K z$. Thus such a covering subalgebra is isomorphic to either $A(3)$ or $H(1)$.

When $\dim W=2$, the quotient $\g/\gamma_3$ is a class-two Lie algebra
with two-dimensional derived subalgebra, a family studied structurally
in \cite{JSN2020structure,NJP2019}. Over algebraically closed fields,
its multiplier, exterior square, and tensor square are among the
invariants computed in \cite{JN2020functors}.

The induced alternating map $\beta:\Lambda^2 V\to W$ is related to the classical theory of pairs of alternating forms \cite{Scharlau1976,BMW2017}. In particular, the condition $\beta(v,V)=W$ for all $v\ne0$ is the alternating-map analogue of the commutator-surjectivity condition for semi-extraspecial groups \cite{LewisMaglione2020}.

\begin{proof}[Proof of Theorem~\ref{thm:main-class3-equality}]
\noindent\textit{(i).} Suppose $\mu(\g)=3$. Choose $w_0\in W\setminus\{0\}$, identify $W$ with $\K w_0$, and write $\beta(a,b)=\beta_0(a,b)w_0$ for a non-zero alternating form $\beta_0\colon V\times V\to\K$. Put $D(v)=\delta(w_0,v)$. Since $\delta$ is surjective and $W=\K w_0$, the map $D\colon V\to T$ is surjective. Its kernel is invariant under the action induced by $\Aut(\g)$, since the induced automorphism of $W$ multiplies $w_0$ by a non-zero scalar. Transitivity on the lines of $V$, together with $T\ne0$, gives $\ker D=0$. Hence $D$ is an isomorphism.

By \eqref{eq:class3-jacobi} and the injectivity of $D$,
\[
\beta_0(a,b)c+\beta_0(b,c)a+\beta_0(c,a)b=0.
\]
Choose $a,b$ with $\beta_0(a,b)=1$. Then every $c\in V$ lies in $\langle a,b\rangle$, so $\dim V=2$ and $\dim T=2$. Consequently $\dim\g=5$. Since lifts of a basis of $V$ generate $\g$ by the Frattini property, $\g$ is a quotient of the five-dimensional free nilpotent Lie algebra $\mathfrak f_{2,3}(\K)$, and equality of dimensions gives the desired isomorphism. Conversely, Theorem~\ref{thm:main-free-higher}(ii) gives $\mu(\mathfrak f_{2,3})=3$. Finally, injectivity of $D$ implies $\delta(w,v)\ne0$ for every non-zero $w\in W$ and $v\in V$, so the bracket $[x,y]$ in the preceding description of any minimum covering subalgebra is non-zero. Hence the subalgebra is isomorphic to $H(1)$.

\noindent\textit{(ii)--(iii). Constant rank of the bracket map.}
For $v\in V$, write $\beta_v\colon V\to W$, $a\mapsto\beta(v,a)$. Transitivity on lines of $V$ implies that $\rk\beta_v$ is constant on $V\setminus\{0\}$, since $\beta$ is equivariant under the induced automorphism actions. As $\beta$ is surjective and $\dim W=2$, this common rank is either one or two.

Suppose it is one. Surjectivity yields $v,w$ for which the lines $\operatorname{im}\beta_v$ and $\operatorname{im}\beta_w$ are distinct. Over any field, the union of two proper linear subspaces is a proper subset of the ambient vector space. Choose $a\notin\ker\beta_v\cup\ker\beta_w$. Then $\beta(v,a)$ and $\beta(w,a)$ are non-zero and linearly independent. Alternation implies that $\beta(a,v)$ and $\beta(a,w)$ are also linearly independent, contradicting $\rk\beta_a=1$. Thus
\begin{equation}\label{eq:class3-constant-rank}
\rk\beta_v=2\qquad\text{for all }0\ne v\in V.
\end{equation}

\medskip\noindent\textit{The associated alternating pencil.}
Choose a basis $w_1,w_2$ of $W$, with dual basis $w_1^*,w_2^*$, and write
$\beta(a,b)=\beta_1(a,b)w_1+\beta_2(a,b)w_2$.
Every linear combination $s\beta_1+t\beta_2$ with $s,t\in\K$ not both zero is non-degenerate: a non-zero radical vector $v$ would force $\operatorname{im}\beta_v\subseteq\ker(sw_1^*+tw_2^*)$, contrary to \eqref{eq:class3-constant-rank}. In particular, $n=\dim V$ is even. Since $\Lambda^2V$ maps onto the two-dimensional space $W$, one has $n\geq4$.

\medskip\noindent\textit{Dimension of the first lower central factor.}
Put $D_i(v)=\delta(w_i,v)$ for $i=1,2$. Choose $0\ne\lambda\in T^*$ and set $f_i=\lambda\circ D_i$; surjectivity of $\delta$ ensures that $f_1,f_2$ are not both zero. Applying $\lambda$ to \eqref{eq:class3-jacobi} gives the identity in $\Lambda^3V^*$
\begin{equation}\label{eq:class3-pencil-jacobi}
\beta_1\wedge f_1+\beta_2\wedge f_2=0.
\end{equation}
Here $(\beta_i\wedge f_i)(a,b,c)$ denotes the cyclic sum $\beta_i(a,b)f_i(c)+\beta_i(b,c)f_i(a)+\beta_i(c,a)f_i(b)$, valid in every characteristic.

If $f_1,f_2$ are dependent, write $f_1=rf$, $f_2=sf$ with $f\ne0$ and $(r,s)\ne(0,0)$. For $a,b\in\ker f$, choose $c$ with $f(c)=1$ and evaluate \eqref{eq:class3-pencil-jacobi}. It follows that $(r\beta_1+s\beta_2)(a,b)=0$. Thus $\ker f$ is totally isotropic for a non-degenerate alternating form; consequently $n-1\leq n/2$, impossible since $n\geq4$.

If $f_1,f_2$ are independent, put $U=\ker f_1\cap\ker f_2$. Choose $c\in V$ with $f_1(c)=1$ and $f_2(c)=0$. Evaluating \eqref{eq:class3-pencil-jacobi} at $a,b\in U$ and $c$ gives $\beta_1(a,b)=0$. Hence $U$ is totally isotropic for $\beta_1$ and
\[
n-2=\dim U\leq n/2.
\]
Together with $n\geq4$, this yields $n=4$.

\medskip\noindent\textit{The induced quadratic field structure.}
The non-degeneracy of $\beta_1$ determines a unique $S\in\operatorname{End}_{\K}(V)$ by $\beta_2(v,w)=\beta_1(Sv,w)$. Alternation gives $\beta_1(Sv,w)=\beta_1(v,Sw)$. If $Sv=\alpha v$ for $v\ne0$ and $\alpha\in\K$, then $v$ is a non-zero radical vector of $\beta_2-\alpha\beta_1$, a contradiction. Thus $S$ has no eigenvalue in $\K$.

For every $v\ne0$ let $L_v=\langle v,Sv\rangle_{\K}$, a two-dimensional space. We have
\[
\beta_1(v,Sv)=0,\qquad
\beta_1(v,S^2v)=\beta_1(Sv,Sv)=0,\qquad
\beta_1(Sv,S^2v)=\beta_2(Sv,Sv)=0.
\]
The first identity follows from $\beta_1(v,Sv)=\beta_2(v,v)=0$. Hence $L_v$ is totally isotropic and, since $\dim V=4$, satisfies $L_v^\perp=L_v$, where the orthogonal complement is taken with respect to $\beta_1$. The last two identities give $S^2v\in L_v$, so $L_v$ is $S$-invariant. The minimal polynomial of $S|_{L_v}$ is an irreducible quadratic, because $S$ has no eigenvalue in $\K$.

Choose $w\notin L_v$. Both $L_v$ and $L_w$ are simple $\K[S]$-modules, so their intersection is zero and $V=L_v\oplus L_w$. The monic minimal polynomial of the vector $v+w$ under $S$ is again quadratic, by the same argument applied to $L_{v+w}$. Any polynomial annihilating $v+w$ annihilates both $v$ and $w$ separately, by the direct-sum decomposition. Their minimal polynomials, each of degree two, therefore divide the quadratic minimal polynomial of $v+w$ and coincide with it. Thus the minimal polynomial of $S$ on $V$ is an irreducible quadratic $q(X)=X^2-rX-s$. In particular,
\[
E=\K[S]\cong\K[X]/(q(X)),\qquad [E:\K]=2.
\]
Only the irreducibility of $q(X)$ has been used; in particular, this argument remains valid when $q(X)$ is inseparable in characteristic two.

\medskip\noindent\textit{Bilinearity over the extension field.}
The natural action of $E$ on $V$ makes $V$ a two-dimensional $E$-space. Define $R\in\operatorname{End}_{\K}(W)$, in the chosen basis, by
\[
R=\begin{pmatrix}0&1\\s&r\end{pmatrix}.
\]
Writing $I$ for the identity on the relevant vector space, we have $R^2=rR+sI$. Hence the assignment $S\mapsto R$ defines a unital action of $E$ on $W$, with $\dim_EW=1$. Using $S^2=rS+sI$ and the defining identities for $S$, one obtains
\[
\beta(Sv,w)=R\beta(v,w)=\beta(v,Sw).
\]
For example, the coordinates of $\beta(Sv,w)$ are
$\beta_2(v,w)$ and $s\beta_1(v,w)+r\beta_2(v,w)$.
Hence $\beta$ is alternating and $E$-bilinear, and induces an isomorphism $\Lambda_E^2V\cong W$. With suitable $E$-bases, $V\cong E^2$, $W\cong E$, and $\beta$ is the ordinary determinant over $E$.

\medskip\noindent\textit{Structure of the third lower central factor.}
In \eqref{eq:class3-jacobi}, substitute $a=v$, $b=\alpha v$, $c=w$ with $\alpha\in E$. Since $\beta(v,\alpha v)=0$, we obtain
$\delta(\alpha\beta(v,w),v)=\delta(\beta(v,w),\alpha v)$.
By \eqref{eq:class3-constant-rank}, for each $v\ne0$ the values of $\beta(v,w)$ fill $W$. Consequently
\begin{equation}\label{eq:class3-balanced}
\delta(\alpha\eta,v)=\delta(\eta,\alpha v)
\qquad(\alpha\in E,\ \eta\in W,\ v\in V).
\end{equation}
Fix an $E$-basis $w_0$ of $W$ and define $D(v)=\delta(w_0,v)$. Then $\delta(\alpha w_0,v)=D(\alpha v)$ and $D\colon V\to T$ is a surjective $\K$-linear map. In particular $\dim_{\K}T\leq4$.

For $v\ne0$, the subspace $D(Ev)=\delta(W,v)$ is determined by the bracket. Its dimension is independent of the choice of non-zero $v$ by transitivity on the $\K$-lines of $V$ and the equivariance of $\delta$. This common dimension is positive because $\delta$ is surjective and $T\ne0$.

Suppose $N=\ker D$ is non-zero. Since the dimensions of $D(Ev)$ are constant and positive for all non-zero $v\in V$, and some $E$-line intersects $N$ non-trivially, each image has dimension one over $\K$. By rank-nullity, each $E$-line $\ell$ therefore satisfies
\begin{equation}\label{eq:class3-kernel-line}
\dim_{\K}(N\cap\ell)=1.
\end{equation}
Choose $\alpha\in E\setminus\K$. If $N\cap\alpha N\ne0$, there exists $0\ne v\in N$ with $\alpha v\in N$. Since $v,\alpha v$ are $\K$-independent, $Ev\subseteq N$, contrary to \eqref{eq:class3-kernel-line}. Thus $N\cap\alpha N=0$ and $2\dim_{\K}N\leq4$. On the other hand, \eqref{eq:class3-kernel-line} ensures that $N$ contains two $E$-independent vectors $v,w$. Hence $N=\K v+\K w$. Consider $\ell=E(v+\alpha w)$. If $\xi(v+\alpha w)\in N$, independence over $E$ yields $\xi,\xi\alpha\in\K$, which implies $\xi=0$. This contradicts \eqref{eq:class3-kernel-line}. Thus $D$ is both injective and surjective, and $\dim_{\K}T=4$. This proves (ii).

Transport the vector space structure over $E$ of $V$ to $T$ via $D$. By \eqref{eq:class3-balanced}, $\delta\colon W\times V\to T$ is $E$-bilinear. Since both $\beta$ and $\delta$ are $E$-bilinear and the remaining homogeneous brackets vanish, the bracket on the entire associated graded Lie algebra is $E$-bilinear. If $x,y$ form an $E$-basis of $V$ and $z=\beta(x,y)$, then $z$ is an $E$-basis of $W$, and $u_0=\delta(z,x)$, $v_0=\delta(z,y)$ form an $E$-basis of $T$. The bracket is therefore determined by its values on this $E$-basis; its only non-zero defining brackets, apart from alternation, are
\[
[x,y]=z,\qquad[z,x]=u_0,\qquad[z,y]=v_0.
\]
These are the defining brackets of the five-dimensional free nilpotent Lie algebra of rank two and class three over $E$; thus restriction of scalars gives (iii). This identifies the associated graded Lie algebra, without determining the isomorphism type of the original filtered Lie algebra.

\medskip\noindent\textit{(iv).}
For every non-zero $\eta\in W$ and every non-zero $a\in V$, write $\eta=\alpha w_0$ with $\alpha\in E\setminus\{0\}$. Then $\delta(\eta,a)=D(\alpha a)\ne0$. For any three-dimensional covering subalgebra with basis $x,y,z$ as in Theorem~\ref{thm:main-structural}(iv), the bracket $[x,y]$ is therefore non-zero. Since $[x,y]\in\K z$ and $z$ is central, the subalgebra is isomorphic to $H(1)$.

\medskip\noindent\textit{(v).}
Let $E/\K$ be any quadratic field extension, not necessarily separable. Over $E$, use the standard basis $x,y,z,u,v$ of $\mathfrak f_{2,3}(E)$ with $[x,y]=z$, $[z,x]=u$ and $[z,y]=v$. For its restriction of scalars $\h$, the lower central terms are $\gamma_2(\h)=Ez\oplus Eu\oplus Ev$ and $\gamma_3(\h)=Eu\oplus Ev$, as follows directly from the brackets. Thus the lower central factors have dimensions $4,2,4$ over $\K$. The subspace
\[
\liu=\K x+\K z+\K u
\]
is a proper three-dimensional subalgebra isomorphic to $H(1)$. We show that it is covering, using only $E$-linear automorphisms, which are also $\K$-linear automorphisms of $\h$.

If $a\in\h\setminus\gamma_2(\h)$, choose $b\in\h$ whose image complements the image of $a$ to an $E$-basis of $\h/\gamma_2(\h)$. The pair $a,b$ generates the free nilpotent Lie algebra over $E$ by the Frattini property. Relative freeness yields an endomorphism with $x\mapsto a$, $y\mapsto b$; this endomorphism is surjective because $a,b$ generate, and is therefore an automorphism, since the Lie algebra is finite-dimensional.

If $a z+b u+c v\in\gamma_2(\h)\setminus\gamma_3(\h)$, with $a,b,c\in E$ and $a\ne0$, the generator substitution
\[
x\mapsto ax+cz,\qquad y\mapsto y-(b/a)z
\]
induces an invertible map on the abelianization over $E$, hence is an automorphism. Under this automorphism, $z$ is mapped to $az+bu+cv$.

Finally, for $bu+cv\in\gamma_3(\h)\setminus\{0\}$, choose a matrix in $\operatorname{SL}_2(E)$ with first column $(b,c)^{\mathsf T}$. The induced automorphism fixes $z$ and sends $u$ to $bu+cv$. Thus every element of $\h$ is in an automorphic image of $\liu$, including zero. Therefore $\mu_{\K}(\h)\leq3$, and the nilpotency class bound in Theorem~\ref{thm:main-structural}(ii) gives equality.
\end{proof}

\begin{corollary}[Restriction of scalars in class three]\label{cor:class3-finite-extension}
Let $E/\K$ be a finite field extension of degree $d\geq1$, not necessarily separable, and put $\g=\operatorname{Res}_{E/\K}\mathfrak f_{2,3}(E)$. Then $\g$ has nilpotency class three, $\dim_{\K}\g=5d$, and
\[
\dim_{\K}(\g/\gamma_2(\g))=2d,\qquad
\dim_{\K}(\gamma_2(\g)/\gamma_3(\g))=d,\qquad
\dim_{\K}\gamma_3(\g)=2d.
\]
Moreover, $\mu_{\K}(\g)=3$, and every three-dimensional covering subalgebra is isomorphic over $\K$ to $H(1)$.
\end{corollary}
\begin{proof}
The lower central terms of the restricted Lie algebra are the same underlying subspaces as those of the Lie algebra over $E$: all brackets are unchanged, and each $E$-multiple of a bracket can be obtained by multiplying one entry by that scalar. Thus the basis $x,y,z,u,v$ and the non-zero defining brackets $[x,y]=z$, $[z,x]=u$, $[z,y]=v$ give the asserted factor dimensions over $\K$. The argument in Theorem~\ref{thm:main-class3-equality}(v) uses only that $E$ is a field: the generator substitutions and the linear substitutions with determinant one defined there are $E$-linear automorphisms, hence also $\K$-linear automorphisms. Consequently, they cover $\g$ by images of the proper three-dimensional $\K$-subalgebra $\K x+\K z+\K u$. The nilpotency class bound gives $3\leq\mu_{\K}(\g)\leq3$.

For the final assertion, let $\livv$ be any three-dimensional covering subalgebra. Theorem~\ref{thm:main-structural}(iv)--(v) gives a basis $a,b,c$ of $\livv$ with $a\notin\gamma_2(\g)$, $b\in\gamma_2(\g)\setminus\gamma_3(\g)$ and $0\ne c\in\gamma_3(\g)$. Write $a=px+qy+r$ with $(p,q)\ne(0,0)$ and $r\in\gamma_2(\g)$, and $b=\eta z+s$ with $\eta\ne0$ and $s\in\gamma_3(\g)$, where $p,q,\eta\in E$. Then $[b,a]=\eta(pu+qv)\ne0$, since $E$ is a field and $u,v$ are independent over $E$. This bracket belongs to $\K c$, while $c$ is central. Hence $\livv\cong H(1)$.
\end{proof}

\begin{remark}[Field dependence and the remaining classification problem]\label{rem:class3-equality-fields}
Theorem~\ref{thm:main-class3-equality}(ii)--(v) excludes the case $\dim W=2$ and $\mu(\g)=3$ over any field without a quadratic extension, in particular over every algebraically closed field. Equivalently, for such a field and a class-three Lie algebra with $\dim W=2$, one has $\mu(\g)\geq4$ (allowing $\mu(\g)=\infty$).
In characteristic different from two, a non-square $a$ gives the quadratic extension $\K(\sqrt a)$. In characteristic two, either an irreducible Artin--Schreier polynomial $X^2+X+a$ or, over an imperfect field, an irreducible polynomial $X^2-a$ with $a\notin\K^{(2)}$ provides such an extension. The latter is purely inseparable. The proof uses alternating forms directly and does not require division by two, diagonalization or separability. In particular, the result applies to every finite field.

The quadratic field structure established in the proof of Theorem~\ref{thm:main-class3-equality}(ii)--(iii) gives the class-two quotient
\[
\g/\gamma_3(\g)\cong
\operatorname{Res}_{E/\K}\mathfrak f_{2,2}(E)
\cong\operatorname{Res}_{E/\K}H(1;E).
\]
Here $H(1;E)$ denotes the three-dimensional Heisenberg Lie algebra over $E$, viewed in the displayed restriction of scalars over $\K$. This six-dimensional class-two model already appears in Stroppel's classification via the Klein quadric \cite[Example~8.3]{Stroppel2008}, including the case of inseparable quadratic extensions; the automorphism groups and orbits of related small class-two Lie algebras over arbitrary fields are studied in \cite{GuldeStroppel2012}.

For $\dim W=2$, it remains to determine which filtered deformations of $\operatorname{Res}_{E/\K}\mathfrak f_{2,3}(E)$ admit three-dimensional coverings. For $\dim W\geq3$, Corollary~\ref{cor:class3-finite-extension} supplies examples whenever $\K$ admits a finite extension of the corresponding degree, but does not characterize all equality cases. The cohomology of successive central extensions and the induced automorphism actions \cite{MillionshchikovJimenez2019} can be used to study this classification.
\end{remark}


\subsection{Schur covers and automorphism lifting}

For a Schur cover, the stem condition and the equality of the kernel dimension with that of the Schur multiplier identify the kernel with the second homology of the Lie algebra via the cocycle-induced map. The induced action on homology therefore determines a compatible action on the kernel, and the cohomological obstruction of \cite[Theorems~1.1 and~1.2]{BardakovSingh2017} vanishes. This specializes their general lifting criterion to Schur covers and removes the perfection hypothesis of the lifting result in \cite[Theorem~2.5]{SEM2011}.

\begin{proof}[Proof of Theorem~\ref{thm:main-schur}]
\noindent\textit{(i).} Choose a linear section $s\colon\g\to E$ of
$\pi$, identify $E$ with $\g\oplus \M$ via $(x,m)\mapsto s(x)+m$, and put
$\omega(x,y)=[s(x),s(y)]-s([x,y])\in \M$. Then $\omega\colon\Lambda^2\g\to \M$
is a $2$-cocycle with trivial coefficients. In the exterior powers $\Lambda^k\g$, wedges with repeated entries vanish, also in characteristic two. The Chevalley--Eilenberg differentials $d_2\colon\Lambda^2\g\to\g$ and $d_3\colon\Lambda^3\g\to\Lambda^2\g$ are are given by
\[
d_2(x\wedge y)=[x,y],\qquad
d_3(x\wedge y\wedge z)=[x,y]\wedge z+[y,z]\wedge x+[z,x]\wedge y.
\]
These maps are well-defined by alternation; the Jacobi identity gives $d_2d_3=0$ and the cocycle identity gives $\omega\circ d_3=0$, in every characteristic. The Hopf formula identifies the Schur multiplier with second Lie algebra homology over an arbitrary field. Thus $\omega$ induces a linear map
$\theta\colon H_2(\g,\K)=\ker d_2/\operatorname{im}d_3\to \M$,
$[u]\mapsto\omega(u)$. Because $\M\subseteq E'$, every $m\in \M$ is a sum
of commutators $\sum_i[(x_i,a_i),(y_i,b_i)]=(0,\sum_i\omega(x_i,y_i))$,
so $u=\sum_i x_i\wedge y_i\in\ker d_2$ satisfies $\theta([u])=m$. Hence
$\theta$ is surjective, and since $\dim \M=\dim\M(\g)$, $\theta$ is
an isomorphism.

Given $\alpha\in\Aut(\g)$, let $H_2(\alpha)$ be the map it induces on $H_2(\g,\K)$ and put
$B=\theta H_2(\alpha)\theta^{-1}\in\GL(\M)$. For every $u\in\ker d_2$,
$\omega((\Lambda^2\alpha)(u))=\theta(H_2(\alpha)([u]))=B\omega(u)$, so
$\delta=\omega\circ\Lambda^2\alpha-B\circ\omega$ vanishes on $\ker d_2$.
Hence $t_0(d_2(u))=\delta(u)$ defines a well-defined linear map $t_0\colon\operatorname{im}d_2=\g'\to\M$: two preimages of the same element differ by an element of $\ker d_2$. Extend $t_0$ to a linear map $t\colon\g\to\M$ by choosing a vector space complement of $\g'$. Then $\delta=t\circ d_2$, that is,
$\omega(\alpha x,\alpha y)=B\omega(x,y)+t([x,y])$. By
Theorem~\ref{thm:cocycle-lift}(i), $(x,m)\mapsto(\alpha x,Bm+t(x))$ is an
automorphism of $E$ lifting $\alpha$.

\noindent\textit{(ii).} By (i) and Theorem~\ref{thm:lift}(ii),
$\pi^{-1}(\liu)$ is a proper covering subalgebra of $E$, and
$\dim E-\dim\pi^{-1}(\liu)=\dim\g-\dim\liu$. Taking a covering subalgebra $\liu$ of minimum dimension
gives $\mu(E)\leq\mu(\g)+\dim\M(\g)$.

\noindent\textit{(iii).} Since $\pi(\gamma_{c+1}(E))=\gamma_{c+1}(\g)=0$,
we have $\gamma_{c+1}(E)\subseteq \M\subseteq\Z(E)$, so
$\gamma_{c+2}(E)=0$ and $\operatorname{cl}(E)\leq c+1$.
Since $\g$ is a quotient of $E$, its class cannot exceed that of $E$,
so $c\leq\operatorname{cl}(E)$. By
Theorem~\ref{thm:main-structural}(ii), $c\leq\mu(\g)$, giving
$\operatorname{cl}(E)\leq c+1\leq\mu(\g)+1$. When $\M(\g)=0$,
$E\cong\g$ and $\operatorname{cl}(E)=c$.
\end{proof}

\noindent\textit{The group of lifts.}
For the Schur cover in Theorem~\ref{thm:main-schur}, write
$\Aut_{\M}(E)=\{\psi\in\Aut(E):\psi(\M)=\M\}$.
In the abelian-extension setting, Bardakov and Singh \cite[Proposition~3.1 and Equation~(3.2)]{BardakovSingh2017} identify the kernel of the map to inducible pairs with the group of $1$-cocycles. In the central case with trivial coefficients this group is $\operatorname{Hom}_{\K}(\g/\g',\M)$. For a Schur cover, the action on the kernel is uniquely determined by the induced automorphism of the quotient, so the group of inducible pairs identifies with $\Aut(\g)$. Accordingly, there is an exact sequence of groups
\[
1\longrightarrow \operatorname{Hom}_{\K}(\g/\g',\M)
\longrightarrow \Aut_{\M}(E)
\longrightarrow \Aut(\g)\longrightarrow 1,
\]
where the first group is additive and the last map is induced by $\pi$.
Indeed, surjectivity follows from Theorem~\ref{thm:main-schur}(i).
If $\psi$ induces the identity on $\g$, then $\psi(e)-e\in\M$ for every $e\in E$. Centrality implies $\psi([e,f])=[e,f]$, so $\psi$ fixes $E'$ pointwise and, in particular, fixes $\M$. Thus $\psi(e)-e$ factors through a linear map $\g\to\M$ vanishing on $\g'$. Conversely, every $t\in\operatorname{Hom}_{\K}(\g/\g',\M)$ defines an automorphism $e\mapsto e+t(\pi(e)+\g')$, with inverse obtained by replacing $t$ by $-t$. Composition corresponds to addition of these maps. This proves exactness. In particular, lifts are unique when $\g$ is perfect (or $\M=0$); in general uniqueness holds precisely when the displayed Hom space vanishes. No splitting is asserted. The stabilizer can be replaced by $\Aut(E)$ if $\M$ is characteristic. This is the stem-cover specialization of the general extension framework of \cite{BardakovSingh2017}.

\begin{remark}\label{rem:schur-relevance}
Theorem~\ref{thm:main-schur}(ii) preserves the codimension of a
specified covering subalgebra under passage to its full preimage in a
Schur cover, without asserting that $\mu$ itself is preserved.
\end{remark}

\subsection{Epicenter, capability and covering dimensions}

The epicenter relates capability to automorphic coverings of central extensions.

\begin{lemma}\label{lem:schur-epicenter}
The epicenter $\Z^*(\g)$ is characteristic. For any finite-dimensional
Schur cover $\pi\colon E\to\g$ with kernel $\M$, one has
$\pi(\Z(E))=\Z^*(\g)$.
\end{lemma}
\begin{proof}
The epicenter is characteristic by the results in
\cite{SAM2008,Ellis1987,NJP2016,JPN2017}. For a free presentation $\g=F/R$, with $F$ free and $R$ an ideal, put $Q=F/[R,F]$ with projection
$q\colon Q\to\g$. Lift the free generators of $F$ to $E$, obtaining a homomorphism $F\to E$ whose composite with $\pi$ is the original presentation map. The image of $R$ is contained in the central kernel $\M$, so $[R,F]$ lies in the kernel of the lifted map. It therefore factors through a homomorphism $\rho\colon Q\to E$ with $\pi\rho=q$. 

This homomorphism is surjective: if $S$ is the image of the lifted free Lie algebra, then $E=S+\M$, and centrality of $\M$ gives
$\M\subseteq E'=S'\subseteq S$, so $S=E$. By the Hopf formula,
$\ker q\cap Q'=(R\cap F')/[R,F]\cong\M(\g)$; every $m\in \M\subseteq E'=\rho(Q')$
has a preimage $u\in Q'$ with $q(u)=\pi(m)=0$, so
$\rho(\ker q\cap Q')=\M$. Although $F$ and $Q$ need not be finite-dimensional, $\ker q\cap Q'$ is finite-dimensional and has dimension $\dim\M$. The surjective restriction of $\rho$ to this subspace is therefore injective. Since $\pi\rho=q$, we have $\ker\rho\subseteq\ker q$, and consequently
$\ker\rho\cap Q'=\ker\rho\cap\ker q\cap Q'=0$. 

If $x\in\rho^{-1}(\Z(E))$, then for every $y\in Q$
we have $\rho([x,y])=0$, hence $[x,y]\in\ker\rho\cap Q'=0$.
Thus $x\in\Z(Q)$; the reverse inclusion follows from surjectivity of
$\rho$. Consequently $\rho^{-1}(\Z(E))=\Z(Q)$ and
$\pi(\Z(E))=q(\Z(Q))=\Z^*(\g)$, using the free-presentation description
of the epicenter.
\end{proof}

\begin{proof}[Proof of Theorem~\ref{thm:main-capability}]
\noindent\textit{(i).} If $\g$ is capable, then $\Z^*(\g)=0$ and
$\liu\cap \Z^*(\g)=0$. Conversely, since $\Z^*(\g)$ is characteristic,
Lemma~\ref{lem:restriction}(i) gives
$\Z^*(\g)=\bigcup_{\alpha\in\Aut(\g)}\alpha(\liu\cap \Z^*(\g))$, so
$\liu\cap \Z^*(\g)=0$ implies $\Z^*(\g)=0$. The exterior-center version
follows from $\Z^*(\g)=\Z^\wedge(\g)$.

\noindent\textit{(ii).} Put $I=\Z^*(\g)$. Since $I$ is characteristic and
$\liu+I\ne\g$, Lemma~\ref{lem:quotient}(ii) shows that $(\liu+I)/I$ covers
$\g/I$, giving
$\mu(\g/I)\leq\dim((\liu+I)/I)=\dim\liu-\dim(\liu\cap I)$. If $\g$ is
not capable and $I\subseteq\g'$, then $\g=\liu+I$ would imply
$\g'=[\liu+I,\liu+I]=\liu'\subseteq\liu$, hence $I\subseteq\liu$ and
$\g=\liu$, a contradiction. Consequently, $\liu+I\ne\g$, and
$\liu\cap I\ne0$ by (i), yielding $\mu(\g)\geq\mu(\g/I)+1$.

\noindent\textit{(iii).} Write the Schur cover as $0\to \M\to E\xrightarrow{\pi}\g\to0$. Since $\g$ is capable, Lemma~\ref{lem:schur-epicenter}
gives $\pi(\Z(E))=\Z^*(\g)=0$, so $\M=\Z(E)\subseteq E'$. If $\g$ is covered,
$E$ is covered by Theorem~\ref{thm:main-schur}(ii). Conversely, if
$\livv\subsetneq E$ covers $E$, then $E=\livv+\M$ would give
$\M\subseteq E'=\livv'\subseteq\livv$ and $E=\livv$, a contradiction.
Since $\M=\Z(E)$ is characteristic, Lemma~\ref{lem:quotient}(ii) shows that
$\pi(\livv)\cong(\livv+\M)/\M$ is a proper covering subalgebra of $\g$.

\noindent\textit{(iv).} Put $A=\Aut(\g)$. The upper bound is
Theorem~\ref{thm:main-schur}(ii). For the lower bound, let
$\livv\subsetneq E$ be a covering subalgebra of minimum dimension. By
(iii), $\pi(\livv)$ is a proper covering subalgebra of $\g$, so
$\dim\pi(\livv)\geq\mu(\g)$. Since $\M=\Z(E)$ is characteristic,
Lemma~\ref{lem:restriction}(i) gives
$\M=\bigcup_{\psi\in\Aut(E)}\psi(\livv\cap \M)$. Every $\psi\in\Aut(E)$
preserves $\M=\Z(E)$ and induces $\alpha\in\Aut(\g)$. Any two lifts of
$\alpha$, say $\psi_1,\psi_2$, satisfy
$\psi_1(x)-\psi_2(x)\in \M=\Z(E)$ for every $x\in E$. Hence
$[\psi_1(x),\psi_1(y)]=[\psi_2(x),\psi_2(y)]$ for all $x,y\in E$.
They therefore agree on $E'$, in particular on $\M\subseteq E'$. Let $\theta\colon H_2(\g,\K)\to \M$ be the isomorphism constructed in the proof of Theorem~\ref{thm:main-schur}(i). Thus $\psi|_\M=\theta H_2(\alpha)\theta^{-1}$,
so the $\Aut(E)$-invariant subspaces of $\M$ correspond via $\theta$ to
the $\Aut(\g)$-invariant subspaces of $H_2(\g,\K)$, since every
$\alpha$ lifts by Theorem~\ref{thm:main-schur}(i).

Let $0=\M_0\subsetneq\cdots\subsetneq \M_t=\M$ be a composition series
of $\M$ under this action. Each $\M_i$ is a central ideal invariant under
$\Aut(E)$. For each $i$, an element of $\M_i\setminus \M_{i-1}$ belongs
to an automorphic image of $\livv$; applying the inverse automorphism
shows that $\livv\cap \M_i$ strictly contains $\livv\cap \M_{i-1}$.
Summing the successive dimensions gives
$\dim(\livv\cap \M)\geq t=\ell_A(\M(\g))$, where $\M(\g)$ is identified with $H_2(\g,\K)$ as an $A$-module. Hence
\[
\mu(E)=\dim\pi(\livv)+\dim(\livv\cap \M)\geq\mu(\g)+\ell_A(\M(\g)).
\]
A stronger lower bound follows from the action of $A$ on the Schur multiplier: $\theta^{-1}(\livv\cap \M)$ meets every orbit in
$V=\M(\g)=H_2(\g,\K)$ under $A$, so
$\dim(\livv\cap \M)\geq\tau_A(V)$ and
$\mu(E)\geq\mu(\g)+\tau_A(V)$. For any subspace $T$ whose $A$-images
cover $V$, its intersections with an $A$-composition series of $V$
strictly increase by the same argument, giving $\ell_A(V)\leq\dim T$.
Taking the minimum yields $\ell_A(V)\leq\tau_A(V)\leq\dim V$.

If $\ell_A(\M(\g))=\dim\M(\g)$, the two bounds
coincide. In particular, a one-dimensional multiplier gives
$\mu(E)=\mu(\g)+1$, while a zero multiplier gives $E\cong\g$ and
$\mu(E)=\mu(\g)$. Finally, suppose $\mu(E)=\mu(\g)+1$. If $\M=0$, then $E\cong\g$ and $\mu(E)=\mu(\g)$, a contradiction. Thus $\M\ne0$, and the covering property on $\M$ implies $\dim(\livv\cap\M)\geq1$. On the other hand, $\dim\pi(\livv)\geq\mu(\g)$ and $\dim\livv=\mu(\g)+1$ imply $\dim(\livv\cap\M)\leq1$. Hence $\dim(\livv\cap\M)=1$,
so $\M=\bigcup_{\psi\in\Aut(E)}\psi(\livv\cap \M)$ implies that
$\Aut(\g)$ acts transitively on the one-dimensional subspaces of $\M(\g)$.
\end{proof}

\begin{remark}
For a non-abelian capable covered nilpotent Lie algebra $\g$, put
$n=\dim\g$, $m=\dim\g'$ and
$t=\dim(\Z(\g)/(\Z(\g)\cap\g'))$. Combining
Theorem~\ref{thm:main-capability}(iv) with the multiplier bound of Niroomand and Johari for finite-dimensional non-abelian nilpotent Lie algebras \cite{NJ2019} gives, for every Schur cover $E$ of $\g$,
\[
\mu(E)\leq\mu(\g)+\tfrac12(n+m-2)(n-m-1)-t(m-1)+1.
\]
Further multiplier estimates in terms of the nilpotency class are
available in \cite{Johari2024}. For the special family $m=n-2$,
see also \cite{JNS2021}.
\end{remark}

\begin{remark}\label{rem:cap-independent}
Neither capability nor the covering property implies the other: among
Heisenberg Lie algebras $H(n)$, all have $\mu(H(n))=2$ while only $H(1)$ is
capable \cite{NJP2016}; conversely, $\mathfrak{sl}_2(\mathbb R)$ is
centerless (hence capable) but has $\mu(\mathfrak{sl}_2(\mathbb R))=\infty$.
\end{remark}

\subsection{Examples and sharpness of the bounds}\label{subsec:central-examples}\label{sec:central-examples}

\subsubsection{Sharpness of structural and geometric bounds}

\begin{example}[Structural and geometric equality cases]\label{ex:central-abelian}\label{ex:central-heisenberg}\label{ex:heis-counter}\label{ex:central-direct}
\begin{enumerate}
\item \emph{Abelian Lie algebras.} Let $\g=A(n)$, where $n\geq2$, and choose a basis $e_1,\ldots,e_n$. The line $\liu=\K e_1$ is a covering subalgebra, with $\mu(\g)=1$. The pair is reduced, and $\ell_{\Aut(\g)}(\g)=1$. Over an algebraically closed
field of characteristic zero, $\dim\Aut(\g)=n^2$ and
$\dim N_{\Aut(\g)}(\liu)=n^2-n+1$, so
$\dim\Aut(\g)-\dim N_{\Aut(\g)}(\liu)=n-1=\operatorname{codim}_{\g}\liu$,
attaining equality in Theorem~\ref{thm:orbit-dimension}(iv)--(v). Over
$\F_q$, the $(q^n-1)/(q-1)$ lines partition the non-zero vectors,
attaining equality in Theorem~\ref{thm:finite-count}(i), as characterized in part (ii).
\item \emph{Heisenberg Lie algebras: generation and covering.} For $H=H(n)$ ($n\geq1$), Theorem~\ref{thm:main-families}(i) gives
$\mu(H)=\operatorname{cl}(H)=\ell_{\Aut(H)}(H)=2$.
For a covering subalgebra of minimum dimension $\liu=\K x_1+\K z$,
the canonical reduction is $(A(2n),A(1))$. By \cite{NJP2016}, $\Z^*(H)=0$ for $n=1$ and
$\Z^*(H)=\K z$ for $n\geq2$; thus for $n\geq2$,
$\mu(H)=\mu(H/\Z^*(H))+1=1+1$, attaining equality in
Theorem~\ref{thm:main-capability}(ii).

For $H(1)=\h_3=\langle x,y,z\rangle$ ($[x,y]=z$) and the line
$S=\K x$, the automorphisms $(x,y,z)\mapsto(y,-x,z)$ and
$(x,y,z)\mapsto(x+z,y,z)$ place $\K x$, $\K y$, and $\K(x+z)$ in the
orbit of $S$. Hence $\bigcup_{\varphi\in\Aut(\h_3)}\varphi(S)$ generates
$\h_3$ as a Lie algebra, yet misses the central element $z$ because
$\Z(\h_3)=\K z$ is characteristic. This illustrates
Remark~\ref{rem:union}.
\item \emph{Strict inequality in the bound on the nilpotency class.} For $\g=H(n)\oplus A(r)$ ($n,r\geq1$), Theorem~\ref{thm:main-families}(ii)
and the characteristic chain $0<\g'<\Z(\g)<\g$ yield
$\mu(\g)=\ell_{\Aut(\g)}(\g)=3>2=\operatorname{cl}(\g)$. Thus the
chief length bound of Corollary~\ref{thm:chief-length-bound}(ii) can be
strictly sharper than the nilpotency class bound. Indeed, the displayed
characteristic chain gives $3\leq\ell_{\Aut(\g)}(\g)$, while
Theorem~\ref{thm:main-structural}(i) gives
$\ell_{\Aut(\g)}(\g)\leq\mu(\g)=3$.
\end{enumerate}
\end{example}

\subsubsection{Schur covers and sharp multiplier bounds}

\begin{example}[Sharpness of multiplier bounds]\label{ex:central-free}\label{ex:nonabelian-sharp-tau}
\begin{enumerate}
\item \emph{Free class-two Lie algebras and Schur covers.} For $V=A(d)$ ($d\geq2$), $E=\mathfrak f_{d,2}=V\oplus\Lambda^2 V$ is a
Schur cover of $V$ with $\dim\M(V)=\binom d2$ and $\mu(V)=1$.
Moreover $\Z(E)=\Lambda^2 V$ (a non-zero element of $V$ has a non-zero
bracket with some element of $V$), so $V$ is capable. The multiplier
$W=\M(V)\cong\Lambda^2 V$ carries the natural action of $A=\GL(V)$.
By Theorem~\ref{thm:main-families}(iv),
$\mu(E)=1+\lceil\log_2(\lfloor d/2\rfloor+1)\rceil$ over every field,
giving equality cases for
Theorem~\ref{thm:main-capability}(iv).

By Proposition~\ref{prop:NP-families}(ii), $W$ is an irreducible $\GL(V)$-module over every field, including $\F_2$. Indeed, the transvection argument there gives a non-zero decomposable bivector in every non-zero invariant subspace, and its orbit spans $W$. Hence $\ell_A(W)=1$.

Put $m=\lfloor d/2\rfloor$ and $k=\lceil\log_2(m+1)\rceil$.
As in the proof of Theorem~\ref{thm:main-families}(iv), the alternating normal form identifies the non-zero vector orbits with
the ranks $2,4,\ldots,2m$. Choose a basis $v_1,\ldots,v_d$ of $V$ and take the independent bivectors
$w_i=v_{2i-1}\wedge v_{2i}$ ($1\leq i\leq m$). Partition their
indices into blocks of sizes $1,2,4,\ldots,2^{k-2},m-2^{k-1}+1$
when $k\geq2$, and one block of size one when $k=1$. The final
block size lies between $1$ and $2^{k-1}$, so subset sums of the
block sizes realize every integer from zero to $m$. Summing the
bivectors in each block yields $k$ independent vectors with disjoint
supports. Their span contains an element of every rank $2r$,
$1\leq r\leq m$, proving the upper bound for $\tau_A(W)$ directly
by the construction in Theorem~\ref{thm:main-families}(iv). Conversely, if $T\leq W$ meets all orbits,
the greedy basis argument in that proof applies to $T$ alone: at the
$j$th step choose a least-rank vector outside the preceding span. If
the sum of the preceding basis ranks is $R<2m$, a vector of rank $R+2$
lies outside that span; otherwise every vector has rank at most $2m$.
In both cases the new rank is at most $R+2$, whence the $j$th rank is
at most $2^j$. Since $T$ contains a rank-$2m$ vector,
$m\leq2^{\dim T}-1$. Therefore
\[
\ell_A(W)=1,\qquad \tau_A(W)=\lceil\log_2(m+1)\rceil=k.
\]
In particular the strengthened lower bound is sharp:
\[
\mu(E)=1+\tau_A(W)=\mu(V)+\tau_A(\M(V)).
\]
For $d\geq4$, $\tau_A(W)>\ell_A(W)$, so this is a strict improvement on the composition length bound. For example, when $V=A(10)$ and $E=\mathfrak f_{10,2}$, one has $\dim\M(V)=45$, $\ell_A(W)=1$ and $\tau_A(W)=3$. The composition length lower bound is $2$ and the upper bound is $46$, whereas the strengthened lower bound gives the exact value $\mu(E)=4$.

Equality in the bounds depends on the dimension $d$:
\begin{itemize}
\item $d=2$: $\dim\M(V)=1$, $\mu(E)=2$ (both bounds attained);
\item $d=3$: $\dim\M(V)=3$, $\mu(E)=2$ (equality holds in both lower bounds,
upper bound $4$ strict; $\GL_3(\K)$ acts transitively on lines of
$\Lambda^2\K^3$);
\item $d\geq4$: $\mu(E)=1+\lceil\log_2(\lfloor d/2\rfloor+1)\rceil\geq3$
(the composition length bound and the upper bound are strict:
$2<\mu(E)<1+\binom d2$; the strengthened lower bound is attained, reflecting
the non-transitivity of $\GL_d(\K)$ on lines of $\Lambda^2\K^d$).
\end{itemize}
Moreover, $\operatorname{cl}(E)=2=\operatorname{cl}(V)+1$, attaining the bound on the nilpotency class in Theorem~\ref{thm:main-schur}(iii).
\item \emph{A non-abelian example attaining the bound.} Let $\g=\mathfrak f_{2,3}$ and $E=\mathfrak f_{2,4}$. In $E$ use the free generators and homogeneous basis $x,y,z,u,v,e_1,e_2,e_3$ from the proof of Theorem~\ref{thm:main-free-higher}(iii). If $F$ is the
free Lie algebra on two generators, then $\g=F/\gamma_4(F)$ and the
Hopf formula identifies $\M(\g)$ with
$\gamma_4(F)/\gamma_5(F)$, since
$[\gamma_4(F),F]=\gamma_5(F)$. Thus $E$ is a Schur cover; its kernel
is central, lies in $E'$, and has dimension three. The homogeneous basis used in Theorem~\ref{thm:main-free-higher}(iii) also determines the center. The fourth homogeneous layer is central, and no non-zero element
of a lower homogeneous layer is central: degree-one elements have
non-zero bracket with a generator, the degree-two generator $z$ has
bracket $[z,x]=u\ne0$, and a non-zero degree-three element $a u+b v$
has bracket $a e_1+b e_2\ne0$ with $x$. Brackets with generators
respect the grading, so cancellation between distinct degrees is
impossible. Thus $\Z(E)=\gamma_4(E)$ and $\g$ is capable.

Using the basis $e_1,e_2,e_3$ and the induced binary-quadratic action
in Theorem~\ref{thm:main-free-higher}(iii), the discriminant
distinguishes at least two projective orbits over every field, so a
subspace meeting all multiplier orbits has dimension at least two.
In characteristic different from two the diagonal plane
$\langle e_1,e_3\rangle$ suffices by diagonalization.
Over a perfect field of characteristic two the plane $\langle e_1,e_2+e_3\rangle$
suffices: the forms with zero mixed term are squares, and a form with
non-zero mixed term can be transformed to have non-zero $Y^2$ coefficient
and then rescaled in one variable to make the mixed and $Y^2$ coefficients
equal. Over an imperfect field of characteristic two the invariant plane
$Q=\langle e_1,e_3\rangle$ contains the two projectively inequivalent
forms $X^2$ and $X^2+\lambda Y^2$ for $\lambda\notin\K^{(2)}$,
distinguished by the existence of a non-trivial zero over $\K$. Any
subspace meeting every orbit therefore intersects $Q$ in dimension at least
two and must also meet the complement of $Q$, forcing dimension three.
The determinant twist in the induced action does not affect these
projective arguments because the subspaces under consideration are closed under scalar multiplication.

Consequently, for $A=\Aut(\g)$ and $W=\M(\g)$,
\[
\tau_A(W)=\begin{cases}
2,&\operatorname{char}\K\ne2\text{ or }\K\text{ is perfect},\\
3,&\operatorname{char}\K=2\text{ and }\K\text{ is imperfect}.
\end{cases}
\]
Since $\mu(\g)=3$ and $\mu(E)$ is given by
Theorem~\ref{thm:main-free-higher}(iii),
$\mu(E)=\mu(\g)+\tau_A(W)$ in every case. Thus the strengthened lower
bound is attained also for a non-abelian capable covered Lie algebra.
\end{enumerate}
\end{example}

\subsubsection{Field dependence and counterexamples}

\begin{example}[Field dependence and scalar extension]\label{ex:scalar-free}\label{ex:class3-quadratic-field}\label{ex:central-simple}\label{ex:sl2-borel}
\begin{enumerate}
\item \emph{Class-four scalar extension.}
The free two-generator class-four Lie algebra has homogeneous
dimensions $2,1,2,3$, hence dimension eight and nilpotency class four
over every field. By Theorem~\ref{thm:main-free-higher}(iii),
its covering dimension is five over $\mathbb Q$, $\mathbb R$,
$\mathbb C$, every finite field, and every algebraically closed field.
For $\K=\F_2(t)$ it is six: the $t$-adic valuation of a
square in $\K^\times$ is even, whereas the valuation of $t$ is one.
The same valuation argument applies over $\F_2(t,s)$ with the $t$-adic
valuation. Thus these fields of characteristic two are imperfect.
Let $L=\overline{\K}$. Free nilpotent Lie algebras commute with scalar
extension, since the free Lie algebra and the quotient by the
homogeneous ideal of brackets of length at least five commute with
extension of scalars. In particular
$\mathfrak f_{2,4}(\K)\otimes_\K L\cong\mathfrak f_{2,4}(L)$.
Consequently
\[
\mu_{\K}(\mathfrak f_{2,4}(\K))=6,qquad
\mu_L(\mathfrak f_{2,4}(\K)\otimes_\K L)=5.
\]
Covering dimension can therefore decrease under extension of scalars,
even with dimension, nilpotency class and number of generators fixed.
\item \emph{Class-three equality and quadratic extensions.} Theorem~\ref{thm:main-class3-equality}(v) gives a ten-dimensional class-three Lie algebra over $\mathbb R$ by restriction of scalars of $\mathfrak f_{2,3}(\mathbb C)$, with covering dimension three and lower central factor dimensions $4,2,4$. The same construction works over $\mathbb Q$ using $\mathbb Q(\sqrt2)$, and over every finite field $\F_q$ using $\F_{q^2}$. In characteristic two, $\K=\F_2(t)$ admits the purely inseparable quadratic extension $E=\K(\sqrt t)$, since the $t$-adic valuation of $t$ is odd, so the same construction gives $\mu_{\K}=3$. In contrast, over an algebraically closed field no class-three Lie algebra with a two-dimensional second lower central factor can have covering dimension three. Thus the existence of this equality family depends on the base field. More generally, Corollary~\ref{cor:class3-finite-extension} applied to $\F_{q^d}/\F_q$ gives, for every positive integer $d$, a $5d$-dimensional class-three Lie algebra with covering dimension three and lower central factor dimensions $(2d,d,2d)$.
\item \emph{Simple Lie algebras over the real and complex fields.} Over an algebraically closed field of characteristic zero, a Borel
subalgebra $\lib$ of $\mathfrak{sl}_2(\K)$ is two-dimensional and
solvable, yet covers $\mathfrak{sl}_2(\K)$ (every element stabilizes a
line in $\K^2$, and all stabilizers are conjugate under $\Ad(\GL_2(\K))$, where $\Ad(A)(X)=AXA^{-1}$),
showing that solvability need not pass from a covering subalgebra to the ambient Lie algebra. For $\mathfrak{sl}_3(\mathbb C)$,
Theorem~\ref{thm:main-semisimple}(i) gives
$\mu(\mathfrak{sl}_3(\mathbb C))=5$, with the Borel subalgebra $\lib$
being the unique covering subalgebra of minimum dimension up to
automorphism and its orbit in the flag variety having dimension
$3=\operatorname{codim}\lib$ (attaining
Theorem~\ref{thm:orbit-dimension}(iv)). For $\mathfrak{su}(3)$, the diagonal
skew-Hermitian
subalgebra gives $\mu(\mathfrak{su}(3))=2$ by
Theorem~\ref{thm:main-semisimple}(ii), whereas
$\mu(\mathfrak{sl}_2(\mathbb R))=\infty$ by
Theorem~\ref{thm:main-semisimple}(iii).
The compact real form $\mathfrak{su}(2)$ complexifies to
$\mathfrak{sl}_2(\mathbb C)$. Its maximal toral dimension (the rank used in
Theorem~\ref{thm:main-semisimple}(ii)) is one,
so
\[
\mu_{\mathbb R}(\mathfrak{su}(2))=1,\qquad
\mu_{\mathbb C}(\mathfrak{su}(2)\otimes_{\mathbb R}\mathbb C)=2.
\]
Together with Example~\ref{ex:scalar-free}(i), this shows that covering
dimension can increase or decrease under scalar extension, even when
both values are finite.
Finally, as noted in Remark~\ref{rem:cap-independent}, the centerless
Lie algebra $\mathfrak{sl}_2(\mathbb R)$ is capable but not covered, whereas
$H(n)$ for $n\geq2$ is covered but not capable.
\end{enumerate}
\end{example}

\subsection{Scalar extensions and adjoint-semisimple coverings}

\begin{proposition}[Elementary extensions and covering dimension]\label{prop:elementary-extension}
Let $\K\subseteq L$ be an elementary extension of fields in the language
of rings, and let $\g$ be a finite-dimensional Lie algebra over $\K$.
Then $\mu_{\K}(\g)=\mu_L(\g\otimes_\K L)$, including the value $\infty$.
In particular, this holds whenever both fields are algebraically closed.
\end{proposition}
\begin{proof}
Put $n=\dim\g$. If $n\leq1$, neither $\g$ nor its scalar extension has a proper covering subalgebra, so both covering dimensions are $\infty$. Assume $n\geq2$ and fix a basis $e_1,\ldots,e_n$ of $\g$. Let $b(x,y)$ denote the bracket
in coordinates, a bilinear polynomial map with coefficients in $\K$.
A covering subalgebra must be non-zero. For each $1\leq k<n$, the existence of a covering subalgebra of dimension
$k$ is expressed by the following first-order conditions with parameters in $\K$.
There exists an $n\times k$ matrix $U$ over $\K$ of rank $k$. Write $U_i$ for its $i$th column, and identify the basis vectors $e_i$ with their coordinate vectors. The matrix $U$ must satisfy both of the following conditions:
\begin{enumerate}
\item For every pair of indices $1\leq i,j\leq k$, there exists a vector $a_{ij}\in\K^k$ such that $b(U_i,U_j)=Ua_{ij}$.
\item For every vector $x\in\K^n$, there exist a matrix $P\in\K^{n\times n}$ and a vector $t\in\K^k$ such that $\det P\ne0$, $x=PUt$, and
\[
b(Pe_i,Pe_j)=P b(e_i,e_j)
\]
for every pair of indices $1\leq i,j\leq n$.
\end{enumerate}
Rank is expressed by
non-vanishing of at least one maximal minor. All matrix and vector quantifiers abbreviate finitely many
scalar quantifiers. Condition (i) expresses closure under the bracket, and condition (ii) expresses covering by automorphisms. Thus the
formula has the same truth value in $\K$ and $L$ by elementarity. Taking
the minimum over $k$, or assigning $\infty$ when no such $k$ exists,
proves the first assertion. The second follows from quantifier elimination
for algebraically closed fields, which implies model completeness
\cite{Marker2002}.
\end{proof}

\begin{proposition}[Adjoint-semisimple coverings]\label{prop:ad-semisimple-cover}
Let $\g$ be finite-dimensional over a field $\K$ of characteristic zero.
Suppose $\g$ has a proper covering subalgebra all of whose elements act
semisimply on $\g$ by adjoint operators, where semisimplicity means
 diagonalizability over an algebraic closure.
Then $\g$ is reductive. If $\K$ is algebraically closed, such a covering
subalgebra exists if and only if $\g$ is abelian and $\dim\g\geq2$.
\end{proposition}
\begin{proof}
Since $\ad(\varphi(x))=\varphi\ad(x)\varphi^{-1}$ for every automorphism
$\varphi$, the covering property implies that every $x\in\g$ acts
semisimply. Let $\lir$ be the solvable radical. Lie's theorem applied
to the adjoint representation of $\lir$ after extension to an algebraic
closure shows that $\ad(\lir')$ consists of nilpotent operators.
Semisimplicity forces $\lir'\subseteq\Z(\g)$, hence $\lir$ is nilpotent
of class at most two. For $x\in\lir$, the operator $\ad(x)$ is nilpotent
on $\lir$ and induces zero on $\g/\lir$, so it is nilpotent on $\g$.
Since $\ad(x)$ is both nilpotent and semisimple, it must vanish. Thus $\lir=\Z(\g)$, and Levi
 decomposition gives reductivity.
If $\K$ is algebraically closed and the semisimple summand is non-zero,
choose a non-zero root vector in that summand. Its adjoint operator on
$\g$ is nilpotent by the root-space decomposition and is non-zero since
the semisimple summand has zero center. This contradicts semisimplicity.
Hence $\g$ is abelian. Conversely, every abelian Lie algebra of dimension
at least two is covered by automorphic images of a line, and all its
adjoint operators are zero. No Lie algebra of dimension at most one admits a proper covering subalgebra.
\end{proof}

\begin{remark}\label{rem:compact-ad-semisimple}
The assumption that the base field is algebraically closed in the second assertion of Proposition~\ref{prop:ad-semisimple-cover} cannot be omitted. For the compact simple real Lie algebra $\mathfrak{su}(2)$, every adjoint operator is skew-adjoint with respect to the positive-definite inner product given by the negative Killing form, and is therefore diagonalizable over $\mathbb C$. A one-dimensional maximal toral subalgebra is covering by Theorem~\ref{thm:main-semisimple}(ii). Thus $\mathfrak{su}(2)$ is non-abelian but admits an adjoint-semisimple covering, with $\mu_{\mathbb R}(\mathfrak{su}(2))=1$.
\end{remark}

\subsection{Comparison with finite groups and open problems}

\begin{remark}[Comparison with automorphically covered finite groups]\label{rem:comparison}
\begin{enumerate}
\item \emph{Abelian groups and Lie algebras.} A non-trivial cyclic group cannot be a $\ast$-group, since no proper
subgroup contains a generator. A non-cyclic finite elementary abelian
group is a $\ast$-group by the transitivity of its general linear
automorphism group on lines, but non-cyclicity alone does not suffice
for arbitrary finite abelian groups. Indeed, let
$G=C_2\times C_4$, where $C_m$ denotes the cyclic group of order $m$. A proper covering subgroup would have to contain
an element of order four, hence would be cyclic of order four.
Its unique non-identity involution lies in the characteristic subgroup
$2G$ (in additive notation), so every automorphic image misses the
involutions outside $2G$. Thus $G$ is not a $\ast$-group.
By contrast, a finite-dimensional abelian Lie algebra $A(n)$ over any field $\K$ is covered if and only if
$n\ge 2$, in which case $\mu(A(n))=1$ (Proposition~\ref{prop:abelian}(i)).
\item \emph{Nilpotency and structural bounds.} In the Lie algebra setting, for a covered nilpotent
Lie algebra $\g$, the invariant $\mu(\g)$ bounds both the nilpotency
class and the $\Aut(\g)$-chief length via
$\operatorname{cl}(\g)\le\ell_{\Aut(\g)}(\g)\le\mu(\g)$
(Theorems~\ref{thm:main-structural} and \ref{thm:class}(ii)). Equality
$\operatorname{cl}(\g)=\mu(\g)$ forces the upper and lower central
series to coincide and $\Aut(\g)$ to act transitively on the lines of
every lower central factor; in class two, this yields a complete
characterization of $\mu(\g)=2$ (Theorem~\ref{thm:main-structural}(vi)).
In class three, Theorem~\ref{thm:main-class3-equality}(i) characterizes the equality cases with a one-dimensional second lower central factor, while Theorem~\ref{thm:main-class3-equality}(ii)--(v) establishes an obstruction arising from quadratic field extensions, a ten-dimensional structure theorem for the associated graded Lie algebra, and an existence criterion for the two-dimensional factor. Example~\ref{ex:class3-quadratic-field}(ii) illustrates the resulting dependence on the base field.
Moreover, for free nilpotent Lie
algebras of class two over any field,
$\mu(\mathfrak f_{d,2})=1+\lceil\log_2(\lfloor d/2\rfloor+1)\rceil$
(Theorem~\ref{thm:main-families}).
\item \emph{Simple groups and semisimple Lie algebras.} While non-abelian finite
simple groups admit no proper $\Aut$-covering subgroup \cite{Saxl1988},
over an algebraically closed field of characteristic zero a proper
subalgebra of a non-zero semisimple Lie algebra $\g$ is covering if and
only if it is a proper parabolic subalgebra. Consequently,
$\mu(\g)=\tfrac12(\dim\g+\operatorname{rk}\g)$, attained precisely by
the Borel subalgebras (Theorem~\ref{thm:main-semisimple}). Over
fields that are not algebraically closed, however, $\mu(\g)$ depends on the base field (for example, $\mu(\g)=\operatorname{rk}\g$ for
compact real semisimple Lie algebras, whereas
$\mu(\mathfrak{sl}_2(\mathbb R))=\infty$).
\item \emph{Schur covers and capability.} Automorphisms always lift to
Schur covers, and automorphic coverings are related to
capability. For a capable covered Lie algebra $\g$ with Schur cover $E$
and $W=\M(\g)$, writing $A=\Aut(\g)$, the covering dimension satisfies
\[
\mu(\g)+\ell_A(W)\leq\mu(\g)+\tau_A(W)\leq\mu(E)
\leq\mu(\g)+\dim\M(\g).
\]
For a non-zero multiplier, equality $\mu(E)=\mu(\g)+1$ requires $A$ to
act transitively on the lines of $W$
(Theorems~\ref{thm:main-schur} and \ref{thm:main-capability}).
The strengthened lower bound is attained in
Example~\ref{ex:central-free}(i)--(ii).
\end{enumerate}
\end{remark}

\begin{remark}[Open problems]\label{rem:concluding}\label{sec:concluding}
Several questions remain open concerning equality in higher nilpotency classes and the behavior of covering dimensions under central and scalar extensions.

\begin{enumerate}
\item Determine the exact value, asymptotic behavior, and field
dependence of $\mu(\mathfrak f_{d,c})$ for free nilpotent Lie algebras
of class $c\geq3$, beyond the bounds and the exact two-generator
class-three and class-four values in
Theorem~\ref{thm:main-free-higher}.
\item Classify the remaining cases of equality in $\operatorname{cl}(\g)=\mu(\g)$ for nilpotent Lie algebras of class $c\geq3$. In class three, the case $\dim(\gamma_2/\gamma_3)=1$ is settled by Theorem~\ref{thm:main-class3-equality}(i). For $\dim(\gamma_2/\gamma_3)=2$, Theorem~\ref{thm:main-class3-equality}(ii)--(v) determines existence, dimensions, the associated graded structure, and minimum covering subalgebras. The remaining question in this case is whether equality forces
\[
\g\cong\operatorname{gr}_{\gamma}(\g)
\cong\operatorname{Res}_{E/\K}\mathfrak f_{2,3}(E)
\]
for a quadratic extension $E/\K$, or whether non-trivial filtered deformations also admit three-dimensional coverings.

For $\dim(\gamma_2/\gamma_3)=d\geq3$ in class three, Corollary~\ref{cor:class3-finite-extension} provides examples attaining equality for field extensions of degree $d$. Determine whether all such equality cases arise, at least at the associated graded level, from finite field extensions, and whether equality is possible over fields with no extension of degree $d$. The classification in class $c\geq4$ also remains open.
\item For a field extension $L/\K$, determine conditions on the Lie algebra
and on the extension ensuring
$\mu_{\K}(\g)=\mu_L(\g\otimes_\K L)$ beyond elementary extensions
(Proposition~\ref{prop:elementary-extension}). Example~\ref{ex:scalar-free}(i) and (iii) show that neither inequality holds
uniformly, even for finite covering dimensions.
\item Characterize capable covered Lie algebras for which
$\mu(E)=\mu(\g)+\tau_{\Aut(\g)}(\M(\g))$ for a Schur cover $E$,
beyond the abelian and non-abelian examples in
Example~\ref{ex:central-free}(i)--(ii).
Determine when the strengthened lower bound is strict, and develop
methods for computing the module invariant $\tau_A$ for $A=\Aut(\g)$.
\item Extend Proposition~\ref{prop:ad-semisimple-cover} to fields that
are not algebraically closed and to positive characteristic. In
characteristic zero, reductivity is necessary but not sufficient,
as $\mathfrak{sl}_2(\mathbb R)$ shows. On the other hand, non-abelian examples do exist over $\mathbb R$, as illustrated by $\mathfrak{su}(2)$ in Remark~\ref{rem:compact-ad-semisimple}. The case of algebraically closed fields of characteristic zero is characterized in Proposition~\ref{prop:ad-semisimple-cover}.
Determine which reductive Lie algebras over other fields admit proper
coverings by adjoint-semisimple elements, and investigate analogous results in positive characteristic.
\end{enumerate}
\end{remark}

\section{Computational methods and results}\label{sec:computations}
\begingroup
\setlength{\tabcolsep}{3.5pt}
\setlength{\LTpre}{4pt}
\setlength{\LTpost}{4pt}
\setlength{\LTcapwidth}{0.95\textwidth}
\renewcommand{\arraystretch}{1.12}
\subsection{Mathematical formulation}
The covering dimension alone does not determine the automorphism classes of minimum-dimensional covering subalgebras. The finite-field examples exhibit distinct automorphism orbits of minimum-dimensional covering subalgebras, illustrate the sharpness of the structural bounds in Theorems~\ref{thm:main-structural}--\ref{thm:main-capability}, and relate the covering dimensions of Lie algebras to those of their Schur covers. The exact orbit classifications concern individual Lie algebras over the specified finite fields. The rank, module, and restriction-of-scalars calculations concern explicit constructions rather than complete covering orbit classifications; theoretical deductions are identified separately in the tables.

Throughout the exact enumerations, the ground field is the prime field $\F_p$. Let $n=\dim\g$, $A=\Aut_{\F_p}(\g)$, and let $\mu(\g)$ denote the minimum dimension of a proper Lie subalgebra $S$ satisfying
\[
\bigcup_{a\in A}a(S)=\g.
\]
If no such subalgebra exists, then $\mu(\g)=\infty$. Write $A(r)$ for the abelian Lie algebra of dimension $r$, $H(r)$ for the Heisenberg Lie algebra of dimension $2r+1$, and $\mathfrak f_{d,c}$ for the free nilpotent Lie algebra on $d$ generators of class $c$. The Lie algebras $L_4$ and $\mathfrak{aff}_2$ are defined by the brackets in Table~\ref{tab:inputs}. As before, $\gamma_1(\g)=\g$ and $\gamma_{i+1}(\g)=[\gamma_i(\g),\g]$ denote the terms of the lower central series. A dash denotes an inapplicable quantity or an unavailable numerical value, as specified by the relevant column or table note.
For each $0\leq j\leq n$, consider the set of Lie subalgebras
\[
\mathcal L_j(\g)=\{S\leq\g:\dim S=j,\ [S,S]\subseteq S\},
\]
where $S\leq\g$ denotes a vector subspace. The full automorphism group $A$ acts on $\mathcal L_j(\g)$. For an orbit $\mathcal O$ of this action, put $m_{\mathcal O}=|\mathcal O|$ and $u_{\mathcal O}=|\bigcup_{T\in\mathcal O}T|$. Then $\mathcal O$ is a covering orbit precisely when $j<n$ and $u_{\mathcal O}=p^n$. Thus $\mu(\g)$ is the least $j<n$ for which such an orbit exists, or $\infty$ otherwise. The full Lie algebra is included in $\mathcal L_n(\g)$ but is not a covering subalgebra. The number of covering subalgebras of dimension $j$ is the sum of $m_{\mathcal O}$ over the covering orbits in $\mathcal L_j(\g)$.
\par
The numerical results are based on exhaustive enumerations and explicit structural computations in GAP 4.16.1 \cite{GAP2026} and Python, together with the theoretical deductions identified above \cite{phase1,phase2,phase3}. Exhaustiveness here refers to the subalgebras and automorphisms of each specified Lie algebra, not to a classification of all Lie algebras over $\F_p$.
Bracket closure determines $\mathcal L_j(\g)$, and the invertible linear maps preserving the bracket constitute $A$. The orbit--stabilizer identity relates the size of a subalgebra orbit to the order of its stabilizer, while the cardinality of its union determines the covering property. For eleven of the sixteen Lie algebra and field pairs in Table~\ref{tab:aut}, an unrestricted search in the full general linear group yields the same set of automorphisms as the bracket-restricted search. For the common inputs, the GAP and Python enumerations yield identical subalgebra orbit classifications.

\subsection{Organization of the computational methods}\label{sec:architecture}
Figure~\ref{fig:covering-algorithm} distinguishes three related procedures: exact orbit enumeration, structural computations, and homological computations. The action of the full automorphism group on the enumerated Lie subalgebras yields their classification up to automorphism. For the explicit structural constructions, ranks, invariant subspaces, and lower central factors can be determined without enumerating the full automorphism group. The calculations for a specified central stem extension combine second homology with the automorphism actions on its kernel, using the orbit classifications of the base and extension where available. The independent GAP and Python enumerations are compared for the common prime-field inputs.

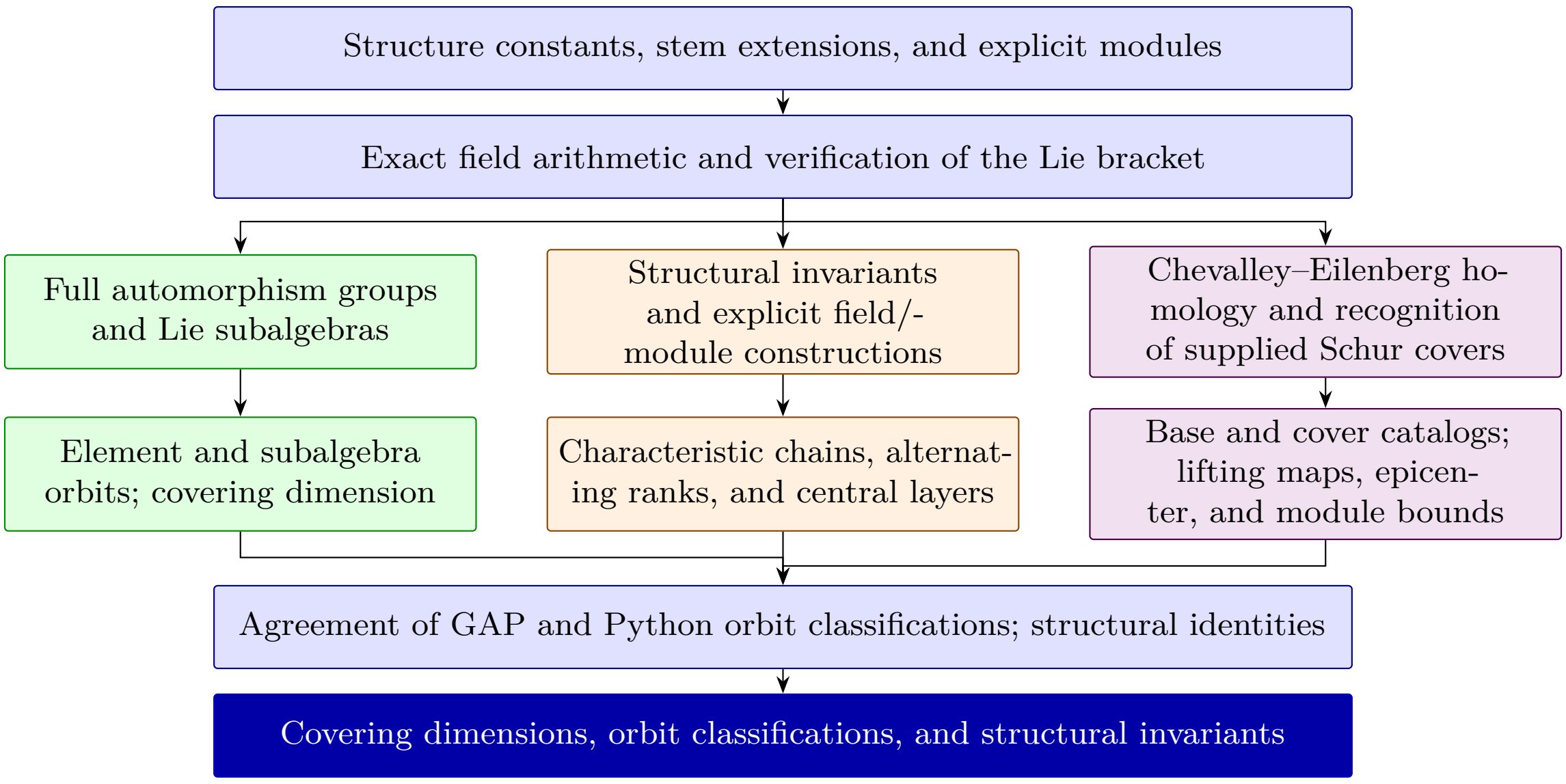
\begin{figure}[H]
\centering
\begin{tikzpicture}[>=Stealth,font=\small,
 block/.style={draw,rounded corners=1pt,align=center,text width=4.35cm,minimum height=11mm,inner sep=3pt},
 wide/.style={draw,rounded corners=1pt,align=center,text width=10.8cm,minimum height=8mm,inner sep=3pt}]
\node[wide,fill=blue!12,draw=blue!55!black] (input) at (0,0) {Structure constants, stem extensions, and explicit modules};
\node[wide,fill=blue!12,draw=blue!55!black] (validation) at (0,-1.05) {Exact field arithmetic and verification of the Lie bracket};
\node[block,fill=green!12,draw=green!55!black] (exact) at (-5.25,-2.55) {Full automorphism groups and Lie subalgebras};
\node[block,fill=orange!12,draw=orange!55!black] (struct) at (0,-2.55) {Structural invariants and explicit field/module constructions};
\node[block,fill=violet!12,draw=violet!55!black] (hom) at (5.25,-2.55) {Chevalley--Eilenberg homology and recognition of supplied Schur covers};
\node[block,fill=green!12,draw=green!55!black] (orb) at (-5.25,-4.12) {Element and subalgebra orbits; covering dimension};
\node[block,fill=orange!12,draw=orange!55!black] (ranks) at (0,-4.12) {Characteristic chains, alternating ranks, and central layers};
\node[block,fill=violet!12,draw=violet!55!black] (mod) at (5.25,-4.12) {Base and cover catalogs; lifting maps, epicenter, and module bounds};
\node[wide,fill=blue!12,draw=blue!55!black] (check) at (0,-5.6) {Agreement of GAP and Python orbit classifications; structural identities};
\node[wide,fill=blue!65!black,draw=blue!75!black,text=white] (res) at (0,-6.65) {Covering dimensions, orbit classifications, and structural invariants};
\draw[->] (input)--(validation);
\foreach \x in {exact,struct,hom} {\draw[->] (validation.south) -- ++(0,-.22) -| (\x.north);}
\draw[->] (exact)--(orb);\draw[->] (struct)--(ranks);\draw[->] (hom)--(mod);
\foreach \x in {orb,ranks,mod} {\draw[->] (\x.south) -- ++(0,-.25) -| (check.north);}
\draw[->] (check)--(res);
\end{tikzpicture}
\caption{Relation between the orbit, structural, and homological calculations. The Schur-extension branch also uses the base and cover catalogs from the exact enumeration branch.}\label{fig:covering-algorithm}
\end{figure}

\subsection{Algorithms and correctness}\label{sec:algorithms}
Algorithm~\ref{alg:master} determines the covering dimension and complete list of subalgebra orbits whenever the exhaustive search is within the prescribed limits. Algorithm~\ref{alg:enumerate} constructs the full automorphism group and the subalgebra set, and Algorithm~\ref{alg:module} determines the multiplier invariants of a specified stem extension. The structural alternatives arise from the explicit constructions in Section~\ref{sec:extensions}.

\begin{algorithm}[H]
\caption{Determination of covering dimensions and structural invariants}\label{alg:master}
\begin{algorithmic}[1]
\Require A prime-field Lie algebra or an explicit structural construction; optional stem extension $\pi:E\twoheadrightarrow\g$
\Ensure Covering dimensions, orbit classifications, and structural or multiplier invariants, as applicable
\If{the input specifies a structural or module construction only}
  \State Compute the ranks, module orbits, or central layers for that construction
  \State \Return the invariants of the construction
\EndIf
\State Validate alternation and the Jacobi identity on the input basis
\State $(A,\mathcal L)\gets\Call{Enumerate}{\g}$ \Comment{Algorithm~\ref{alg:enumerate}}
\If{enumeration is incomplete}
  \State \Return undetermined covering dimension and no complete catalog
\EndIf
\State $\mathcal V\gets$ vector orbits of $A$ on $\g$
\State Fix a total ordering on $\mathcal L$
\State $C\gets\varnothing$, $\mu\gets\infty$, $R\gets\mathcal L$
\While{$R\ne\varnothing$}
  \State Select the least $S\in R$; $\mathcal O\gets\{a(S):a\in A\}$
  \State $R\gets R\setminus\mathcal O$; $u\gets|\bigcup_{T\in\mathcal O}T|$
  \State $b\gets (S\cap V\ne\varnothing\text{ for all }V\in\mathcal V)$
  \State Verify $b\Longleftrightarrow u=p^{\dim\g}$
  \State $c\gets b\land(\dim S<\dim\g)$
  \State Append $(S,\dim S,|\mathcal O|,u,c)$ to $C$
  \If{$c$} \State $\mu\gets\min(\mu,\dim S)$ \EndIf
\EndWhile
\State $J\gets$ structural invariants (center and derived dimensions, nilpotency class)
\If{a candidate extension is supplied}
  \State $D\gets\Call{SchurModule}{\g,E}$ \Comment{Algorithm~\ref{alg:module}}
  \State \Return $(\mu,C,J,D)$
\EndIf
\State \Return $(\mu,C,J)$
\end{algorithmic}
\end{algorithm}

\noindent\textit{Correctness of the orbit test.} Let $V_1,\ldots,V_r$ denote the vector orbits of $A$ on $\g$. Then\begin{equation}\label{eq:computational-orbit-test}
\bigcup_{a\in A}a(S)=\g\quad\Longleftrightarrow\quad S\cap V_i\ne\varnothing\quad(1\le i\le r).
\end{equation}
If the union equals $\g$, each $V_i$ contains a vector $a(s)$ for some $a\in A$ and $s\in S$. Since $V_i$ is $A$-invariant, $s\in S\cap V_i$. Conversely, if $s\in S\cap V_i$, then $A\cdot s=V_i$ is contained in the union. The condition is constant on each subalgebra orbit. Since Algorithm~\ref{alg:enumerate} determines all subalgebras, Algorithm~\ref{alg:master} considers every orbit exactly once and hence determines the minimum. Finiteness guarantees termination of the unrestricted searches; exceeding a resource limit does not establish non-existence of a covering subalgebra.

To construct $A$, Algorithm~\ref{alg:enumerate} extends linearly independent sequences of images of basis elements, imposing the bracket relations as soon as the required images are available. To determine $\mathcal L$, it constructs the full lattice of vector subspaces before applying the bracket-closure criterion. This distinction is necessary because a subspace used to generate a Lie subalgebra need not itself be closed under the bracket.

\begin{algorithm}[H]
\caption{Exhaustive automorphism and subalgebra enumeration}\label{alg:enumerate}
\begin{algorithmic}[1]
\Require Ordered basis $e_1,\ldots,e_n$ and structure constants over $\F_p$
\Ensure Full automorphism group $A$ and subalgebra list $\mathcal L$
\State Construct linearly independent sequences $v_i$ of images of the basis elements $e_i$
\State Force $v_k=c[v_i,v_j]$ whenever $e_k=c[e_i,e_j]$, $c\in\F_p^\times$, $i,j<k$
\State Discard partial assignments that violate bracket relations on the assigned images
\State Let $A$ consist of the complete assignments preserving all basis-pair brackets
\State $P_0\gets\{\{0\}\}$
\For{$k=0,\ldots,n-1$}
  \State $P_{k+1}\gets\{S+\langle x\rangle:S\in P_k,\ x\in\g\setminus S\}$
\EndFor
\State $\mathcal L\gets\varnothing$
\For{each $S\in\bigcup_{k=0}^n P_k$}
  \If{all brackets of basis pairs of $S$ belong to $S$}
    \State Append $S$ to $\mathcal L$
  \EndIf
\EndFor
\State \Return $(A,\mathcal L)$
\end{algorithmic}
\end{algorithm}

\noindent\textit{Correctness of the enumeration.} Every automorphism satisfies the prescribed bracket identities and the tests on partial basis images. Conversely, every complete assignment is invertible by linear independence and preserves the bracket by bilinearity. Every positive-dimensional subspace has a codimension-one subspace; induction on dimension therefore proves that successive extensions generate all subspaces, with repetitions removed. Bilinearity and alternation reduce bracket closure to brackets of basis pairs. In the independent GAP enumeration, reduced row echelon forms replace successive subspace extensions.

For a specified stem extension, Algorithm~\ref{alg:module} computes the second homology and epicenter of the base and determines the induced action on the kernel. The recurrence for invariant subspaces yields the composition length of the multiplier module. For the base Lie algebra, the same recurrence gives the longest chain of invariant Lie subalgebras; to obtain the $A$-chief length as defined in Section~\ref{sec:prelim}, the chain must consist of invariant ideals. In the structural example below, all enumerated invariant Lie subalgebras are ideals. The minimization defining $\tau_A$ ranges over all vector subspaces of the module, not just the invariant ones.

\begin{algorithm}[H]
\caption{Schur covers and induced actions on Schur multipliers}\label{alg:module}
\begin{algorithmic}[1]
\Require $\g$ with basis $e_1,\ldots,e_n$, candidate extension $\pi:E\to\g$, kernel $W=\ker\pi$
\Ensure Multiplier dimension, epicenter, $\ell_A(W)$ and $\tau_A(W)$
\State Compute $d_2:\Lambda^2\g\to\g$ and $d_3:\Lambda^3\g\to\Lambda^2\g$; verify $d_2d_3=0$
\State $m\gets\binom n2-\rk d_2-\rk d_3$
\State $\Z^*(\g)\gets\{x\in\g:x\wedge e_i\in\operatorname{im}d_3\text{ for }1\leq i\leq n\}$
\State Verify $\pi$ is surjective and bracket-preserving, $W\subseteq \Z(E)\cap E'$, $\dim W=m$
\State If a stem-extension condition fails, return failure.
\State Obtain base and cover catalogs by Algorithm~\ref{alg:master} without an extension
\State If either catalog is incomplete, return $(m,\Z^*(\g))$ only.
\State Restrict kernel-stabilizing automorphisms to $W$ and induce quotient maps
\State Let $A=\Aut_{\F_p}(\g)$; verify surjectivity onto $A$ and uniqueness of the kernel action for each quotient map
\State $I\gets$ induced action on $W$; $\mathcal I\gets\varnothing$; $\tau\gets m$
\For{each vector subspace $S\le W$}
  \If{$\bigcup_{i\in I}i(S)=W$} \State $\tau\gets\min(\tau,\dim S)$ \EndIf
  \If{$i(S)=S$ for all $i\in I$} \State Append $S$ to $\mathcal I$ \EndIf
\EndFor
\For{each $S\in\mathcal I$ in increasing dimension}
  \State $h(S)\gets\max(\{h(T)+1:T\in\mathcal I,\ T\subsetneq S\}\cup\{0\})$
\EndFor
\State \Return $(m,\Z^*(\g),h(W),\tau)$
\end{algorithmic}
\end{algorithm}

\noindent\textit{Correctness of the module test.} The multiplier rank formula follows from second homology, and the epicenter criterion follows from its exterior-center characterization, since the exterior product is represented in $\Lambda^2\g/\operatorname{im}d_3$. In Algorithm~\ref{alg:module}, $x\wedge e_i$ denotes the ordinary exterior product in $\Lambda^2\g$. The stem condition together with the kernel dimension identifies the specified extension as a Schur cover. Theorems~\ref{thm:main-schur} and~\ref{thm:main-capability} justify the induced action on the kernel. Induction on dimension proves the chain recurrence, and the search over all kernel subspaces yields the minimum defining $\tau_A$. The homological and module calculations are performed in Python, with independent GAP enumerations of the automorphism groups and subalgebras of the base and cover. The algorithm recognizes a supplied Schur cover rather than constructing arbitrary ones.

\subsection{Computational complexity}
Write $Q=p^n$, $a=|A|$, and let $B_k={n\brack k}_p$ be the Gaussian binomial coefficient. The number of ordered bases is $\prod_{i=0}^{n-1}(Q-p^i)$, which is the number of complete candidates in an unrestricted automorphism search. The search through independent partial basis images has at most $\sum_{k=1}^n\prod_{i=0}^{k-1}(Q-p^i)$ such independent sequences. This count does not include the cost of generating trial images or testing bracket relations. The reduction of the search space by the bracket relations depends on the Lie algebra; no uniform improvement follows from this count. There are $\sum_{k=0}^n B_k$ subspaces to examine for bracket closure, with at most $\binom{k}{2}$ basis-pair tests for each subspace of dimension $k$. With explicit vector sets, the number of vector insertions in successive subspace extensions is bounded by
\[
\sum_{k=0}^{n-1} B_k Qp^{k+1}.
\]
This count precedes the identification of repeated subspaces and excludes the cost of set operations. If $r_k$ is the number of subalgebra orbits in dimension $k$, at most $a\sum_k r_k p^k$ vector-image evaluations suffice to form the automorphic images of their representatives. Equation~\eqref{eq:computational-orbit-test} permits the covering condition to be tested through vector-orbit labels; the implementation also computes union cardinalities as a direct cross-check of the equivalent orbit-intersection criterion. For a multiplier module of dimension $m$, the total number of subspaces to examine is
\[
\sum_{k=0}^m {m\brack k}_p.
\]
The chain recurrence requires at most quadratically many inclusion tests in the number of invariant subspaces. These counts describe individual operations rather than running times or bit complexity. The size of the searches confines exhaustive enumeration to small finite examples under the chosen resource limits.

\subsection{Implementation of the computational methods}\label{sec:unified}
The Python implementation in Appendix~\ref{app:python} uses exact arithmetic over prime fields. The automorphism groups and subalgebra orbits are determined directly from the structure constants, independently of the GAP computations. The same arithmetic gives the Chevalley--Eilenberg differentials, characteristic chains, and the invariants of the determinant-twisted quadratic module and the restriction-of-scalars constructions, the latter expressed in coordinates over the prime field.

Algorithms~\ref{alg:master} and \ref{alg:enumerate} determine the covering dimension from the bracket-preserving basis images and the lattice of subspaces. In Algorithm~\ref{alg:module}, the image of the action on the kernel $W\cong\M(\g)$ is represented by all its induced permutations on the vectors of $W$. The action of the base automorphism group need not be faithful. A completed enumeration with no proper covering orbit gives $\mu=\infty$; a search interrupted by a resource limit does not determine $\mu$. The structural calculations do not require a full orbit enumeration.

\subsection{Computational results and orbit classifications}\label{sec:summary}
The classification by automorphism separates the existence of a proper covering subalgebra from its minimum dimension and the number of distinct covering orbits. Across the sixteen distinct Lie algebra and field pairs in Table~\ref{tab:catalogue}, the 1603 Lie subalgebras (including the zero and full Lie algebras) belong to 125 automorphism orbits. Of these, 22 consist of proper covering subalgebras, accounting for 596 subalgebras.

{\small
\setlength{\tabcolsep}{2.5pt}
\begin{longtable}{@{}lrrrrrrrrr@{}}
\caption{Structural invariants and covering dimensions of the exact finite-field inputs (Theorems~\ref{thm:main-structural}--\ref{thm:main-semisimple}).}\label{tab:catalogue}\label{tab:comp-exact}\label{tab:structural}\\
\toprule
Lie algebra & $p$ & $n$ & $|A|$ & Subalgebras & Orbits & $\mu$ & $\dim \Z(\g)$ & $\dim\g'$ & $\operatorname{cl}(\g)$\\
\midrule\endfirsthead
\multicolumn{10}{l}{\small Table \thetable\ (continued)}\\
\toprule
Lie algebra & $p$ & $n$ & $|A|$ & Subalgebras & Orbits & $\mu$ & $\dim \Z(\g)$ & $\dim\g'$ & $\operatorname{cl}(\g)$\\
\midrule\endhead
\midrule\multicolumn{10}{r}{\small Continued on next page}\\\endfoot
\bottomrule\endlastfoot
$A(2)$ & 2 & 2 & 6 & 5 & 3 & 1 & 2 & 0 & 1\\
$A(2)$ & 3 & 2 & 48 & 6 & 3 & 1 & 2 & 0 & 1\\
$A(3)$ & 2 & 3 & 168 & 16 & 4 & 1 & 3 & 0 & 1\\
$H(1)$ & 2 & 3 & 24 & 12 & 5 & 2 & 1 & 1 & 2\\
$H(1)$ & 3 & 3 & 432 & 19 & 5 & 2 & 1 & 1 & 2\\
$H(1)\oplus A(1)$ & 2 & 4 & 192 & 43 & 10 & 3 & 2 & 1 & 2\\
$L_4$ & 2 & 4 & 32 & 31 & 12 & $\infty$ & 1 & 2 & 3\\
$\mathfrak{aff}_2$ & 3 & 2 & 6 & 6 & 4 & $\infty$ & 0 & 1 & --\\
$H(1)\oplus H(1)$ & 2 & 6 & 18432 & 625 & 27 & 4 & 2 & 2 & 2\\
$\mathfrak f_{2,3}$ & 2 & 5 & 384 & 98 & 13 & 3 & 2 & 3 & 3\\
$0$ & 2 & 0 & 1 & 1 & 1 & $\infty$ & 0 & 0 & 0\\
$A(1)$ & 2 & 1 & 1 & 2 & 2 & $\infty$ & 1 & 0 & 1\\
$H(1)\oplus A(1)$ & 3 & 4 & 23328 & 104 & 10 & 3 & 2 & 1 & 2\\
$\mathfrak f_{3,2}$ & 2 & 6 & 86016 & 577 & 14 & 2 & 3 & 3 & 2\\
$\mathfrak{sl}_2$ & 3 & 3 & 24 & 19 & 6 & $\infty$ & 0 & 3 & --\\
$\mathfrak{sl}_2$ & 5 & 3 & 120 & 39 & 6 & $\infty$ & 0 & 3 & --\\
\end{longtable}}

\noindent\textit{Note.} The zero Lie algebra has class zero, and a dash in the class column denotes a non-nilpotent Lie algebra. For the free class-two and simple Lie algebras, the structural invariants follow directly from the brackets and the covering dimensions from exhaustive enumeration.\par

Even when the covering dimension is known, the classification of minimum covering subalgebras up to automorphism may be non-trivial. Over $\F_2$, the Lie algebra $H(1)\oplus H(1)$ has two covering orbits in dimension $4$, of sizes $9$ and $18$, whereas $\mathfrak f_{3,2}$ has two covering orbits in dimension $2$, of sizes $84$ and $112$. In each case these are precisely the orbits of covering subalgebras of minimum dimension (Table~\ref{tab:minimum-summary}).

{\small
\begin{longtable}{@{}lrrlrr@{}}
\caption{Minimum-dimensional covering orbits: multiplicities and representatives.}\label{tab:minimum-summary}\label{tab:comp-orbits}\label{tab:minreps}\\
\multicolumn{6}{c}{\textbf{(a) Multiplicities and totals}}\\[2pt]
\toprule
Lie algebra & $p$ & $\mu$ & Minimum orbit sizes & Minimum total & All covers\\
\midrule\endfirsthead
\multicolumn{6}{l}{\small Table \thetable\ (continued)}\\
\multicolumn{6}{c}{\textbf{(a) Multiplicities and totals}}\\[2pt]
\toprule
Lie algebra & $p$ & $\mu$ & Minimum orbit sizes & Minimum total & All covers\\
\midrule\endhead
\midrule\multicolumn{6}{r}{\small Continued on next page}\\\endfoot
\bottomrule\endlastfoot
$A(2)$ & 2 & 1 & $(3)$ & 3 & 3\\
$A(2)$ & 3 & 1 & $(4)$ & 4 & 4\\
$A(3)$ & 2 & 1 & $(7)$ & 7 & 14\\
$H(1)$ & 2 & 2 & $(3)$ & 3 & 3\\
$H(1)$ & 3 & 2 & $(4)$ & 4 & 4\\
$H(1)\oplus A(1)$ & 2 & 3 & $(3)$ & 3 & 3\\
$H(1)\oplus H(1)$ & 2 & 4 & $(9,18)$ & 27 & 42\\
$\mathfrak f_{2,3}$ & 2 & 3 & $(12)$ & 12 & 15\\
$H(1)\oplus A(1)$ & 3 & 3 & $(4)$ & 4 & 4\\
$\mathfrak f_{3,2}$ & 2 & 2 & $(84,112)$ & 196 & 504\\
\end{longtable}
\addtocounter{table}{-1}
\begin{longtable}{@{}lrrlrr@{}}
\caption[]{\textit{Continued.} (b) Representatives and stabilizers}\\
\toprule
Lie algebra & $p$ & $\mu$ & Representative subalgebra & Orbit size & Stabilizer\\
\midrule\endfirsthead
\multicolumn{6}{l}{\small Table \thetable\ (continued)}\\
\multicolumn{6}{c}{\textbf{(b) Representatives and stabilizers}}\\[2pt]
\toprule
Lie algebra & $p$ & $\mu$ & Representative subalgebra & Orbit size & Stabilizer\\
\midrule\endhead
\midrule\multicolumn{6}{r}{\small Continued on next page}\\\endfoot
\bottomrule\endlastfoot
$A(2)$ & 2 & 1 & $\langle e_{2}\rangle$ & 3 & 2\\
$A(2)$ & 3 & 1 & $\langle e_{2}\rangle$ & 4 & 12\\
$A(3)$ & 2 & 1 & $\langle e_{3}\rangle$ & 7 & 24\\
$H(1)$ & 2 & 2 & $\langle e_{3}, e_{2}\rangle$ & 3 & 8\\
$H(1)$ & 3 & 2 & $\langle e_{3}, e_{2}\rangle$ & 4 & 108\\
$H(1)\oplus A(1)$ & 2 & 3 & $\langle e_{4}, e_{3}, e_{2}\rangle$ & 3 & 64\\
$H(1)\oplus H(1)$ & 2 & 4 & $\langle e_{6}, e_{5}, e_{3}, e_{2}\rangle$ & 9 & 2048\\
$H(1)\oplus H(1)$ & 2 & 4 & $\langle e_{6}, e_{5}, e_{3}, e_{2}+e_{4}\rangle$ & 18 & 1024\\
$\mathfrak f_{2,3}$ & 2 & 3 & $\langle e_{5}, e_{3}, e_{2}\rangle$ & 12 & 32\\
$H(1)\oplus A(1)$ & 3 & 3 & $\langle e_{4}, e_{3}, e_{2}\rangle$ & 4 & 5832\\
$\mathfrak f_{3,2}$ & 2 & 2 & $\langle e_{6}, e_{3}\rangle$ & 84 & 1024\\
$\mathfrak f_{3,2}$ & 2 & 2 & $\langle e_{6}, e_{1}\rangle$ & 112 & 768\\
\end{longtable}}

\noindent\textit{Note.} The spans in panel (b) are relative to the ordered basis in Table~\ref{tab:inputs}. The last column of panel (a) counts all proper covering subalgebras, not merely those of minimum dimension. All other inputs in Table~\ref{tab:catalogue} have no proper covering orbit.\par

For a finite-dimensional Lie algebra $\g$ over $\F_p$, $\M(\g)=H_2(\g,\F_p)$ is the Schur multiplier, and $\Z^*(\g)$ is the epicenter, which vanishes precisely when $\g$ is capable. Put $d_2:\Lambda^2\g\to\g$ and $d_3:\Lambda^3\g\to\Lambda^2\g$ for the Chevalley--Eilenberg differentials with trivial coefficients. Then
\[
\dim \M(\g)=\binom n2-\rk d_2-\rk d_3.
\]
The homological data in Table~\ref{tab:homology-summary} distinguish the non-capable Lie algebra $H(2)$ from the capable example $H(1)$. In particular, the former has a non-zero epicenter. The table includes the ranks of the differentials and dimensions of the exterior powers, kernels, and images; no Schur cover of $H(2)$ is enumerated.

{\small
\setlength{\tabcolsep}{2pt}
\begin{longtable}{@{}lrrrrrrrrrrr@{}}
\caption{Schur multipliers, epicenters, capability, and Chevalley--Eilenberg dimensions (Theorems~\ref{thm:main-schur}--\ref{thm:main-capability}).}\label{tab:homology-summary}\label{tab:comp-homology}\label{tab:ce}\\
\toprule
Lie algebra & $p$ & $n$ & $\rk d_2$ & $\rk d_3$ & $\dim\M(\g)$ & $\dim\Z^*(\g)$ & Capable & $\dim\Lambda^2\g$ & $\dim\Lambda^3\g$ & $\dim\ker d_2$ & $\dim\operatorname{im}d_3$\\
\midrule\endfirsthead
\multicolumn{12}{l}{\small Table \thetable\ (continued)}\\
\toprule
Lie algebra & $p$ & $n$ & $\rk d_2$ & $\rk d_3$ & $\dim\M(\g)$ & $\dim\Z^*(\g)$ & Capable & $\dim\Lambda^2\g$ & $\dim\Lambda^3\g$ & $\dim\ker d_2$ & $\dim\operatorname{im}d_3$\\
\midrule\endhead
\midrule\multicolumn{12}{r}{\small Continued on next page}\\\endfoot
\bottomrule\endlastfoot
$A(2)$ & 2 & 2 & 0 & 0 & 1 & 0 & Yes & 1 & 0 & 1 & 0\\
$A(2)$ & 3 & 2 & 0 & 0 & 1 & 0 & Yes & 1 & 0 & 1 & 0\\
$H(1)$ & 2 & 3 & 1 & 0 & 2 & 0 & Yes & 3 & 1 & 2 & 0\\
$A(1)$ & 2 & 1 & 0 & 0 & 0 & 1 & No & 0 & 0 & 0 & 0\\
$\mathfrak{aff}_2$ & 3 & 2 & 1 & 0 & 0 & 0 & Yes & 1 & 0 & 0 & 0\\
$A(3)$ & 2 & 3 & 0 & 0 & 3 & 0 & Yes & 3 & 1 & 3 & 0\\
$H(2)$ & 2 & 5 & 1 & 4 & 5 & 1 & No & 10 & 10 & 9 & 4\\
\end{longtable}}

For each enumerated Schur cover $\pi:E\twoheadrightarrow\g$, write $W=\ker\pi\cong\M(\g)$ for its central kernel, $\mathcal S=\operatorname{Stab}_{\Aut(E)}(W)$, and let $I$ denote the image of $A$ acting on $W$ through lifts. Write $\ell_A(W)$ for the length of an $A$-composition series of $W$ and $\tau_A(W)$ for the minimum dimension of a vector subspace of $W$ whose $A$-images cover $W$ (the full space is allowed). Table~\ref{tab:bounds-summary} records the multiplier orbits and invariant subspaces together with the bounds for capable covered bases:
\[
\mu(\g)+\ell_A(W)\le\mu(\g)+\tau_A(W)\le\mu(E)\le\mu(\g)+\dim W.
\]

{\small
\setlength{\tabcolsep}{2pt}
\begin{longtable}{@{}lrrrrrrrrll@{}}
\caption{Multiplier modules and covering dimension bounds for Schur covers.}\label{tab:bounds-summary}\label{tab:comp-bounds}\label{tab:module}\\
\toprule
Base & $p$ & $\mu(\g)$ & $\ell_A$ & $\tau_A$ & $\mu(\g)+\tau_A$ & $\mu(E)$ & $\mu(\g)+\dim W$ & $\dim W$ & Orbit sizes & Invariant dims.\\
\midrule\endfirsthead
\multicolumn{11}{l}{\small Table \thetable\ (continued)}\\
\toprule
Base & $p$ & $\mu(\g)$ & $\ell_A$ & $\tau_A$ & $\mu(\g)+\tau_A$ & $\mu(E)$ & $\mu(\g)+\dim W$ & $\dim W$ & Orbit sizes & Invariant dims.\\
\midrule\endhead
\midrule\multicolumn{11}{r}{\small Continued on next page}\\\endfoot
\bottomrule\endlastfoot
$A(2)$ & 2 & 1 & 1 & 1 & 2 & 2 & 2 & 1 & $(1,1)$ & $(0,1)$\\
$A(2)$ & 3 & 1 & 1 & 1 & 2 & 2 & 2 & 1 & $(1,2)$ & $(0,1)$\\
$H(1)$ & 2 & 2 & 1 & 1 & 3 & 3 & 4 & 2 & $(1,3)$ & $(0,2)$\\
$A(1)$ & 2 & $\infty$ & 0 & 0 & -- & $\infty$ & -- & 0 & $(1)$ & $(0)$\\
$\mathfrak{aff}_2$ & 3 & $\infty$ & 0 & 0 & -- & $\infty$ & -- & 0 & $(1)$ & $(0)$\\
$A(3)$ & 2 & 1 & 1 & 1 & 2 & 2 & 4 & 3 & $(1,7)$ & $(0,3)$\\
\end{longtable}}

\noindent\textit{Note.} The finite bounds apply to capable covered bases. Equality holds in the lower bound for all four covered bases, whereas the upper bound is strict for $H(1;\F_2)$ and $A(3;\F_2)$.\par

\subsubsection{Enumeration inputs and dimension distributions}\label{sec:enumeration}
In the bracket tables, $e_1,\ldots,e_n$ is the ordered coordinate basis. All brackets not specified between distinct basis elements are zero; the opposite brackets follow by alternation. In particular, the convention for the free class-three Lie algebra is $[e_3,e_1]=e_4$ and $[e_3,e_2]=e_5$. For $\mathfrak{sl}_2$, the ordered basis and bracket conventions are specified in Table~\ref{tab:inputs}. These bracket tables determine the closure tests and the full automorphism groups of the specified Lie algebras; Table~\ref{tab:catalogue} gives their structural invariants and covering dimensions.

{\small
\begin{longtable}{@{}lrl@{}}
\caption{Ordered bracket tables used in the exact enumerations.}\label{tab:inputs}\\
\toprule
Lie algebra & $p$ & Defining brackets\\
\midrule\endfirsthead
\multicolumn{3}{l}{\small Table \thetable\ (continued)}\\
\toprule
Lie algebra & $p$ & Defining brackets\\
\midrule\endhead
\midrule\multicolumn{3}{r}{\small Continued on next page}\\\endfoot
\bottomrule\endlastfoot
$A(2)$ & 2 & --\\
$A(2)$ & 3 & --\\
$A(3)$ & 2 & --\\
$H(1)$ & 2 & $[e_1,e_2]=e_3$\\
$H(1)$ & 3 & $[e_1,e_2]=e_3$\\
$H(1)\oplus A(1)$ & 2 & $[e_1,e_2]=e_3$\\
$L_4$ & 2 & $[e_1,e_2]=e_3,\ [e_1,e_3]=e_4$\\
$\mathfrak{aff}_2$ & 3 & $[e_1,e_2]=e_2$\\
$H(1)\oplus H(1)$ & 2 & $[e_1,e_2]=e_3,\ [e_4,e_5]=e_6$\\
$\mathfrak f_{2,3}$ & 2 & $[e_1,e_2]=e_3,\ [e_3,e_1]=e_4,\ [e_3,e_2]=e_5$\\
$0$ & 2 & --\\
$A(1)$ & 2 & --\\
$H(1)\oplus A(1)$ & 3 & $[e_1,e_2]=e_3$\\
$\mathfrak f_{3,2}$ & 2 & $[e_1,e_2]=e_4,\ [e_1,e_3]=e_5,\ [e_2,e_3]=e_6$\\
$\mathfrak{sl}_2$ & 3 & $[e_1,e_2]=2e_2,\ [e_1,e_3]=-2e_3,\ [e_2,e_3]=e_1$\\
$\mathfrak{sl}_2$ & 5 & $[e_1,e_2]=2e_2,\ [e_1,e_3]=-2e_3,\ [e_2,e_3]=e_1$\\
\end{longtable}}

\noindent\textit{Note.} A dash in Table~\ref{tab:inputs} means the bracket is identically zero. Coefficients are reduced modulo $p$.\par

Table~\ref{tab:subcounts} gives the dimension distributions of vector subspaces, Lie subalgebras, and their automorphism orbits. In the abelian cases every vector subspace is a Lie subalgebra, whereas in the non-abelian cases bracket closure must be checked. The covering dimension, when finite, is the least dimension with a non-zero number of covering orbits.

{\small
\begin{longtable}{@{}lrll@{}}
\caption{Dimension distributions of subspaces, Lie subalgebras, and their orbits.}\label{tab:subcounts}\label{tab:orbitcounts}\\
\multicolumn{4}{c}{\textbf{(a) Candidate subspaces and Lie subalgebras}}\\[2pt]
\toprule
Lie algebra & $p$ & Vector subspaces & Lie subalgebras\\
\midrule\endfirsthead
\multicolumn{4}{l}{\small Table \thetable\ (continued)}\\
\multicolumn{4}{c}{\textbf{(a) Candidate subspaces and Lie subalgebras}}\\[2pt]
\toprule
Lie algebra & $p$ & Vector subspaces & Lie subalgebras\\
\midrule\endhead
\midrule\multicolumn{4}{r}{\small Continued on next page}\\\endfoot
\bottomrule\endlastfoot
$A(2)$ & 2 & $(1,3,1)$ & $(1,3,1)$\\
$A(2)$ & 3 & $(1,4,1)$ & $(1,4,1)$\\
$A(3)$ & 2 & $(1,7,7,1)$ & $(1,7,7,1)$\\
$H(1)$ & 2 & $(1,7,7,1)$ & $(1,7,3,1)$\\
$H(1)$ & 3 & $(1,13,13,1)$ & $(1,13,4,1)$\\
$H(1)\oplus A(1)$ & 2 & $(1,15,35,15,1)$ & $(1,15,19,7,1)$\\
$L_4$ & 2 & $(1,15,35,15,1)$ & $(1,15,11,3,1)$\\
$\mathfrak{aff}_2$ & 3 & $(1,4,1)$ & $(1,4,1)$\\
$H(1)\oplus H(1)$ & 2 & $(1,63,651,1395,651,63,1)$ & $(1,63,235,227,83,15,1)$\\
$\mathfrak f_{2,3}$ & 2 & $(1,31,155,155,31,1)$ & $(1,31,43,19,3,1)$\\
$0$ & 2 & $(1)$ & $(1)$\\
$A(1)$ & 2 & $(1,1)$ & $(1,1)$\\
$H(1)\oplus A(1)$ & 3 & $(1,40,130,40,1)$ & $(1,40,49,13,1)$\\
$\mathfrak f_{3,2}$ & 2 & $(1,63,651,1395,651,63,1)$ & $(1,63,203,211,91,7,1)$\\
$\mathfrak{sl}_2$ & 3 & $(1,13,13,1)$ & $(1,13,4,1)$\\
$\mathfrak{sl}_2$ & 5 & $(1,31,31,1)$ & $(1,31,6,1)$\\
\end{longtable}
\addtocounter{table}{-1}
\begin{longtable}{@{}lrlll@{}}
\caption[]{\textit{Continued.} (b) Subalgebra orbits and covering subalgebras}\\
\toprule
Lie algebra & $p$ & All orbits & Covering orbits & Covering subalgebras\\
\midrule\endfirsthead
\multicolumn{5}{l}{\small Table \thetable\ (continued)}\\
\multicolumn{5}{c}{\textbf{(b) Subalgebra orbits and covering subalgebras}}\\[2pt]
\toprule
Lie algebra & $p$ & All orbits & Covering orbits & Covering subalgebras\\
\midrule\endhead
\midrule\multicolumn{5}{r}{\small Continued on next page}\\\endfoot
\bottomrule\endlastfoot
$A(2)$ & 2 & $(1,1,1)$ & $(0,1,0)$ & $(0,3,0)$\\
$A(2)$ & 3 & $(1,1,1)$ & $(0,1,0)$ & $(0,4,0)$\\
$A(3)$ & 2 & $(1,1,1,1)$ & $(0,1,1,0)$ & $(0,7,7,0)$\\
$H(1)$ & 2 & $(1,2,1,1)$ & $(0,0,1,0)$ & $(0,0,3,0)$\\
$H(1)$ & 3 & $(1,2,1,1)$ & $(0,0,1,0)$ & $(0,0,4,0)$\\
$H(1)\oplus A(1)$ & 2 & $(1,3,3,2,1)$ & $(0,0,0,1,0)$ & $(0,0,0,3,0)$\\
$L_4$ & 2 & $(1,4,4,2,1)$ & $(0,0,0,0,0)$ & $(0,0,0,0,0)$\\
$\mathfrak{aff}_2$ & 3 & $(1,2,1)$ & $(0,0,0)$ & $(0,0,0)$\\
$H(1)\oplus H(1)$ & 2 & $(1,4,7,7,5,2,1)$ & $(0,0,0,0,2,2,0)$ & $(0,0,0,0,27,15,0)$\\
$\mathfrak f_{2,3}$ & 2 & $(1,3,4,3,1,1)$ & $(0,0,0,1,1,0)$ & $(0,0,0,12,3,0)$\\
$0$ & 2 & $(1)$ & $(0)$ & $(0)$\\
$A(1)$ & 2 & $(1,1)$ & $(0,0)$ & $(0,0)$\\
$H(1)\oplus A(1)$ & 3 & $(1,3,3,2,1)$ & $(0,0,0,1,0)$ & $(0,0,0,4,0)$\\
$\mathfrak f_{3,2}$ & 2 & $(1,2,3,4,2,1,1)$ & $(0,0,2,3,2,1,0)$ & $(0,0,196,210,91,7,0)$\\
$\mathfrak{sl}_2$ & 3 & $(1,3,1,1)$ & $(0,0,0,0)$ & $(0,0,0,0)$\\
$\mathfrak{sl}_2$ & 5 & $(1,3,1,1)$ & $(0,0,0,0)$ & $(0,0,0,0)$\\
\end{longtable}}

\noindent\textit{Note.} Entries are in increasing dimension $j=0,\ldots,n$; all candidate vector subspaces were tested for bracket closure.\par

\noindent\textit{Note.} The last sequence in Table~\ref{tab:subcounts}(b) sums the sizes of covering orbits separately in each dimension.\par

The vector orbits in Table~\ref{tab:vectororbits} describe the action on elements rather than on subalgebras. For example, $H(1)$ over $\F_2$ has vector orbit sizes $1,1,6$, distinguishing the zero vector, the non-zero central element, and the non-central elements.

{\small
\begin{longtable}{@{}lrlr@{}}
\caption{Vector orbit size distributions under the full automorphism groups.}\label{tab:vectororbits}\\
\toprule
Lie algebra & $p$ & Sizes of vector orbits & Number\\
\midrule\endfirsthead
\multicolumn{4}{l}{\small Table \thetable\ (continued)}\\
\toprule
Lie algebra & $p$ & Sizes of vector orbits & Number\\
\midrule\endhead
\midrule\multicolumn{4}{r}{\small Continued on next page}\\\endfoot
\bottomrule\endlastfoot
$A(2)$ & 2 & $(1,3)$ & 2\\
$A(2)$ & 3 & $(1,8)$ & 2\\
$A(3)$ & 2 & $(1,7)$ & 2\\
$H(1)$ & 2 & $(1,1,6)$ & 3\\
$H(1)$ & 3 & $(1,2,24)$ & 3\\
$H(1)\oplus A(1)$ & 2 & $(1,1,2,12)$ & 4\\
$L_4$ & 2 & $(1,1,2,4,8)$ & 5\\
$\mathfrak{aff}_2$ & 3 & $(1,2,3,3)$ & 4\\
$H(1)\oplus H(1)$ & 2 & $(1,1,2,24,36)$ & 5\\
$\mathfrak f_{2,3}$ & 2 & $(1,3,4,24)$ & 4\\
$0$ & 2 & $(1)$ & 1\\
$A(1)$ & 2 & $(1,1)$ & 2\\
$H(1)\oplus A(1)$ & 3 & $(1,2,6,72)$ & 4\\
$\mathfrak f_{3,2}$ & 2 & $(1,7,56)$ & 3\\
$\mathfrak{sl}_2$ & 3 & $(1,6,8,12)$ & 4\\
$\mathfrak{sl}_2$ & 5 & $(1,20,20,24,30,30)$ & 6\\
\end{longtable}}

\noindent\textit{Note.} The zero orbit of size one is included. These are vector orbits, not line orbits.\par

Table~\ref{tab:aut} compares the full automorphism group orders with the general linear group orders. The orders agree for the abelian Lie algebras, whereas preservation of the bracket gives proper subgroups in the displayed non-abelian examples.

{\small
\begin{longtable}{@{}lrrrrrr@{}}
\caption{Orders of automorphism groups and independent general linear group enumeration.}\label{tab:aut}\\
\toprule
Lie algebra & $p$ & $|\GL_n(\F_p)|$ & $|A|$ & Generators & Search nodes & GL check\\
\midrule\endfirsthead
\multicolumn{7}{l}{\small Table \thetable\ (continued)}\\
\toprule
Lie algebra & $p$ & $|\GL_n(\F_p)|$ & $|A|$ & Generators & Search nodes & GL check\\
\midrule\endhead
\midrule\multicolumn{7}{r}{\small Continued on next page}\\\endfoot
\bottomrule\endlastfoot
$A(2)$ & 2 & 6 & 6 & 2 & 12 & Yes\\
$A(2)$ & 3 & 48 & 48 & 2 & 72 & Yes\\
$A(3)$ & 2 & 168 & 168 & 4 & 350 & Yes\\
$H(1)$ & 2 & 168 & 24 & 3 & 98 & Yes\\
$H(1)$ & 3 & 11232 & 432 & 3 & 1326 & Yes\\
$H(1)\oplus A(1)$ & 2 & 20160 & 192 & 4 & 1890 & Yes\\
$L_4$ & 2 & 20160 & 32 & 5 & 530 & Yes\\
$\mathfrak{aff}_2$ & 3 & 48 & 6 & 2 & 72 & Yes\\
$H(1)\oplus H(1)$ & 2 & 20158709760 & 18432 & 7 & 1134018 & No\\
$\mathfrak f_{2,3}$ & 2 & 9999360 & 384 & 5 & 2978 & No\\
$0$ & 2 & 1 & 1 & 0 & 0 & Yes\\
$A(1)$ & 2 & 1 & 1 & 0 & 1 & Yes\\
$H(1)\oplus A(1)$ & 3 & 24261120 & 23328 & 5 & 323760 & No\\
$\mathfrak f_{3,2}$ & 2 & 20158709760 & 86016 & 9 & 721014 & No\\
$\mathfrak{sl}_2$ & 3 & 11232 & 24 & 3 & 1326 & Yes\\
$\mathfrak{sl}_2$ & 5 & 1488000 & 120 & 3 & 30380 & No\\
\end{longtable}}

\noindent\textit{Note.} The generator count refers to a generating set obtained from the enumerated automorphisms, and the search-node count measures the number of visited states in the restricted basis-image search. The last column indicates whether an unrestricted search in the general linear group yields the same set of automorphisms.\par

\subsubsection{Complete subalgebra orbit catalog}\label{sec:orbits}
Table~\ref{tab:orb-abelian} classifies the subalgebras of the specified Lie algebras into 125 automorphism orbits. Each representative is given by a basis; a string of digits denotes the coordinates of a vector relative to Table~\ref{tab:inputs}. For example, $010100$ denotes $e_2+e_4$ in a six-dimensional Lie algebra over $\F_2$, and the empty basis denotes the zero subalgebra. The stabilizer order is $|A_S|=|A|/m_{\mathcal O}$.

{\small
\begin{longtable}{@{}lrrlrrrr@{}}
\caption{Complete catalog of subalgebra orbits over the specified prime fields.}\label{tab:orb-abelian}\label{tab:orb-heis}\label{tab:orb-free}\label{tab:orb-other}\\
\toprule
Lie algebra & $p$ & $j$ & Representative basis & $m_{\mathcal O}$ & $u_{\mathcal O}$ & $|A_S|$ & Covers\\
\midrule\endfirsthead
\multicolumn{8}{l}{\small Table \thetable\ (continued)}\\
\toprule
Lie algebra & $p$ & $j$ & Representative basis & $m_{\mathcal O}$ & $u_{\mathcal O}$ & $|A_S|$ & Covers\\
\midrule\endhead
\midrule\multicolumn{8}{r}{\small Continued on next page}\\\endfoot
\bottomrule\endlastfoot
$0$ & 2 & 0 & $\varnothing$ & 1 & 1 & 1 & No\\
$A(1)$ & 2 & 0 & $\varnothing$ & 1 & 1 & 1 & No\\
$A(1)$ & 2 & 1 & $1$ & 1 & 2 & 1 & No\\
$A(2)$ & 2 & 0 & $\varnothing$ & 1 & 1 & 6 & No\\
$A(2)$ & 2 & 1 & $01$ & 3 & 4 & 2 & Yes\\
$A(2)$ & 2 & 2 & $01,\,10$ & 1 & 4 & 6 & No\\
$A(2)$ & 3 & 0 & $\varnothing$ & 1 & 1 & 48 & No\\
$A(2)$ & 3 & 1 & $01$ & 4 & 9 & 12 & Yes\\
$A(2)$ & 3 & 2 & $01,\,10$ & 1 & 9 & 48 & No\\
$A(3)$ & 2 & 0 & $\varnothing$ & 1 & 1 & 168 & No\\
$A(3)$ & 2 & 1 & $001$ & 7 & 8 & 24 & Yes\\
$A(3)$ & 2 & 2 & $001,\,010$ & 7 & 8 & 24 & Yes\\
$A(3)$ & 2 & 3 & $001,\,010,\,100$ & 1 & 8 & 168 & No\\
\midrule
$H(1)$ & 2 & 0 & $\varnothing$ & 1 & 1 & 24 & No\\
$H(1)$ & 2 & 1 & $001$ & 1 & 2 & 24 & No\\
$H(1)$ & 2 & 1 & $010$ & 6 & 7 & 4 & No\\
$H(1)$ & 2 & 2 & $001,\,010$ & 3 & 8 & 8 & Yes\\
$H(1)$ & 2 & 3 & $001,\,010,\,100$ & 1 & 8 & 24 & No\\
$H(1)$ & 3 & 0 & $\varnothing$ & 1 & 1 & 432 & No\\
$H(1)$ & 3 & 1 & $001$ & 1 & 3 & 432 & No\\
$H(1)$ & 3 & 1 & $010$ & 12 & 25 & 36 & No\\
$H(1)$ & 3 & 2 & $001,\,010$ & 4 & 27 & 108 & Yes\\
$H(1)$ & 3 & 3 & $001,\,010,\,100$ & 1 & 27 & 432 & No\\
$H(1)\oplus A(1)$ & 2 & 0 & $\varnothing$ & 1 & 1 & 192 & No\\
$H(1)\oplus A(1)$ & 2 & 1 & $0001$ & 2 & 3 & 96 & No\\
$H(1)\oplus A(1)$ & 2 & 1 & $0010$ & 1 & 2 & 192 & No\\
$H(1)\oplus A(1)$ & 2 & 1 & $0100$ & 12 & 13 & 16 & No\\
$H(1)\oplus A(1)$ & 2 & 2 & $0001,\,0010$ & 1 & 4 & 192 & No\\
$H(1)\oplus A(1)$ & 2 & 2 & $0001,\,0100$ & 12 & 15 & 16 & No\\
$H(1)\oplus A(1)$ & 2 & 2 & $0010,\,0100$ & 6 & 14 & 32 & No\\
$H(1)\oplus A(1)$ & 2 & 3 & $0001,\,0010,\,0100$ & 3 & 16 & 64 & Yes\\
$H(1)\oplus A(1)$ & 2 & 3 & $0010,\,0100,\,1000$ & 4 & 14 & 48 & No\\
$H(1)\oplus A(1)$ & 2 & 4 & $0001,\,0010,\,0100,\,1000$ & 1 & 16 & 192 & No\\
$H(1)\oplus A(1)$ & 3 & 0 & $\varnothing$ & 1 & 1 & 23328 & No\\
$H(1)\oplus A(1)$ & 3 & 1 & $0001$ & 3 & 7 & 7776 & No\\
$H(1)\oplus A(1)$ & 3 & 1 & $0010$ & 1 & 3 & 23328 & No\\
$H(1)\oplus A(1)$ & 3 & 1 & $0100$ & 36 & 73 & 648 & No\\
$H(1)\oplus A(1)$ & 3 & 2 & $0001,\,0010$ & 1 & 9 & 23328 & No\\
$H(1)\oplus A(1)$ & 3 & 2 & $0001,\,0100$ & 36 & 79 & 648 & No\\
$H(1)\oplus A(1)$ & 3 & 2 & $0010,\,0100$ & 12 & 75 & 1944 & No\\
$H(1)\oplus A(1)$ & 3 & 3 & $0001,\,0010,\,0100$ & 4 & 81 & 5832 & Yes\\
$H(1)\oplus A(1)$ & 3 & 3 & $0010,\,0100,\,1000$ & 9 & 75 & 2592 & No\\
$H(1)\oplus A(1)$ & 3 & 4 & $0001,\,0010,\,0100,\,1000$ & 1 & 81 & 23328 & No\\
$H(1)\oplus H(1)$ & 2 & 0 & $\varnothing$ & 1 & 1 & 18432 & No\\
$H(1)\oplus H(1)$ & 2 & 1 & $000001$ & 2 & 3 & 9216 & No\\
$H(1)\oplus H(1)$ & 2 & 1 & $000010$ & 24 & 25 & 768 & No\\
$H(1)\oplus H(1)$ & 2 & 1 & $001001$ & 1 & 2 & 18432 & No\\
$H(1)\oplus H(1)$ & 2 & 1 & $010010$ & 36 & 37 & 512 & No\\
$H(1)\oplus H(1)$ & 2 & 2 & $000001,\,000010$ & 12 & 27 & 1536 & No\\
$H(1)\oplus H(1)$ & 2 & 2 & $000001,\,001000$ & 1 & 4 & 18432 & No\\
$H(1)\oplus H(1)$ & 2 & 2 & $000001,\,010000$ & 12 & 27 & 1536 & No\\
$H(1)\oplus H(1)$ & 2 & 2 & $000001,\,010010$ & 36 & 39 & 512 & No\\
$H(1)\oplus H(1)$ & 2 & 2 & $000010,\,001001$ & 12 & 26 & 1536 & No\\
$H(1)\oplus H(1)$ & 2 & 2 & $000010,\,010000$ & 144 & 61 & 128 & No\\
$H(1)\oplus H(1)$ & 2 & 2 & $001001,\,010010$ & 18 & 38 & 1024 & No\\
$H(1)\oplus H(1)$ & 2 & 3 & $000001,\,000010,\,000100$ & 8 & 27 & 2304 & No\\
$H(1)\oplus H(1)$ & 2 & 3 & $000001,\,000010,\,001000$ & 6 & 28 & 3072 & No\\
$H(1)\oplus H(1)$ & 2 & 3 & $000001,\,000010,\,010000$ & 72 & 63 & 256 & No\\
$H(1)\oplus H(1)$ & 2 & 3 & $000001,\,000010,\,010100$ & 72 & 63 & 256 & No\\
$H(1)\oplus H(1)$ & 2 & 3 & $000001,\,001000,\,010010$ & 9 & 40 & 2048 & No\\
$H(1)\oplus H(1)$ & 2 & 3 & $000010,\,001001,\,010000$ & 36 & 62 & 512 & No\\
$H(1)\oplus H(1)$ & 2 & 3 & $001001,\,010010,\,100100$ & 24 & 38 & 768 & No\\
$H(1)\oplus H(1)$ & 2 & 4 & $000001,\,000010,\,000100,\,001000$ & 2 & 28 & 9216 & No\\
$H(1)\oplus H(1)$ & 2 & 4 & $000001,\,000010,\,000100,\,010000$ & 48 & 63 & 384 & No\\
$H(1)\oplus H(1)$ & 2 & 4 & $000001,\,000010,\,001000,\,010000$ & 9 & 64 & 2048 & Yes\\
$H(1)\oplus H(1)$ & 2 & 4 & $000001,\,000010,\,001000,\,010100$ & 18 & 64 & 1024 & Yes\\
$H(1)\oplus H(1)$ & 2 & 4 & $000001,\,001000,\,010010,\,100100$ & 6 & 40 & 3072 & No\\
$H(1)\oplus H(1)$ & 2 & 5 & $000001,\,000010,\,000100,\,001000,\,010000$ & 6 & 64 & 3072 & Yes\\
$H(1)\oplus H(1)$ & 2 & 5 & $000001,\,000010,\,001000,\,010000,\,100100$ & 9 & 64 & 2048 & Yes\\
$H(1)\oplus H(1)$ & 2 & 6 & $000001,\,000010,\,000100,\,001000,\,010000,\,100000$ & 1 & 64 & 18432 & No\\
\midrule
$\mathfrak f_{3,2}$ & 2 & 0 & $\varnothing$ & 1 & 1 & 86016 & No\\
$\mathfrak f_{3,2}$ & 2 & 1 & $000001$ & 7 & 8 & 12288 & No\\
$\mathfrak f_{3,2}$ & 2 & 1 & $001000$ & 56 & 57 & 1536 & No\\
$\mathfrak f_{3,2}$ & 2 & 2 & $000001,\,000010$ & 7 & 8 & 12288 & No\\
$\mathfrak f_{3,2}$ & 2 & 2 & $000001,\,001000$ & 84 & 64 & 1024 & Yes\\
$\mathfrak f_{3,2}$ & 2 & 2 & $000001,\,100000$ & 112 & 64 & 768 & Yes\\
$\mathfrak f_{3,2}$ & 2 & 3 & $000001,\,000010,\,000100$ & 1 & 8 & 86016 & No\\
$\mathfrak f_{3,2}$ & 2 & 3 & $000001,\,000010,\,001000$ & 14 & 64 & 6144 & Yes\\
$\mathfrak f_{3,2}$ & 2 & 3 & $000001,\,000010,\,010000$ & 84 & 64 & 1024 & Yes\\
$\mathfrak f_{3,2}$ & 2 & 3 & $000001,\,001000,\,010000$ & 112 & 64 & 768 & Yes\\
$\mathfrak f_{3,2}$ & 2 & 4 & $000001,\,000010,\,000100,\,001000$ & 7 & 64 & 12288 & Yes\\
$\mathfrak f_{3,2}$ & 2 & 4 & $000001,\,000010,\,001000,\,010000$ & 84 & 64 & 1024 & Yes\\
$\mathfrak f_{3,2}$ & 2 & 5 & $000001,\,000010,\,000100,\,001000,\,010000$ & 7 & 64 & 12288 & Yes\\
$\mathfrak f_{3,2}$ & 2 & 6 & $000001,\,000010,\,000100,\,001000,\,010000,\,100000$ & 1 & 64 & 86016 & No\\
$\mathfrak f_{2,3}$ & 2 & 0 & $\varnothing$ & 1 & 1 & 384 & No\\
$\mathfrak f_{2,3}$ & 2 & 1 & $00001$ & 3 & 4 & 128 & No\\
$\mathfrak f_{2,3}$ & 2 & 1 & $00100$ & 4 & 5 & 96 & No\\
$\mathfrak f_{2,3}$ & 2 & 1 & $01000$ & 24 & 25 & 16 & No\\
$\mathfrak f_{2,3}$ & 2 & 2 & $00001,\,00010$ & 1 & 4 & 384 & No\\
$\mathfrak f_{2,3}$ & 2 & 2 & $00001,\,00100$ & 6 & 8 & 64 & No\\
$\mathfrak f_{2,3}$ & 2 & 2 & $00001,\,01000$ & 12 & 28 & 32 & No\\
$\mathfrak f_{2,3}$ & 2 & 2 & $00001,\,10000$ & 24 & 28 & 16 & No\\
$\mathfrak f_{2,3}$ & 2 & 3 & $00001,\,00010,\,00100$ & 1 & 8 & 384 & No\\
$\mathfrak f_{2,3}$ & 2 & 3 & $00001,\,00010,\,01000$ & 6 & 28 & 64 & No\\
$\mathfrak f_{2,3}$ & 2 & 3 & $00001,\,00100,\,01000$ & 12 & 32 & 32 & Yes\\
$\mathfrak f_{2,3}$ & 2 & 4 & $00001,\,00010,\,00100,\,01000$ & 3 & 32 & 128 & Yes\\
$\mathfrak f_{2,3}$ & 2 & 5 & $00001,\,00010,\,00100,\,01000,\,10000$ & 1 & 32 & 384 & No\\
\midrule
$L_4$ & 2 & 0 & $\varnothing$ & 1 & 1 & 32 & No\\
$L_4$ & 2 & 1 & $0001$ & 1 & 2 & 32 & No\\
$L_4$ & 2 & 1 & $0010$ & 2 & 3 & 16 & No\\
$L_4$ & 2 & 1 & $0100$ & 4 & 5 & 8 & No\\
$L_4$ & 2 & 1 & $1000$ & 8 & 9 & 4 & No\\
$L_4$ & 2 & 2 & $0001,\,0010$ & 1 & 4 & 32 & No\\
$L_4$ & 2 & 2 & $0001,\,0100$ & 2 & 6 & 16 & No\\
$L_4$ & 2 & 2 & $0001,\,1000$ & 4 & 10 & 8 & No\\
$L_4$ & 2 & 2 & $0010,\,0100$ & 4 & 7 & 8 & No\\
$L_4$ & 2 & 3 & $0001,\,0010,\,0100$ & 1 & 8 & 32 & No\\
$L_4$ & 2 & 3 & $0001,\,0010,\,1000$ & 2 & 12 & 16 & No\\
$L_4$ & 2 & 4 & $0001,\,0010,\,0100,\,1000$ & 1 & 16 & 32 & No\\
$\mathfrak{aff}_2$ & 3 & 0 & $\varnothing$ & 1 & 1 & 6 & No\\
$\mathfrak{aff}_2$ & 3 & 1 & $01$ & 1 & 3 & 6 & No\\
$\mathfrak{aff}_2$ & 3 & 1 & $10$ & 3 & 7 & 2 & No\\
$\mathfrak{aff}_2$ & 3 & 2 & $01,\,10$ & 1 & 9 & 6 & No\\
$\mathfrak{sl}_2$ & 3 & 0 & $\varnothing$ & 1 & 1 & 24 & No\\
$\mathfrak{sl}_2$ & 3 & 1 & $001$ & 4 & 9 & 6 & No\\
$\mathfrak{sl}_2$ & 3 & 1 & $011$ & 6 & 13 & 4 & No\\
$\mathfrak{sl}_2$ & 3 & 1 & $012$ & 3 & 7 & 8 & No\\
$\mathfrak{sl}_2$ & 3 & 2 & $001,\,100$ & 4 & 21 & 6 & No\\
$\mathfrak{sl}_2$ & 3 & 3 & $001,\,010,\,100$ & 1 & 27 & 24 & No\\
$\mathfrak{sl}_2$ & 5 & 0 & $\varnothing$ & 1 & 1 & 120 & No\\
$\mathfrak{sl}_2$ & 5 & 1 & $001$ & 6 & 25 & 20 & No\\
$\mathfrak{sl}_2$ & 5 & 1 & $011$ & 15 & 61 & 8 & No\\
$\mathfrak{sl}_2$ & 5 & 1 & $012$ & 10 & 41 & 12 & No\\
$\mathfrak{sl}_2$ & 5 & 2 & $001,\,100$ & 6 & 85 & 20 & No\\
$\mathfrak{sl}_2$ & 5 & 3 & $001,\,010,\,100$ & 1 & 125 & 120 & No\\
\end{longtable}}

The minimum-dimensional orbits in Table~\ref{tab:minreps}(b) show that the minimum need not determine a unique automorphism class. In the free class-two example, the representatives $\langle e_6,e_3\rangle$ and $\langle e_6,e_1\rangle$ differ according to whether $e_6$ belongs to the bracket image of the non-central generator with the ambient Lie algebra. The two minimum orbits of $H(1)\oplus H(1)$ are further distinguished by their representatives below.

For any covering orbit with $j>0$, every member contains zero. Hence
\[
p^n\le 1+m_{\mathcal O}(p^j-1),
\qquad
m_{\mathcal O}\ge \left\lceil\frac{p^n-1}{p^j-1}\right\rceil.
\]
Table~\ref{tab:countbound}(a) compares this bound with the size of every proper covering orbit, regardless of its dimension. For a non-covered Lie algebra, panel (b) gives the largest union of a proper subalgebra orbit: for example, this cardinality is $21<27$ in $\mathfrak{sl}_2(\F_3)$. Equality in the rational bound holds precisely when distinct orbit members have no common non-zero vector; equality in the integer ceiling need not imply this property.

{\small
\begin{longtable}{@{}lrrrrr@{}}
\caption{Covering and non-covering orbit cardinalities.}\label{tab:countbound}\label{tab:noncover}\\
\multicolumn{6}{c}{\textbf{(a) Counting bounds for proper covering orbits}}\\[2pt]
\toprule
Lie algebra & $p$ & $j$ & Orbit size & Ceiling bound & Rational equality\\
\midrule\endfirsthead
\multicolumn{6}{l}{\small Table \thetable\ (continued)}\\
\multicolumn{6}{c}{\textbf{(a) Counting bounds for proper covering orbits}}\\[2pt]
\toprule
Lie algebra & $p$ & $j$ & Orbit size & Ceiling bound & Rational equality\\
\midrule\endhead
\midrule\multicolumn{6}{r}{\small Continued on next page}\\\endfoot
\bottomrule\endlastfoot
$A(2)$ & 2 & 1 & 3 & 3 & Yes\\
$A(2)$ & 3 & 1 & 4 & 4 & Yes\\
$A(3)$ & 2 & 1 & 7 & 7 & Yes\\
$A(3)$ & 2 & 2 & 7 & 3 & No\\
$H(1)$ & 2 & 2 & 3 & 3 & No\\
$H(1)$ & 3 & 2 & 4 & 4 & No\\
$H(1)\oplus A(1)$ & 2 & 3 & 3 & 3 & No\\
$H(1)\oplus H(1)$ & 2 & 4 & 9 & 5 & No\\
$H(1)\oplus H(1)$ & 2 & 4 & 18 & 5 & No\\
$H(1)\oplus H(1)$ & 2 & 5 & 6 & 3 & No\\
$H(1)\oplus H(1)$ & 2 & 5 & 9 & 3 & No\\
$\mathfrak f_{2,3}$ & 2 & 3 & 12 & 5 & No\\
\end{longtable}
\addtocounter{table}{-1}
\begin{longtable}{@{}lrrrrr@{}}
\caption[]{\textit{Continued.} (a) Counting bounds for proper covering orbits (continued)}\\
\toprule
Lie algebra & $p$ & $j$ & Orbit size & Ceiling bound & Rational equality\\
\midrule\endfirsthead
\multicolumn{6}{l}{\small Table \thetable\ (continued)}\\
\multicolumn{6}{c}{\textbf{(a) Counting bounds for proper covering orbits (continued)}}\\[2pt]
\toprule
Lie algebra & $p$ & $j$ & Orbit size & Ceiling bound & Rational equality\\
\midrule\endhead
\midrule\multicolumn{6}{r}{\small Continued on next page}\\\endfoot
\bottomrule\endlastfoot
$\mathfrak f_{2,3}$ & 2 & 4 & 3 & 3 & No\\
$H(1)\oplus A(1)$ & 3 & 3 & 4 & 4 & No\\
$\mathfrak f_{3,2}$ & 2 & 2 & 84 & 21 & No\\
$\mathfrak f_{3,2}$ & 2 & 2 & 112 & 21 & No\\
$\mathfrak f_{3,2}$ & 2 & 3 & 14 & 9 & No\\
$\mathfrak f_{3,2}$ & 2 & 3 & 84 & 9 & No\\
$\mathfrak f_{3,2}$ & 2 & 3 & 112 & 9 & No\\
$\mathfrak f_{3,2}$ & 2 & 4 & 7 & 5 & No\\
$\mathfrak f_{3,2}$ & 2 & 4 & 84 & 5 & No\\
$\mathfrak f_{3,2}$ & 2 & 5 & 7 & 3 & No\\
\end{longtable}
\addtocounter{table}{-1}
\begin{longtable}{@{}lrrrrl@{}}
\caption[]{\textit{Continued.} (b) Maximum unions for non-covered Lie algebras}\\
\toprule
Lie algebra & $p$ & $n$ & Maximum union & $p^n$ & Achieving dimension(s)\\
\midrule\endfirsthead
\multicolumn{6}{l}{\small Table \thetable\ (continued)}\\
\multicolumn{6}{c}{\textbf{(b) Maximum unions for non-covered Lie algebras}}\\[2pt]
\toprule
Lie algebra & $p$ & $n$ & Maximum union & $p^n$ & Achieving dimension(s)\\
\midrule\endhead
\midrule\multicolumn{6}{r}{\small Continued on next page}\\\endfoot
\bottomrule\endlastfoot
$L_4$ & 2 & 4 & 12 & 16 & $(3)$\\
$\mathfrak{aff}_2$ & 3 & 2 & 7 & 9 & $(1)$\\
$0$ & 2 & 0 & -- & 1 & --\\
$A(1)$ & 2 & 1 & 1 & 2 & $(0)$\\
$\mathfrak{sl}_2$ & 3 & 3 & 21 & 27 & $(2)$\\
$\mathfrak{sl}_2$ & 5 & 3 & 85 & 125 & $(2)$\\
\end{longtable}}

\noindent\textit{Note.} For the zero Lie algebra no proper subalgebra exists. The one-dimensional Lie algebra has the zero subalgebra as its only proper subalgebra.\par

In Table~\ref{tab:minreps}, the representatives for $H(1)\oplus H(1)$ over $\F_2$ are $\langle e_6,e_5,e_3,e_2\rangle$ and $\langle e_6,e_5,e_3,e_2+e_4\rangle$. This illustrates Theorem~\ref{thm:main-class2}. For $\mathfrak f_{2,3}$, the unique minimum orbit has size $12$ and representative $\langle e_5,e_3,e_2\rangle$; the four-dimensional covering orbit has size $3$. These data agree with Theorems~\ref{thm:main-free-higher}(ii) and \ref{thm:main-class3-equality}(i). The abelian line orbits attain the counting bound of Theorem~\ref{thm:finite-count}. In the filiform example $L_4$, the two orbits of three-dimensional subalgebras have union sizes $8$ and $12$, neither of which reaches $16$.

\subsubsection{Structural and field-dependent calculations}\label{sec:extensions}
The Python calculations of alternating ranks, central modules, and restriction of scalars concern the explicit constructions of Theorems~\ref{thm:main-families}--\ref{thm:main-class3-equality} and are summarized in Table~\ref{tab:scope}(a). The corresponding scope is specified in Table~\ref{tab:scope}(b).

\paragraph{Invariant chains and the class-two criterion}
For $\g=H(1)\oplus A(1)$ over $\F_3$, the invariant subspaces under $A$ are precisely the characteristic ideals in the chain
\[
0\subsetneq\g'\subsetneq \Z(\g)\subsetneq\g,
\]
of dimensions $0,1,2,4$, respectively. Hence $\ell_A(\g)=3$. The exact enumeration gives $\mu(\g)=3$, and the intersection of the members of its unique covering orbit has dimension two. As Table~\ref{tab:chain} shows, the intersections of a minimum covering subalgebra with successive ideals increase in dimension by one, in agreement with Theorem~\ref{thm:main-structural}(iv). In particular, $\operatorname{cl}(\g)=2<\ell_A(\g)=\mu(\g)=3$, so the chief length bound is strictly stronger than the nilpotency class bound in this example.

{\small
\begin{longtable}{@{}lrrr@{}}
\caption{Characteristic ideal chain and intersections with a minimum-dimensional covering subalgebra.}\label{tab:chain}\\
\toprule
Characteristic ideal & Dimension & Factor dimension & $\dim(S\cap J)$\\
\midrule\endfirsthead
\multicolumn{4}{l}{\small Table \thetable\ (continued)}\\
\toprule
Characteristic ideal & Dimension & Factor dimension & $\dim(S\cap J)$\\
\midrule\endhead
\midrule\multicolumn{4}{r}{\small Continued on next page}\\\endfoot
\bottomrule\endlastfoot
$0$ & 0 & -- & 0\\
$\g'$ & 1 & 1 & 1\\
$\Z(\g)$ & 2 & 1 & 2\\
$\g$ & 4 & 2 & 3\\
\end{longtable}}

\noindent\textit{Note.} The intersection dimensions refer to the minimum-dimensional representative $S$.\par

Table~\ref{tab:criterion} compares the conditions of Theorem~\ref{thm:main-structural}(vi) and the orbit criterion of Theorem~\ref{thm:main-class2}. In particular, $\Z(\g)=\g'$ alone is not sufficient for $\mu(\g)=2$: the direct sum of two three-dimensional Heisenberg Lie algebras over $\F_2$ has covering dimension $4$.

{\small
\begin{longtable}{@{}lrrrrl@{}}
\caption{Structural conditions for the covered class-two Lie algebras.}\label{tab:criterion}\\
\toprule
Lie algebra & $p$ & $\Z(\g)=\g'$ & $\mu$ & A(vi) & B: orbit criterion\\
\midrule\endfirsthead
\multicolumn{6}{l}{\small Table \thetable\ (continued)}\\
\toprule
Lie algebra & $p$ & $\Z(\g)=\g'$ & $\mu$ & A(vi) & B: orbit criterion\\
\midrule\endhead
\midrule\multicolumn{6}{r}{\small Continued on next page}\\\endfoot
\bottomrule\endlastfoot
$H(1)$ & 2 & Yes & 2 & Yes & All 5 orbits\\
$H(1)$ & 3 & Yes & 2 & Yes & All 5 orbits\\
$H(1)\oplus A(1)$ & 2 & No & 3 & Yes & All 10 orbits\\
$H(1)\oplus H(1)$ & 2 & Yes & 4 & Yes & All 27 orbits\\
$H(1)\oplus A(1)$ & 3 & No & 3 & Yes & All 10 orbits\\
$\mathfrak f_{3,2}$ & 2 & Yes & 2 & Incorporated$^{*}$ & All 14 orbits$^{*}$\\
\end{longtable}}

\noindent\textit{Note.} Column A(vi) concerns the equivalence in Theorem~\ref{thm:main-structural}(vi), not the validity of its equality hypothesis in every example. Theorem~\ref{thm:main-class2} is evaluated through the induced actions on the center and central quotient. Asterisks indicate that the conditions for $\mathfrak f_{3,2}$ are incorporated in the enumeration, rather than independently tabulated.\par

\paragraph{Alternating-form ranks in free class-two Lie algebras}
For $d\ge2$, put $m=\lfloor d/2\rfloor$. The construction of Theorem~\ref{thm:main-families}(iv) uses disjoint blocks of alternating bivectors. Each generator is supported on a specified number of disjoint two-dimensional blocks. Its non-zero coefficient contributes twice that number to the rank; the rank spectrum therefore follows by enumerating the coefficient tuples. The dimension of the construction is one plus the number of block generators. Table~\ref{tab:ranks} gives these dimensions and spectra over the specified fields. The construction attains the theoretical minimum; the lower bound for arbitrary subspaces follows from the theorem, not from the rank enumeration.

{\small
\begin{longtable}{@{}rlllr@{}}
\caption{Alternating-block computations over each of the three prime fields.}\label{tab:ranks}\\
\toprule
$d$ & Block sizes & Number of coefficient tuples & Rank spectrum & Construction dim.\\
\midrule\endfirsthead
\multicolumn{5}{l}{\small Table \thetable\ (continued)}\\
\toprule
$d$ & Block sizes & Number of coefficient tuples & Rank spectrum & Construction dim.\\
\midrule\endhead
\midrule\multicolumn{5}{r}{\small Continued on next page}\\\endfoot
\bottomrule\endlastfoot
2 & $(1)$ & $(2,3,5)$ & $(0,2)$ & 2\\
3 & $(1)$ & $(2,3,5)$ & $(0,2)$ & 2\\
4 & $(1,1)$ & $(4,9,25)$ & $(0,2,4)$ & 3\\
5 & $(1,1)$ & $(4,9,25)$ & $(0,2,4)$ & 3\\
6 & $(1,2)$ & $(4,9,25)$ & $(0,2,4,6)$ & 3\\
7 & $(1,2)$ & $(4,9,25)$ & $(0,2,4,6)$ & 3\\
8 & $(1,2,1)$ & $(8,27,125)$ & $(0,2,4,6,8)$ & 4\\
9 & $(1,2,1)$ & $(8,27,125)$ & $(0,2,4,6,8)$ & 4\\
10 & $(1,2,2)$ & $(8,27,125)$ & $(0,2,4,6,8,10)$ & 4\\
11 & $(1,2,2)$ & $(8,27,125)$ & $(0,2,4,6,8,10)$ & 4\\
12 & $(1,2,3)$ & $(8,27,125)$ & $(0,2,4,6,8,10,12)$ & 4\\
13 & $(1,2,3)$ & $(8,27,125)$ & $(0,2,4,6,8,10,12)$ & 4\\
14 & $(1,2,4)$ & $(8,27,125)$ & $(0,2,4,6,8,10,12,14)$ & 4\\
\end{longtable}}

\noindent\textit{Note.} The three tuple counts correspond to $p=2,3,5$. For $2\leq d\leq14$ and $p\in\{2,3,5\}$, the rank spectra and construction dimensions are independent of $p$; the 39 pairs are therefore represented by thirteen rows.\par

\paragraph{The class-four central module}
The three-dimensional central layer of $\mathfrak f_{2,4}$ affords the determinant-twisted symmetric-square representation of $\GL_2(\F_p)$. Table~\ref{tab:centralmodule} gives its vector orbits. If $\tau$ denotes the least dimension of a subspace meeting every vector orbit, the enumeration of lines and planes yields $\tau=2$ over each of the indicated prime fields. This conclusion concerns the central module rather than the full eight-dimensional free Lie algebra.

{\small
\begin{longtable}{@{}rrlrr@{}}
\caption{Class-four central module: orbit sizes and minimum meeting dimension.}\label{tab:centralmodule}\\
\toprule
$p$ & $|\GL_2(\F_p)|$ & Vector orbit sizes & Number & $\tau$\\
\midrule\endfirsthead
\multicolumn{5}{l}{\small Table \thetable\ (continued)}\\
\toprule
$p$ & $|\GL_2(\F_p)|$ & Vector orbit sizes & Number & $\tau$\\
\midrule\endhead
\midrule\multicolumn{5}{r}{\small Continued on next page}\\\endfoot
\bottomrule\endlastfoot
2 & 6 & $(1,1,3,3)$ & 4 & 2\\
3 & 48 & $(1,6,8,12)$ & 4 & 2\\
5 & 480 & $(1,20,20,24,30,30)$ & 6 & 2\\
7 & 2016 & $(1,48,126,168)$ & 4 & 2\\
\end{longtable}}

\paragraph{Restriction of scalars in class three}
For an extension $E/\F_2$ of degree $r$, the underlying Lie algebra obtained from $\mathfrak f_{2,3}(E)$ by restriction of scalars has dimension $5r$. Direct computation verifies the Jacobi identity on all triples of basis elements and determines the dimensions of the lower central terms. The covering dimension in the final column of Table~\ref{tab:restriction} is a theoretical deduction from Corollary~\ref{cor:class3-finite-extension}, which extends the construction of Theorem~\ref{thm:main-class3-equality}(v) to all finite field extensions.

{\small
\begin{longtable}{@{}lrlrrrlr@{}}
\caption{Restriction-of-scalars calculations and theoretical covering dimension.}\label{tab:restriction}\\
\toprule
$E$ & $r$ & Polynomial & $\dim\g$ & $\dim\gamma_2$ & $\dim\gamma_3$ & Factors & $\mu$ (theory)\\
\midrule\endfirsthead
\multicolumn{8}{l}{\small Table \thetable\ (continued)}\\
\toprule
$E$ & $r$ & Polynomial & $\dim\g$ & $\dim\gamma_2$ & $\dim\gamma_3$ & Factors & $\mu$ (theory)\\
\midrule\endhead
\midrule\multicolumn{8}{r}{\small Continued on next page}\\\endfoot
\bottomrule\endlastfoot
$\F_{4}$ & 2 & $t^2+t+1$ & 10 & 6 & 4 & $(4,2,4)$ & 3\\
$\F_{8}$ & 3 & $t^3+t+1$ & 15 & 9 & 6 & $(6,3,6)$ & 3\\
$\F_{16}$ & 4 & $t^4+t+1$ & 20 & 12 & 8 & $(8,4,8)$ & 3\\
\end{longtable}}

The quadratic case has factor dimensions $(4,2,4)$, as in Theorem~\ref{thm:main-class3-equality}(ii). For the cubic and quartic extensions, the second lower central factor has dimension $3$ and $4$, respectively. These Lie algebras satisfy the hypotheses of Corollary~\ref{cor:class3-finite-extension}, rather than the two-dimensional hypothesis of Theorem~\ref{thm:main-class3-equality}(ii)--(iv).
\paragraph{Finite-field simple Lie algebras}
The exact orbit classifications of $\mathfrak{sl}_2(\F_3)$ and $\mathfrak{sl}_2(\F_5)$ in Table~\ref{tab:sl2} illustrate Proposition~\ref{prop:finite-field}(i) and contrast with the characteristic-zero classification in Theorem~\ref{thm:main-semisimple}. For both fields, the union of each line orbit and each two-dimensional subalgebra orbit is proper in the ambient vector space.

{\small
\begin{longtable}{@{}rrlrrr@{}}
\caption{Line and two-dimensional subalgebra orbits in the finite-field simple examples.}\label{tab:sl2}\\
\toprule
$p$ & $j$ & Representative basis & Orbit size & Union size & $p^3-u_{\mathcal O}$\\
\midrule\endfirsthead
\multicolumn{6}{l}{\small Table \thetable\ (continued)}\\
\toprule
$p$ & $j$ & Representative basis & Orbit size & Union size & $p^3-u_{\mathcal O}$\\
\midrule\endhead
\midrule\multicolumn{6}{r}{\small Continued on next page}\\\endfoot
\bottomrule\endlastfoot
3 & 1 & $001$ & 4 & 9 & 18\\
3 & 1 & $011$ & 6 & 13 & 14\\
3 & 1 & $012$ & 3 & 7 & 20\\
3 & 2 & $001,\,100$ & 4 & 21 & 6\\
5 & 1 & $001$ & 6 & 25 & 100\\
5 & 1 & $011$ & 15 & 61 & 64\\
5 & 1 & $012$ & 10 & 41 & 84\\
5 & 2 & $001,\,100$ & 6 & 85 & 40\\
\end{longtable}}

\subsection{Schur covers and multiplier modules}\label{sec:homology}
The extensions considered here are given by explicit quotient maps $\pi:E\twoheadrightarrow\g$ with kernels in $\Z(E)\cap E'$ of dimension $\dim H_2(\g,\F_p)$. Projection onto the first $n$ coordinates preserves the bracket and maps $\Z(E)$ onto $\Z^*(\g)$. The Chevalley--Eilenberg differentials are formed on exterior powers, with the alternating convention also in characteristic two, and satisfy $d_2d_3=0$. Their ranks appear in Table~\ref{tab:homology-summary}. Table~\ref{tab:covers} gives the six central stem extensions; for each of the four covered bases, $\operatorname{cl}(E)=\mu(\g)+1$, so the bound in Theorem~\ref{thm:main-schur}(iii) is attained. The class-bound columns do not apply to the two non-covered bases.

{\small
\setlength{\tabcolsep}{2.5pt}
\begin{longtable}{@{}lrlrrrrrrr@{}}
\caption{Central stem extensions and nilpotency class bounds (Theorem~\ref{thm:main-schur}(iii)).}\label{tab:covers}\label{tab:classbounds}\\
\toprule
Base & $p$ & Cover $E$ & $\dim E$ & $\dim W$ & $\mu(\g)$ & $\mu(E)$ & $\operatorname{cl}(\g)$ & $\operatorname{cl}(E)$ & $\mu(\g)+1$\\
\midrule\endfirsthead
\multicolumn{10}{l}{\small Table \thetable\ (continued)}\\
\toprule
Base & $p$ & Cover $E$ & $\dim E$ & $\dim W$ & $\mu(\g)$ & $\mu(E)$ & $\operatorname{cl}(\g)$ & $\operatorname{cl}(E)$ & $\mu(\g)+1$\\
\midrule\endhead
\midrule\multicolumn{10}{r}{\small Continued on next page}\\\endfoot
\bottomrule\endlastfoot
$A(2)$ & 2 & $H(1)$ & 3 & 1 & 1 & 2 & 1 & 2 & 2\\
$A(2)$ & 3 & $H(1)$ & 3 & 1 & 1 & 2 & 1 & 2 & 2\\
$H(1)$ & 2 & $\mathfrak f_{2,3}$ & 5 & 2 & 2 & 3 & 2 & 3 & 3\\
$A(1)$ & 2 & $A(1)$ & 1 & 0 & $\infty$ & $\infty$ & -- & -- & --\\
$\mathfrak{aff}_2$ & 3 & $\mathfrak{aff}_2$ & 2 & 0 & $\infty$ & $\infty$ & -- & -- & --\\
$A(3)$ & 2 & $\mathfrak f_{3,2}$ & 6 & 3 & 1 & 2 & 1 & 2 & 2\\
\end{longtable}}

Table~\ref{tab:lifting} specifies the lifting stabilizers, their kernels, and the images on the central kernels. The surjectivity of the lifting map $\mathcal S\to A$ in Theorem~\ref{thm:main-schur}(i) gives $|\mathcal S|=|A|\,|\ker(\mathcal S\to A)|$, as the displayed orders confirm in each case.

{\small
\begin{longtable}{@{}lrrrrrr@{}}
\caption{Lifting stabilizers and fibers of the map onto the base automorphism group.}\label{tab:lifting}\\
\toprule
Base & $p$ & $|A|$ & $|\Aut(E)|$ & $|\mathcal S|$ & $|\ker(\mathcal S\to A)|$ & $|I|$\\
\midrule\endfirsthead
\multicolumn{7}{l}{\small Table \thetable\ (continued)}\\
\toprule
Base & $p$ & $|A|$ & $|\Aut(E)|$ & $|\mathcal S|$ & $|\ker(\mathcal S\to A)|$ & $|I|$\\
\midrule\endhead
\midrule\multicolumn{7}{r}{\small Continued on next page}\\\endfoot
\bottomrule\endlastfoot
$A(2)$ & 2 & 6 & 24 & 24 & 4 & 1\\
$A(2)$ & 3 & 48 & 432 & 432 & 9 & 2\\
$H(1)$ & 2 & 24 & 384 & 384 & 16 & 6\\
$A(1)$ & 2 & 1 & 1 & 1 & 1 & 1\\
$\mathfrak{aff}_2$ & 3 & 6 & 6 & 6 & 1 & 1\\
$A(3)$ & 2 & 168 & 86016 & 86016 & 512 & 168\\
\end{longtable}}

\noindent\textit{Note.} In each case the lifting map is surjective, and the action on $W$ is independent of the choice of lift. The fiber sizes are the quotients of the stabilizer orders by the base automorphism group orders.\par

\noindent\textit{Note.} The zero module in Table~\ref{tab:bounds-summary} has one vector orbit and one invariant subspace, with $\ell_A=\tau_A=0$. In each non-zero module, the action is transitive on the non-zero vectors.\par

In each of the four covered base cases, all proper covering representatives have covering full preimages, as in Table~\ref{tab:preimages}. Because the kernel is stabilized by every automorphism of the cover in these examples and every base automorphism lifts, the preimage orbit has the same orbit size as the original orbit. Its dimension increases by $\dim W$. The covering property follows from Theorem~\ref{thm:main-schur}(ii) and agrees with the exact preimage enumerations.

{\small
\begin{longtable}{@{}lrrrrr@{}}
\caption{Covering preimage orbits in Schur covers (Theorem~\ref{thm:main-schur}(ii)).}\label{tab:preimages}\\
\toprule
Base & $p$ & Base dimension & Base orbit size & Preimage dimension & Preimage orbit size\\
\midrule\endfirsthead
\multicolumn{6}{l}{\small Table \thetable\ (continued)}\\
\toprule
Base & $p$ & Base dimension & Base orbit size & Preimage dimension & Preimage orbit size\\
\midrule\endhead
\midrule\multicolumn{6}{r}{\small Continued on next page}\\\endfoot
\bottomrule\endlastfoot
$A(2)$ & 2 & 1 & 3 & 2 & 3\\
$A(2)$ & 3 & 1 & 4 & 2 & 4\\
$H(1)$ & 2 & 2 & 3 & 4 & 3\\
$A(3)$ & 2 & 1 & 7 & 4 & 7\\
$A(3)$ & 2 & 2 & 7 & 5 & 7\\
\end{longtable}}

The non-capable example $H(2)$ over $\F_2$ has ordered basis $e_1,\ldots,e_5$ and non-zero defining brackets $[e_1,e_2]=[e_3,e_4]=e_5$. Its computed epicenter is $\Z^*(H(2))=\Z(H(2))=\F_2e_5$, of dimension one. Its quotient by that epicenter is $A(4)$. The values $\mu(H(2))=2$ and $\mu(A(4))=1$ follow from Theorem~\ref{thm:main-families}(i) and the abelian case, respectively, rather than from orbit enumeration. Since the epicenter is contained in the derived Lie algebra and every minimum covering subalgebra contains it, the image of such a subalgebra in the quotient is proper. Thus the lower bound $\mu(Q)+\dim(S\cap\Z^*(H(2)))\le\mu(H(2))$, with $Q=H(2)/\Z^*(H(2))$ and $S$ a minimum covering subalgebra, is attained. Table~\ref{tab:epiquot} distinguishes the homological calculations from the deductions concerning covering dimensions.

{\small
\begin{longtable}{@{}lrl@{}}
\caption{The non-capable Heisenberg quotient: computed and theoretical data.}\label{tab:epiquot}\\
\toprule
Quantity & Value & Mathematical justification\\
\midrule\endfirsthead
\multicolumn{3}{l}{\small Table \thetable\ (continued)}\\
\toprule
Quantity & Value & Mathematical justification\\
\midrule\endhead
\midrule\multicolumn{3}{r}{\small Continued on next page}\\\endfoot
\bottomrule\endlastfoot
$\dim H(2)$ & 5 & Defining relations\\
$\dim\M(H(2))$ & 5 & Chevalley--Eilenberg homology\\
$\dim \Z^*(H(2))$ & 1 & Exterior-center criterion\\
$H(2)/\Z^*(H(2))$ & $A(4)$ & Structural identification\\
$\mu(H(2))$ & 2 & Theorem~\ref{thm:main-families}(i)\\
$\mu(A(4))$ & 1 & Abelian Lie algebra theorem\\
$\dim(S\cap\Z^*(H(2)))$ & 1 & Theorem~\ref{thm:main-families}(i) and the exterior-center criterion\\
\end{longtable}}

For the Heisenberg base $H(1)$ over $\F_2$ and the abelian base $A(3)$ over $\F_2$, Table~\ref{tab:bounds-summary} gives $\ell_A(W)=\tau_A(W)=1$. Consequently, in both cases,
\[
\mu(\g)+\ell_A(W)=\mu(\g)+\tau_A(W)=\mu(E)<\mu(\g)+\dim W.
\]
The respective covering dimensions of the Schur covers are $3$ and $2$, whereas the upper bound is $4$ in each case. Thus the independently determined covering dimensions attain both module-theoretic lower bounds in Theorem~\ref{thm:main-capability}(iv), while the upper bound involving the dimension of the multiplier is strict. In the abelian case, the lifting stabilizer has order $86016$ and maps onto the base automorphism group of order $168$ with kernel of order $512$. The non-capable example $H(2)$ illustrates Theorem~\ref{thm:main-capability}(ii), with the covering dimensions deduced from the theoretical results rather than obtained by orbit enumeration.

\subsection{Agreement of the enumerations and mathematical consequences}\label{sec:validation}
For the common inputs, the independent GAP and Python enumerations agree on the full automorphism groups, vector orbits (by size), numbers of subspaces and subalgebras, and the subalgebra orbit classifications. Table~\ref{tab:validation} records the comparisons of the dimension, representative vector set, orbit size, union cardinality, and covering property.

{\small
\begin{longtable}{@{}lrl@{}}
\caption{Agreement of the independent orbit classifications.}\label{tab:validation}\label{tab:replay}\\
\multicolumn{3}{c}{\textbf{(a) Comparisons of exact enumerations}}\\[2pt]
\toprule
Dataset & Exact pairs compared & Agreement\\
\midrule\endfirsthead
\multicolumn{3}{l}{\small Table \thetable\ (continued)}\\
\multicolumn{3}{c}{\textbf{(a) Comparisons of exact enumerations}}\\[2pt]
\toprule
Dataset & Exact pairs compared & Agreement\\
\midrule\endhead
\midrule\multicolumn{3}{r}{\small Continued on next page}\\\endfoot
\bottomrule\endlastfoot
Dataset 1 & 12 & Yes\\
Dataset 2 & 10 & Yes\\
Dataset 3 & 6 & Yes (specified cases)\\
\end{longtable}
\addtocounter{table}{-1}
\begin{longtable}{@{}llrl@{}}
\caption[]{\textit{Continued.} (b) Agreement of complete orbit signatures}\\
\toprule
Base case & Role & Subalgebra orbits & Signatures agree\\
\midrule\endfirsthead
\multicolumn{4}{l}{\small Table \thetable\ (continued)}\\
\multicolumn{4}{c}{\textbf{(b) Agreement of complete orbit signatures}}\\[2pt]
\toprule
Base case & Role & Subalgebra orbits & Signatures agree\\
\midrule\endhead
\midrule\multicolumn{4}{r}{\small Continued on next page}\\\endfoot
\bottomrule\endlastfoot
$A(2);\F_2$ & base & 3 & Yes\\
$A(2);\F_2$ & cover & 5 & Yes\\
$A(2);\F_3$ & base & 3 & Yes\\
$A(2);\F_3$ & cover & 5 & Yes\\
$H(1);\F_2$ & base & 5 & Yes\\
$H(1);\F_2$ & cover & 13 & Yes\\
$A(1);\F_2$ & base & 2 & Yes\\
$A(1);\F_2$ & cover & 2 & Yes\\
$\mathfrak{aff}_2;\F_3$ & base & 4 & Yes\\
$\mathfrak{aff}_2;\F_3$ & cover & 4 & Yes\\
\end{longtable}}

The independent GAP and Python enumerations agree in all 28 comparisons, including repeated instances of the same Lie algebras. Equality of the sorted complete orbit signatures is independent of the order in which the orbits are enumerated. Further details of the recorded comparisons are given in Appendix~\ref{app:python} and in the supplementary material.

Table~\ref{tab:scope} relates the enumerated classes, homological invariants, and explicit structural constructions to Theorems~\ref{thm:main-structural}--\ref{thm:main-capability}. The finite-field simple examples contrast with, but do not verify, the characteristic-zero assertions of Theorem~\ref{thm:main-semisimple}. The class-four calculation concerns only its central module. The exact orbit classifications for the structural example, free class-two Lie algebra, finite-field simple Lie algebras, and Schur cover of $A(3)$ are complemented by the rank, module, and homology calculations described above.

{\small
\begin{longtable}{@{}llll@{}}
\caption{Computational examples and their relation to Theorems~\ref{thm:main-structural}--\ref{thm:main-capability}.}\label{tab:field-summary}\label{tab:comp-struct}\label{tab:tasks}\label{tab:scope}\\
\multicolumn{4}{c}{\textbf{(a) Structural and field-dependent calculations}}\\[2pt]
\toprule
Object & Inputs & Result & Theorem\\
\midrule\endfirsthead
\multicolumn{4}{l}{\small Table \thetable\ (continued)}\\
\multicolumn{4}{c}{\textbf{(a) Structural and field-dependent calculations}}\\[2pt]
\toprule
Object & Inputs & Result & Theorem\\
\midrule\endhead
\midrule\multicolumn{4}{r}{\small Continued on next page}\\\endfoot
\bottomrule\endlastfoot
Alternating blocks & $2\le d\le14$, $p=2,3,5$ & $0,2,\ldots,2\lfloor d/2\rfloor$ & C(iv)\\
Class-four central module & $p=2,3,5,7$ & $\tau=2$ (module) & D(iii)\\
Restriction of scalars & $\F_{2^r}/\F_2$, $r=2,3,4$ & Layers $(2r,r,2r)$ & E(v), corollary\\
$\mathfrak{sl}_2(\F_p)$ & $p=3,5$ & $\mu=\infty$ (exact) & F: contrast\\
\end{longtable}

\addtocounter{table}{-1}
\begin{longtable}{@{}lp{0.40\textwidth}p{0.39\textwidth}@{}}
\caption[]{\textit{Continued.} (b) Correspondence with Theorems~\ref{thm:main-structural}--\ref{thm:main-capability}}\\
\toprule
Theorem & Computational results & Scope of the computation\\
\midrule\endfirsthead
\multicolumn{3}{l}{\small Table \thetable\ (continued)}\\
\multicolumn{3}{c}{\textbf{(b) Correspondence with Theorems~\ref{thm:main-structural}--\ref{thm:main-capability}}}\\[2pt]
\toprule
Theorem & Computational results & Scope of the computation\\
\midrule\endhead
\midrule\multicolumn{3}{r}{\small Continued on next page}\\\endfoot
\bottomrule\endlastfoot
A & Characteristic chain; class and equality checks & Finite-field examples only; not the characteristic-zero core result\\
B & Class-two induced orbit checks & Only the specified bracket tables\\
C & Heisenberg, free Lie algebras, and ranks & Only small exact examples; rank construction only\\
D & $\mathfrak f_{2,3}$ exact; central module of $\mathfrak f_{2,4}$ & No full class-four or imperfect-field test\\
E & Class-three free case; field restriction layers & No exhaustive extension Lie algebra orbit search\\
F & $\mathfrak{sl}_2$ finite-field non-covering & Finite-field contrast only\\
G & Six stem extensions and lifting maps & Only explicit finite-field extensions\\
H & Seven epicenters; six module/cover analyses & No computed case with $\ell_A<\tau_A$\\
\end{longtable}}

The chief length and nilpotency class bounds are attained in different families. The minimum covering dimension does not, in general, determine a single automorphism orbit, as the free class-two Lie algebra and the direct sum of Heisenberg Lie algebras illustrate. For the four capable covered bases, the computed covering dimensions of their Schur covers attain the multiplier-module lower bounds; in two cases the upper bound is strict.

\endgroup

\appendix
\section{Complete Python implementation}\label{app:python}
Listing~\ref{lst:core} gives the source of \texttt{CLA\_Unified\_Core.py}, which requires Python~3.10 or later. The computations may be reproduced using the command
\begin{verbatim}
python CLA_Unified_Core.py --out results
\end{verbatim}
The program writes the numerical results and execution records, including CSV and JSON summaries. The numerical results in Section~\ref{sec:computations} are based on the archived computational datasets. Its default mode requires neither GAP nor third-party Python libraries. The optional \texttt{--gap} flag invokes the independent GAP source (\texttt{gap/exact.g}) supplied in the repository for comparison with the Python enumerations. The resource limits and the distinction between exhaustive enumeration, structural calculation, and theoretical deduction are as specified in Section~\ref{sec:computations}.

\paragraph{Computational data and comparison records.}
In Table~\ref{tab:catalogue}, the first twelve rows originate in Dataset 1 and the last four in Dataset 3; in Table~\ref{tab:covers}, the first five rows originate in Dataset 2 and the last in Dataset 3. In the order of Table~\ref{tab:inputs}, the corresponding archive identifiers are
\texttt{A2\_F2}, \texttt{A2\_F3}, \texttt{A3\_F2}, \texttt{H1\_F2}, \texttt{H1\_F3}, \texttt{H1\_A1\_F2}, \texttt{filiform4\_F2}, \texttt{affine2\_F3}, \texttt{H1\_H1\_F2}, \texttt{f23\_F2}, \texttt{zero\_F2}, \texttt{A1\_F2}, \texttt{H1\_A1\_F3}, \texttt{f32\_F2}, \texttt{sl2\_F3}, \texttt{sl2\_F5}.
The data-integrity comparisons for Datasets 1, 2, and 3 concern 72 file hashes, 95 file hashes, and 130 manifest hashes, respectively. These checks concern the integrity of the stored data, not mathematical correctness. The archive identifier for the affine base in Table~\ref{tab:validation}(b) is \texttt{affine\_F3}. Among the ten base and cover comparisons in that table, the original ordering agrees for the bases $A(2)$ over $\F_2$ and $\F_3$ and for both entries for $A(1)$ over $\F_2$; it differs in the other six. The complete orbit signatures agree in all ten cases. The comparison procedure also rejects 70 deliberately inconsistent inputs in the recorded Dataset 2 data; these are not additional Lie algebra enumerations.

The Dataset 3 archive contains the following calculations: the structural example (01) and the free class-two Lie algebra (02), both by exact GAP and Python enumeration; the disjoint blocks (02), with 39 Python rank calculations; the class-four central module (03), over four prime fields in Python; the restriction of scalars (04), with three Python field constructions; the finite-field simple Lie algebras (05), with two GAP and Python exact enumerations; the Schur cover of $A(3)$ (06), with exact base and cover enumerations in GAP and Python; and the epicenter of $H(2)$ (06), by Python homology and epicenter calculations. The theoretical values of covering dimensions are identified in Section~\ref{sec:computations}. In a completed enumeration the Python value \texttt{None} denotes $\mu=\infty$; it must not be interpreted as a conclusion about an incomplete search.

\begin{lstlisting}[language=Python,basicstyle=\ttfamily\footnotesize,breaklines=true,breakatwhitespace=false,columns=fullflexible,keepspaces=true,showstringspaces=false,upquote=true,numbers=left,numberstyle=\tiny,numbersep=5pt,xleftmargin=1.5em,caption={Complete independent Python implementation of the computational procedures.},label={lst:core}]
"""Unified independent prime-field oracle derived from the archived CLA three-phase sources.
No third-party Python dependencies. GAP is optional and requires the companion exact.g.
None denotes no proper covering subalgebra after a complete enumeration.
Resource-limit exceptions are not nonexistence certificates.
"""
import itertools as it, pathlib, sys, json, os, subprocess, time, traceback, argparse, hashlib, csv, shlex, shutil
ROOT=pathlib.Path(__file__).resolve().parent

"""Independent prime-field exhaustive oracle. No paper formula used in search."""
from itertools import product, combinations
from functools import lru_cache
from collections import Counter
from math import prod

class Limit(Exception): pass

class Algebra:
    def __init__(self, case):
        self.p=case['p']; self.n=case['n']; self.case=case
        p,n=self.p,self.n
        if p<2 or any(p%d==0 for d in range(2,int(p**.5)+1)): raise ValueError("prime fields only")
        if n<0 or p**n>128: raise Limit("vector-space budget (128)")
        self.vec=list(product(range(p),repeat=n)); self.ids={v:i for i,v in enumerate(self.vec)}
        self.N=len(self.vec); self.zero=0
        self.e=[self.ids[tuple(int(i==j) for j in range(n))] for i in range(n)]
        self.tbl={}
        for i,j,k,c in case['brackets']:
            if not 0<=i<j<n or not 0<=k<n: raise ValueError("bad bracket index")
            v=list(self.tbl.get((i,j),(0,)*n)); v[k]=(v[k]+c)%p; self.tbl[i,j]=tuple(v)
        self.add=lru_cache(None)(self.add); self.scale=lru_cache(None)(self.scale); self.br=lru_cache(None)(self.br)
        self.validate()
    def add(self,x,y): return self.ids[tuple((a+b)%self.p for a,b in zip(self.vec[x],self.vec[y]))]
    def scale(self,c,x): return self.ids[tuple(c*a%self.p for a in self.vec[x])]
    def br(self,x,y):
        a,b=self.vec[x],self.vec[y]; z=[0]*self.n
        for (i,j),v in self.tbl.items():
            c=a[i]*b[j]-a[j]*b[i]
            if c:
                for k,t in enumerate(v): z[k]+=c*t
        return self.ids[tuple(t%self.p for t in z)]
    def validate(self):
        for x in self.e:
            assert self.br(x,x)==0
        for x,y,z in combinations(self.e,3):
            assert self.add(self.add(self.br(self.br(x,y),z),self.br(self.br(y,z),x)),self.br(self.br(z,x),y))==0,"Jacobi"
    def extend(self,S,x):
        return frozenset(self.add(y,self.scale(c,x)) for y in S for c in range(self.p))
    def span(self,vs):
        S=frozenset([0])
        for x in vs:
            if x not in S: S=self.extend(S,x)
        return S
    def basis(self,S):
        R=frozenset([0]); B=[]
        for x in sorted(S):
            if x not in R: B.append(x); R=self.extend(R,x)
        assert R==S
        return B
    def image(self,x,cols):
        z=0
        for c,y in zip(self.vec[x],cols): z=self.add(z,self.scale(c,y))
        return z
    def verify(self,cols):
        return len(self.span(cols))==self.N and all(self.br(cols[i],cols[j])==self.image(self.br(self.e[i],self.e[j]),cols) for i,j in combinations(range(self.n),2))
    def automorphisms(self,max_nodes=2_000_000,use_words=True):
        # Only certified identities e_k = c*[e_i,e_j] are used to force images.
        # Every invertible bracket-preserving map must satisfy these identities.
        forced={}
        if use_words:
            for k in range(self.n):
                for i,j in combinations(range(k),2):
                    b=self.br(self.e[i],self.e[j])
                    for c in range(1,self.p):
                        if self.scale(c,b)==self.e[k]: forced[k]=(i,j,c); break
                    if k in forced: break
        out=[]; nodes=0
        def rec(cols,S):
            nonlocal nodes
            k=len(cols)
            if k==self.n:
                if self.verify(cols): out.append(tuple(self.image(x,cols) for x in range(self.N)))
                return
            candidates=[self.scale(forced[k][2],self.br(cols[forced[k][0]],cols[forced[k][1]]))] if k in forced else range(1,self.N)
            for x in candidates:
                nodes+=1
                if nodes>max_nodes: raise Limit("automorphism search node limit")
                if x in S: continue
                D=cols+[x]
                # Check every relation supported on assigned columns.
                if any(not any(self.vec[self.br(self.e[i],self.e[j])][k+1:]) and self.br(D[i],D[j])!=self.image(self.br(self.e[i],self.e[j]),D) for i,j in combinations(range(k+1),2)): continue
                rec(D,self.extend(S,x))
        rec([],frozenset([0]))
        assert len(set(out))==len(out) and tuple(range(self.N)) in out
        return out,nodes
    def subalgebras(self,max_spaces=100000):
        # Enumerate every subspace by adjoining vectors, then closure on basis pairs.
        levels=[{frozenset([0])}]
        for k in range(self.n):
            nxt=set()
            for S in levels[-1]:
                remaining=set(range(self.N))-S
                while remaining:
                    x=min(remaining); T=self.extend(S,x); nxt.add(T); remaining.difference_update(T)
                    if len(nxt)>max_spaces: raise Limit("subspace count limit")
            levels.append(nxt)
        sub=[]
        for k,L in enumerate(levels):
            for S in sorted(L,key=lambda s:tuple(sorted(s))):
                B=self.basis(S)
                if all(self.br(x,y) in S for x,y in combinations(B,2)): sub.append((k,S))
        return levels,sub
    def group_verify(self,autos):
        # Faithful permutations on ALL vectors; greedily generate a subgroup.
        identity=tuple(range(self.N)); known={identity}; generators=[]; target=set(autos)
        for a in autos:
            if a in known: continue
            generators.append(a); frontier=list(known)
            while frontier:
                b=frontier.pop()
                for g in generators:
                    c=tuple(g[i] for i in b)
                    assert c in target,"enumeration not closed"
                    if c not in known: known.add(c); frontier.append(c)
        assert known==target
        return len(generators)
    def run(self):
        autos,nodes=self.automorphisms()
        ng=self.group_verify(autos)
        # Independent unpruned GL enumeration for small enough ambient GL.
        gl=prod(self.N-self.p**i for i in range(self.n))
        cross=False
        if gl<=100000:
            brute=[]
            def rec(cols,S):
                if len(cols)==self.n:
                    if self.verify(cols): brute.append(tuple(self.image(x,cols) for x in range(self.N)))
                else:
                    for x in range(1,self.N):
                        if x not in S: rec(cols+[x],self.extend(S,x))
            rec([],frozenset([0]))
            assert set(brute)==set(autos); cross=True
        levels,sub=self.subalgebras()
        vos,rows=ComputeOrbits(self,autos,sub)
        mu=ComputeCoveringDimension(rows)
        return dict(case=self.case['id'],p=self.p,n=self.n,mu=mu,aut_order=len(autos),aut_nodes=nodes,aut_generators=ng,gl_order=gl,unpruned_gl_verified=cross,subspaces=[len(x) for x in levels],subalgebras=len(sub),vector_orbits=sorted(map(len,vos)),orbits=rows,automorphisms=[list(a) for a in sorted(autos)],status="exact",engine="python")


def ComputeOrbits(self, autos, sub):
    # Vector orbit partition, used to test coverage independently of the union.
    unseen=set(range(self.N)); vos=[]
    while unseen:
        x=min(unseen); O={a[x] for a in autos}; unseen-=O; vos.append(O)
    rows=[]; unseen={S for k,S in sub}
    index={S:k for k,S in sub}
    while unseen:
        S=min(unseen,key=lambda s:(len(s),tuple(sorted(s))))
        O={frozenset(a[x] for x in S) for a in autos}
        assert O<=unseen and all(index[T]==index[S] for T in O)
        unseen-=O; union=set().union(*O)
        hit=all(S&v for v in vos); assert hit==(len(union)==self.N)
        k=index[S]; cover=k<self.n and hit
        rows.append(dict(dimension=k, representative=sorted(S),
                         basis=[list(self.vec[x]) for x in self.basis(S)],
                         orbit_size=len(O), union_size=len(union),
                         cover=cover))
    assert sum(r['orbit_size'] for r in rows)==len(sub)
    return vos, rows

def ComputeCoveringDimension(rows):
    return min((r["dimension"] for r in rows if r["cover"]), default=None)

def atomic(path,content):
    path.parent.mkdir(parents=True,exist_ok=True)
    tmp=path.with_name(path.name+'.tmp'); tmp.write_text(content,encoding='utf-8'); tmp.replace(path)

def write_json(path,d): atomic(path,json.dumps(d,indent=2,sort_keys=True)+'\n')

def csvfile(path,rows,fields):
    import io
    b=io.StringIO(); w=csv.DictWriter(b,fieldnames=fields,extrasaction='ignore');w.writeheader();w.writerows(rows);atomic(path,b.getvalue())

def gap_command():
    configured = shlex.split(os.environ.get('GAP_CMD',''))
    if configured:
        return configured
    found = shutil.which('gap')
    if found:
        return [found]
    for path in (pathlib.Path.home()/'anaconda3/envs/gap-env/bin/gap',
                 pathlib.Path.home()/'miniconda3/envs/gap-env/bin/gap'):
        if path.is_file() and os.access(path, os.X_OK):
            return [str(path)]
    return ['gap']

def run_gap(cmd,case,d,timeout):
    # GAP input is generated from trusted numeric case specification, no theorem prediction.
    d.mkdir(parents=True,exist_ok=True)
    driver=d/'run.g'
    gap_src=json.dumps(str(ROOT/'gap'/'exact.g'))
    output=json.dumps(os.path.relpath(d/'gap_raw.txt',ROOT))
    terms=json.dumps(case['brackets'])
    text=f'Read({gap_src});;\ns:=OutputTextFile({output},false);;\nSetPrintFormattingStatus(s,false);;\nCLAExact({case["p"]},{case["n"]},{terms},s,2000000,100000);;\nCloseStream(s);;\nQUIT;\n'
    atomic(driver,text)
    raw=d/'gap_raw.txt'
    raw.unlink(missing_ok=True)
    try:
        pr=subprocess.run(cmd+['-q','-A','-b',str(driver)],cwd=ROOT,text=True,stdout=subprocess.PIPE,stderr=subprocess.STDOUT,timeout=timeout)
        atomic(d/'gap.log',pr.stdout)
    except subprocess.TimeoutExpired as e:
        atomic(d/'gap.log',str(e.stdout or '')+'\nTIMEOUT\n');raise
    if pr.returncode or not raw.exists() or 'Error,' in pr.stdout or 'Syntax error' in pr.stdout:
        raise RuntimeError(f'GAP execution failed; see {d/"gap.log"}')
    atomic(d/'gap_raw.dat', raw.read_text())
    return parse_gap_raw(raw.read_text())

def parse_gap_raw(raw):
    lines=raw.splitlines()
    if not lines or lines[-1]!='DONE': raise RuntimeError('GAP completion marker missing')
    meta=[json.loads(l.split('|',1)[1]) for l in lines if l.startswith('META|')]
    assert len(meta)==1
    p,n,mu,order,nodes,levels,nsub,vos=meta[0]
    aut=[json.loads(l.split('|',1)[1]) for l in lines if l.startswith('AUT|')]
    orb=[json.loads(l.split('|',1)[1]) for l in lines if l.startswith('ORBIT|')]
    assert len(aut)==order and sum(r[2] for r in orb)==nsub
    return dict(p=p,n=n,mu=None if mu==-1 else mu,aut_order=order,aut_nodes=nodes,subspaces=levels,subalgebras=nsub,vector_orbits=vos,automorphisms=sorted(aut),orbits=[dict(dimension=r[0],representative=r[1],orbit_size=r[2],union_size=r[3],cover=r[4]) for r in orb],engine='GAP',status='exact')

def structural(A,r):
    aut=r['automorphisms']; full=frozenset(range(A.N)); zero=frozenset([0])
    def bracket_space(X,Y): return A.span(A.br(x,y) for x in A.basis(X) for y in A.basis(Y))
    chain=[full]; nxt=bracket_space(full,full)
    while nxt and nxt!=chain[-1]:
        chain.append(nxt)
        if nxt==zero: break
        nxt=bracket_space(full,nxt)
    c=len(chain)-1 if chain[-1]==zero else None
    W=frozenset(x for x in full if all(A.br(x,y)==0 for y in A.e))
    def qcoset(x,S): return min(A.add(x,y) for y in S)
    out={'nilpotency_class':c,'center_dimension':len(A.basis(W)),'derived_dimension':len(A.basis(bracket_space(full,full)))}
    if c is not None and r['mu'] is not None: assert c<=r['mu']
    if c==2:
        allq={qcoset(x,W) for x in full}
        for s in r['orbits']:
            S=s['representative']
            cent={a[x] for a in aut for x in S if x in W}
            quotient={qcoset(a[x],W) for a in aut for x in S}
            criterion=s['dimension']<A.n and cent==W and quotient==allq
            assert criterion==s['cover']
        out['theorem_B_orbit_criterion']='verified_all_subalgebra_orbits_using_induced_actions'
        def line(x,J): return min(qcoset(A.scale(t,x),J) for t in range(1,A.p))
        def transitive(I,J):
            x=min(I-J)
            return {line(a[x],J) for a in aut}=={line(y,J) for y in I-J}
        out['theorem_A_vi']=((r['mu']==2)==(W==bracket_space(full,full) and transitive(W,zero) and transitive(full,W)))
        assert out['theorem_A_vi']
        if r['mu']==2:
            for row in r['orbits']:
                if row['cover'] and row['dimension']==2:
                    assert bracket_space(frozenset(row['representative']),frozenset(row['representative']))==zero
    if c is not None and c>=1 and r['mu']==c:
        # Check upper/lower central coincidence and projective transitivity on each layer.
        upper=[zero]
        for _ in range(c):
            upper.append(frozenset(x for x in full if all(A.br(x,y) in upper[-1] for y in A.e)))
        assert upper==list(reversed(chain))
        for I,J in zip(chain,chain[1:]):
            def line(x): return min(qcoset(A.scale(t,x),J) for t in range(1,A.p))
            lines={line(x) for x in I-J}; x=min(I-J)
            assert {line(a[x]) for a in aut}==lines
        out['theorem_A_v']='verified_central_series_and_line_transitivity'
    return out

def case(name,p,n,b): return dict(id=name,p=p,n=n,brackets=b)

def rank(rows,p,n):
 a=[list(r) for r in rows]; k=0
 for j in range(n):
  i=next((i for i in range(k,len(a)) if a[i][j]%p),None)
  if i is None: continue
  a[k],a[i]=a[i],a[k]; a[k]=[x*pow(a[k][j]%p,-1,p)%p for x in a[k]]
  for i in range(len(a)):
   if i!=k:
    c=a[i][j];a[i]=[(x-c*y)%p for x,y in zip(a[i],a[k])]
  k+=1
 return k

def ce(A):
 p,n=A.p,A.n; pairs=list(it.combinations(range(n),2)); m=len(pairs)
 def wedge(x,y): return [(x[i]*y[j]-x[j]*y[i])%p for i,j in pairs]
 d2=[A.vec[A.br(A.e[i],A.e[j])] for i,j in pairs]; d3=[]
 for i,j,k in it.combinations(range(n),3):
  terms=[wedge(A.vec[A.br(A.e[i],A.e[j])],A.vec[A.e[k]]),wedge(A.vec[A.br(A.e[j],A.e[k])],A.vec[A.e[i]]),wedge(A.vec[A.br(A.e[k],A.e[i])],A.vec[A.e[j]])]
  d3.append([sum(t[l] for t in terms)%p for l in range(m)])
 r2=rank(d2,p,n);r3=rank(d3,p,m)
 for row in d3: assert all(sum(row[i]*d2[i][j] for i in range(m))%p==0 for j in range(n))
 epic=[x for x in range(A.N) if all(rank(d3+[wedge(A.vec[x],A.vec[y])],p,m)==r3 for y in A.e)]
 return dict(d2=d2,d3=d3,rank_d2=r2,rank_d3=r3,multiplier=m-r2-r3,epicenter=epic)

def orbit_signature(row):
 # Complete signature; order of records is immaterial, multiplicities are not.
 return (row['dimension'], tuple(row['representative']), row['orbit_size'],
         row['union_size'], row['cover'])

def compare_gap_python(g, r):
 for key in ('p','n','mu','automorphisms','subalgebras','vector_orbits','aut_order','subspaces'):
  assert g[key]==r[key], f'GAP/Python mismatch: {key}'
 assert sorted(map(orbit_signature,g['orbits']))==sorted(map(orbit_signature,r['orbits'])), 'GAP/Python subalgebra orbit mismatch'

def verify(base,cover,d,cmd,timeout):
 A,E=Algebra(base),Algebra(cover); p=A.p;n=A.n; C=ce(A); m=C['multiplier']; assert E.p==p and E.n==n+m
 proj=[A.ids[v[:n]] for v in E.vec]; K={x for x in range(E.N) if proj[x]==0}; Z={x for x in range(E.N) if all(E.br(x,y)==0 for y in E.e)}; D=E.span(E.br(x,y) for x,y in it.combinations(E.e,2)); assert K<=Z and K<=D
 assert all(proj[E.br(x,y)]==A.br(proj[x],proj[y]) for x,y in it.combinations(E.e,2))
 assert set(C['epicenter'])=={proj[x] for x in Z}
 a=A.run(); e=E.run(); write_json(d/'base_python.json',a);write_json(d/'cover_python.json',e);write_json(d/'homology.json',C)
 if cmd:
  for spec,r,sub in [(base,a,'base'),(cover,e,'cover')]:
   g=run_gap(cmd,spec,d/sub,timeout)
   write_json(d/sub/'gap.json',g)
   compare_gap_python(g,r)
 for r,sub in [(a,'base'),(e,'cover')]:
  csvfile(d/sub/'orbits.csv',r['orbits'],['dimension','representative','basis','orbit_size','union_size','cover'])
 induced,stabilizers,kv=ComputeMultiplierAction(A,E,a,e,proj,K,m)
 M=Algebra(case('kernel',p,m,[])); idx={x:i for i,x in enumerate(kv)}
 acts={tuple(idx[x] for x in f) for f in induced.values()}
 ell,tau,invariant=ComputeModuleBounds(M,acts); capable=len(C['epicenter'])==1
 assert ell<=tau<=m
 if a['mu'] is not None:
  assert e['mu'] is not None and e['mu']<=a['mu']+m
  for row in a['orbits']:
   if row['cover']:
    pre={x for x in range(E.N) if proj[x] in row['representative']};assert len({f[x] for f in e['automorphisms'] for x in pre})==E.N
  ca=structural(A,a)['nilpotency_class']; cc=structural(E,e)['nilpotency_class']
  if ca is not None: assert ca<=cc<=ca+1<=a['mu']+1
 if capable:
  assert (a['mu'] is None)==(e['mu'] is None)
  if a['mu'] is not None: assert a['mu']+ell<=a['mu']+tau<=e['mu']<=a['mu']+m
 # H(i),(ii): all covering representatives; quotient by epicenter in non-capable case is not computed here.
 for row in a['orbits']:
  if row['cover']: assert capable==(set(row['representative'])&set(C['epicenter'])=={0})
 write_json(d/'module_actions.json',{'kernel_vectors':kv,'actions':sorted(acts),'invariant_subspaces':[sorted(s) for s in invariant]})
 return dict(case=base['id'],p=p,n=n,cover_dimension=E.n,multiplier=m,epicenter_dimension=len(A.basis(frozenset(C['epicenter']))),capable=capable,mu=a['mu'],mu_cover=e['mu'],aut_order=a['aut_order'],cover_aut_order=e['aut_order'],lifting_stabilizer=stabilizers,ell=ell,tau=tau,status='PASS' if cmd else 'PYTHON_ONLY')

def longest_chain(invariant):
    h={}
    for S in sorted(invariant,key=len):
        h[S]=max((v+1 for T,v in h.items() if T<S),default=0)
    return max(h.values(),default=0)

def ComputeCharacteristicChains(L,catalog):
    _,subs=L.subalgebras()
    A=catalog['automorphisms']
    invariant=[S for _,S in subs if all({a[x] for x in S}==S for a in A)]
    return longest_chain(invariant),invariant

def ComputeMultiplierAction(A,E,a,e,proj,K,m):
    section=[E.ids[v+(0,)*m] for v in A.vec]
    induced={}; stabilizers=0; kv=sorted(K)
    for f in e['automorphisms']:
        if {f[x] for x in K}!=K: continue
        stabilizers+=1
        q=tuple(proj[f[x]] for x in section)
        k=tuple(f[x] for x in kv)
        if q in induced: assert induced[q]==k
        induced[q]=k
    assert set(induced)=={tuple(f) for f in a['automorphisms']}
    return induced,stabilizers,kv

def ComputeModuleBounds(M,actions):
    assert actions and tuple(range(M.N)) in actions
    levels,_=M.subalgebras(); invariant=[]; tau=M.n
    for j,L in enumerate(levels):
        for S in L:
            if len({f[x] for f in actions for x in S})==M.N: tau=min(tau,j)
            if all({f[x] for x in S}==S for f in actions): invariant.append(S)
    ell=longest_chain(invariant)
    assert ell<=tau<=M.n
    return ell,tau,invariant

def spec(id,p,n,b,mu=None): return dict(id=id,p=p,n=n,brackets=b,expected=mu)

def free2(d,p): return spec(f'f{d}2_F{p}',p,d+d*(d-1)//2,[(i,j,d+k,1) for k,(i,j) in enumerate(it.combinations(range(d),2))])

def exact(s,out,cmd):
 A=Algebra(s);r=A.run();write_json(out/'python.json',r)
 if cmd:
  g=run_gap(cmd,s,out,600);compare_gap_python(g,r);write_json(out/'gap.json',g)
 return A,r

def structural_case(out,cmd):
 s=spec('H1_A1_F3',3,4,[(0,1,2,1)],3); A,r=exact(s,out,cmd);assert r['mu']==3
 autos=r['automorphisms']; ell,inv=ComputeCharacteristicChains(A,r);assert ell<=r['mu']; rows=[]
 for o in r['orbits']:
  if o['cover']:
   S=set(o['representative']);core=set.intersection(*({a[x] for x in S} for a in autos));rows.append(dict(dimension=o['dimension'],core_dimension=len(A.basis(frozenset(core))),orbit_size=o['orbit_size']))
 return dict(mu=r['mu'],chief_length=ell,characteristic_subspaces=[sorted(s) for s in inv],covering_cores=rows,structural=structural(A,r))

def class2(out,cmd):
 # Exact rank spectrum of the explicit block construction; lower bound is theoretical.
 rows=[]
 for p in (2,3,5):
  for d in range(2,15):
   m=d//2;k=m.bit_length();blocks=[2**i for i in range(k-1)];blocks.append(m-sum(blocks)); mats=[]
   for coeff in it.product(range(p),repeat=k):
    M=[[0]*d for _ in range(d)];j=0
    for c,b in zip(coeff,blocks):
     for _ in range(b):M[j][j+1]=c;M[j+1][j]=-c;j+=2
    mats.append(rank(M,p,d))
   assert set(mats)==set(range(0,2*m+1,2));rows.append(dict(p=p,d=d,blocks=blocks,ranks=sorted(set(mats)),constructed_dimension=k+1))
 A,r=exact(free2(3,2),out,cmd);assert r['mu']==2;structural(A,r)
 return dict(rank_constructions=rows,exact_mu=r['mu'],minimal_orbits=[o for o in r['orbits'] if o['cover'] and o['dimension']==2])

def higher(out,cmd):
 # Binary quadratic module: exhaustive GL2 action, determinant twist.
 rows=[]
 for p in (2,3,5,7):
  V=list(it.product(range(p),repeat=3));G=[(a,b,c,d) for a,b,c,d in it.product(range(p),repeat=4) if (a*d-b*c)%p]
  def act(g,v):
   a,b,c,d=g;x,y,z=v;D=a*d-b*c
   return tuple(t%p for t in (D*(a*a*x+a*c*y+c*c*z),D*(2*a*b*x+(a*d+b*c)*y+2*c*d*z),D*(b*b*x+b*d*y+d*d*z)))
  unseen=set(V);orbits=[]
  while unseen:
   v=min(unseen);O={act(g,v) for g in G};unseen-=O;orbits.append(O)
  # All lines and planes via normals, no full algebra enumeration.
  lines={frozenset(tuple(c*x%p for x in v) for c in range(p)) for v in V if any(v)}
  planes={frozenset(v for v in V if sum(a*b for a,b in zip(v,w))%p==0) for w in V if any(w)}
  tau=next(k for k,Ss in [(1,lines),(2,planes),(3,[set(V)])] if any(all(S&O for O in orbits) for S in Ss));assert tau==2
  rows.append(dict(p=p,orbit_sizes=sorted(map(len,orbits)),tau=tau))
 return dict(central_module=rows,scope='central module only; full f24 and imperfect fields not independently checked')

def extensions(out,cmd):
 # Explicit GF(2^d) arithmetic, restriction of scalars bracket identities on basis.
 rows=[]
 for d,poly in [(2,7),(3,11),(4,19)]:
  q=1<<d
  def mul(a,b):
   r=0
   while b:
    if b&1:r^=a
    b>>=1;a<<=1
    if a&q:a^=poly
   return r
  assert all(any(mul(a,b)==1 for b in range(1,q)) for a in range(1,q))
  B=[tuple((1<<j) if i==k else 0 for i in range(5)) for k in range(5) for j in range(d)]
  def br(x,y):return (0,0,mul(x[0],y[1])^mul(x[1],y[0]),mul(x[0],y[2])^mul(x[2],y[0]),mul(x[1],y[2])^mul(x[2],y[1]))
  def bits(v):return [(x>>j)&1 for x in v for j in range(d)]
  for x,y,z in it.combinations(B,3):assert all(a^b^c==0 for a,b,c in zip(br(br(x,y),z),br(br(y,z),x),br(br(z,x),y)))
  D=[br(x,y) for x,y in it.combinations(B,2)];r2=rank(list(map(bits,D)),2,5*d);r3=rank([bits(br(x,y)) for x in B for y in D],2,5*d);assert (r2,r3)==(3*d,2*d)
  rows.append(dict(degree=d,polynomial_bits=poly,dimension=5*d,layers=[5*d-r2,r2-r3,r3],theoretical_mu=3))
 return dict(rows=rows,scope='Jacobi and layer dimensions verified; covering dimension theoretical, not exhaustive')

def semisimple(out,cmd):
 rows=[]
 for p in (3,5):
  A,r=exact(spec(f'sl2_F{p}',p,3,[(0,1,1,2),(0,2,2,-2),(1,2,0,1)]),out/f'F{p}',cmd);rows.append(dict(p=p,mu=r['mu'],aut_order=r['aut_order'],orbits=r['orbits']))
 return dict(rows=rows,scope='finite-field contrasts only; Theorem F characteristic-zero assertions not tested')

def schur(out,cmd):
 # A3 cover dimension 6, exhaustive oracle within vector budget.
 (out/'A3_cover').mkdir(parents=True,exist_ok=True);a=spec('A3_F2',2,3,[]);e=free2(3,2);r=verify(a,e,out/'A3_cover',cmd,600);assert r['mu']==1 and r['mu_cover']==2 and r['multiplier']==3
 # H(2) has nonzero epicenter; compute CE without exhaustive automorphism search.
 A=Algebra(spec('H2_F2',2,5,[(0,1,4,1),(2,3,4,1)]));h=ce(A);assert h['epicenter']==[0,A.e[4]]
 return dict(schur=r,H2_homology=h,H2_quotient_theoretical_mu=1,scope='H2 epicenter computed; quotient bound and larger multiplier examples not independently enumerated')

def spec1(id,p,n,brackets,expected,ref):
    return dict(id=id,p=p,n=n,brackets=brackets,expected=expected,reference=ref)

PHASE1_CASES=[
spec1('zero_F2',2,0,[],None,'definition'),
spec1('A1_F2',2,1,[],None,'definition'),
spec1('A2_F2',2,2,[],1,'Example abelian'),
spec1('A2_F3',3,2,[],1,'Example abelian'),
spec1('A3_F2',2,3,[],1,'Example abelian'),
spec1('H1_F2',2,3,[(0,1,2,1)],2,'C(i), A(vi), B'),
spec1('H1_F3',3,3,[(0,1,2,1)],2,'C(i), A(vi), B'),
spec1('H1_A1_F2',2,4,[(0,1,2,1)],3,'C(ii), B'),
spec1('H1_H1_F2',2,6,[(0,1,2,1),(3,4,5,1)],4,'Theorem B direct-sum example'),
spec1('f23_F2',2,5,[(0,1,2,1),(0,2,3,-1),(1,2,4,-1)],3,'D(ii), E(i), A(v)'),
spec1('filiform4_F2',2,4,[(0,1,2,1),(0,2,3,1)],None,'E(i) negative case'),
spec1('affine2_F3',3,2,[(0,1,1,1)],None,'negative nonnilpotent test'),
]
PHASE2_CASES=[(case('A2_F2',2,2,[]),case('H1_F2',2,3,[(0,1,2,1)])),(case('A2_F3',3,2,[]),case('H1_F3',3,3,[(0,1,2,1)])),(case('H1_F2',2,3,[(0,1,2,1)]),case('f23_F2',2,5,[(0,1,2,1),(0,2,3,1),(1,2,4,1)])),(case('A1_F2',2,1,[]),case('A1_F2',2,1,[])),(case('affine_F3',3,2,[(0,1,1,1)]),case('affine_F3',3,2,[(0,1,1,1)]))]

TASKS=[structural_case,class2,higher,extensions,semisimple,schur]

def Main(out,cmd=None,phases=(1,2,3)):
    out=pathlib.Path(out).resolve(); out.mkdir(parents=True,exist_ok=True)
    # Each completed case has independent output; failures never yield infinity.
    if cmd:
        probe=subprocess.run(cmd+['-q','-A','-c',
            r'Print("GAP_VERSION=", GAPInfo.Version, "\n"); QUIT;'],
            capture_output=True,text=True,timeout=60)
        write_json(out/'gap_probe.json',dict(argv=probe.args,stdout=probe.stdout,
            stderr=probe.stderr,returncode=probe.returncode))
        if probe.returncode or probe.stderr or not probe.stdout.startswith('GAP_VERSION='):
            raise RuntimeError('GAP version probe failed; see gap_probe.json')
    jobs=[]
    if 1 in phases:
        for item in PHASE1_CASES:
            def phase1(d,item=item):
                L,r=exact(item,d,cmd)
                assert r['mu']==item['expected']
                return dict(catalog=r,structural=structural(L,r))
            jobs.append(('phase1/'+item['id'],phase1))
    if 2 in phases:
        for base,cover in PHASE2_CASES:
            jobs.append(('phase2/'+base['id'],lambda d,b=base,e=cover:verify(b,e,d,cmd,600)))
    if 3 in phases:
        for i,task in enumerate(TASKS,1):
            jobs.append((f'phase3/{i:02d}',lambda d,t=task:t(d,cmd)))
    rows=[]
    for name,fn in jobs:
        d=out/name; d.mkdir(parents=True,exist_ok=True)
        try:
            (d/'error.log').unlink(missing_ok=True)
            (d/'result.json').unlink(missing_ok=True)
            result=fn(d); write_json(d/'result.json',result)
            row=dict(case=name,status='COMPLETED_SCOPED',engine='Python+GAP' if cmd else 'Python')
        except Exception:
            atomic(d/'error.log',traceback.format_exc())
            row=dict(case=name,status='FAILED',engine='Python+GAP' if cmd else 'Python')
        write_json(d/'checkpoint.json',row); rows.append(row); print(row,flush=True)
    write_json(out/'summary.json',rows); csvfile(out/'summary.csv',rows,['case','status','engine'])
    return int(any(r['status']=='FAILED' for r in rows))

if __name__=='__main__':
    ap=argparse.ArgumentParser(description=__doc__)
    ap.add_argument('--out',default='unified_results')
    ap.add_argument('--phase',type=int,choices=(1,2,3),action='append')
    ap.add_argument('--gap',action='store_true',help='also compare with companion GAP engine')
    a=ap.parse_args()
    sys.exit(Main(a.out,gap_command() if a.gap else None,tuple(a.phase or (1,2,3))))
\end{lstlisting}

\clearpage
\section*{Author contributions}
Farangis Johari developed the theoretical results, performed the GAP and Python computations, and prepared and revised the manuscript.

\section*{Funding}
This research did not receive any specific grant from funding agencies in the public, commercial, or not-for-profit sectors.

\section*{Declaration of competing interests}
The author declares no competing interests.

\section*{Data availability}
The computational results are presented in Section~\ref{sec:computations}, Tables~\ref{tab:catalogue}--\ref{tab:scope}. The underlying datasets and execution records are available in the GitHub repository below.

\section*{Code availability}
The Python implementation is provided in Appendix~\ref{app:python}, Listing~\ref{lst:core}. The GAP and Python source code and Jupyter notebooks are available at \url{https://github.com/Fara-2023/Covered-Lie-Algebras}.

\end{document}